\documentclass[10pt]{amsart}
\usepackage[margin=1.15in]{geometry}
\usepackage{amsmath,amssymb,amsthm,mathtools}

\usepackage{enumitem}

\usepackage{hyperref}
\hypersetup{
	linktocpage=true, hidelinks, hypertexnames=false
}

\numberwithin{equation}{section}
\theoremstyle{plain}
\newtheorem{theorem}{Theorem}[section]
\newtheorem{lemma}[theorem]{Lemma}
\newtheorem{corollary}[theorem]{Corollary}
\theoremstyle{definition}
\newtheorem{definition}[theorem]{Definition}
\theoremstyle{remark}
\newtheorem{remark}[theorem]{Remark}

\newcommand{\pa}{\partial}
\newcommand{\htop}{h_{\mathrm{top}}}
\newcommand{\BM}{\mathrm{BM}}
\newcommand{\Xf}{\mathsf X}
\newcommand{\osc}{\operatorname*{osc}}
\newcommand{\conv}{\operatorname{conv}}
\newcommand{\Vol}{\operatorname{Vol}}
\newcommand{\Green}{\mathcal G}

\DeclareMathOperator{\grad}{grad}
\newcommand{\Press}{\operatorname{Pr}}

\title[Harmonic Hilbert rigidity]{Harmonic Hilbert rigidity of negatively curved manifolds}
\author{Daniel J. F. Fox}
\address{Departamento de Matem\'atica Aplicada, Escuela T\'ecnica Superior de Arquitectura,\newline Universidad Polit\'ecnica de Madrid, Madrid, Espa\~na}
\email{daniel.fox@upm.es}

\begin{document}

\begin{abstract}
On a pinched Hadamard manifold, the pullback of the Hilbert projective metric via the harmonic measure map yields the harmonic Hilbert pseudodistance. Its infinitesimal form is the width seminorm of the convex hull of the logarithmic Poisson gradients. On a closed negatively curved manifold the Bowen--Margulis mean of this width is at least twice the topological entropy, with equality precisely for locally symmetric metrics. Local symmetry is also equivalent to proportionality of the harmonic Hilbert pseudodistance and the Riemannian distance on the universal cover.

On a pinched Hadamard manifold, this same proportionality determines the Poisson kernel up to a bounded factor independent of the boundary point, and it forces the cross-ratio built from the Na\"im kernel of the Green function to be a fixed power of the cross-ratio built from the Gromov product. This factor is constant if the manifold is homogeneous or admits a finite-volume quotient, in which case the manifold is asymptotically harmonic. In dimension three proportionality forces constant sectional curvature.
\end{abstract}

\maketitle

\let\oldtocsection=\tocsection
\let\oldtocsubsection=\tocsubsection
\renewcommand{\tocsection}[2]{\hspace{0em}\oldtocsection{#1}{#2}}
\renewcommand{\tocsubsection}[2]{\hspace{1em}\oldtocsubsection{#1}{#2}}

\setcounter{tocdepth}{2}

\begin{footnotesize}
\tableofcontents
\end{footnotesize}

\section{Introduction}
Let $(X,g)$ be a complete simply connected Riemannian manifold of dimension $n\ge2$ with Riemannian distance $d=d_g$. Suppose that there are constants $0<a\le b$ such that $-b^2\le\sec_g(\sigma)\le-a^2<0$ for every tangent two-plane $\sigma$. Such a manifold will be called a \emph{pinched Hadamard manifold}.
By Anderson \cite{Anderson}, Anderson--Schoen \cite{AS}, and Sullivan \cite{Sullivan}, the Dirichlet problem at infinity is solvable, and each point $x\in X$ carries a harmonic measure $\omega_x$ on the visual boundary $\pa X$. The measures $\omega_x$ are probability measures of full support and are mutually absolutely continuous. For each $x,y\in X$, the Radon--Nikodym derivative $d\omega_x/d\omega_y$ has a unique positive continuous representative on $\pa X$, which is used throughout. For a base point $o\in X$, write $P_o(x,\xi)=d\omega_x/d\omega_o(\xi)$. Denote by $v_{x,\xi}$ the initial unit tangent vector of the ray from $x$ to $\xi$.

On the cone of finite nonnegative measures on $\pa X$, write $\mu\le\nu$ if $\nu-\mu$ is nonnegative. Two nonzero measures $\mu$ and $\nu$ in this cone are \emph{comparable} if $\alpha_-\nu\le\mu\le\alpha_+\nu$ for some constants $\alpha_-,\alpha_+>0$. For comparable measures set
\begin{align}
&M(\mu/\nu)=\inf\{t>0:\mu\leq t\nu\},&&
m(\mu/\nu)=\sup\{t>0:t\nu\leq\mu\}.
\end{align}
In the Birkhoff formulation \cite[Section~2]{LN}, the Hilbert projective distance between the rays generated by $\mu$ and $\nu$ is
\begin{align}
d_H(\mu,\nu)=\log\frac{M(\mu/\nu)}{m(\mu/\nu)}.
\end{align}
The value is unchanged by independent positive rescalings of $\mu$ and $\nu$, and vanishes exactly when they are proportional.
If $d\mu/d\nu$ admits a positive continuous representative $f$ and $\nu$ has full support, the quantities
$M(\mu/\nu)$ and $m(\mu/\nu)$ are respectively the maximum
and minimum of $f$ on $\pa X$. Since the harmonic measures $\omega_x$ are pairwise comparable, the harmonic measure map pulls $d_H$ back to the \emph{harmonic Hilbert pseudodistance}
\begin{align}\label{eq:intro-delta}
\begin{aligned}
\delta_\omega(x,y)
&=d_H(\omega_x,\omega_y)\\
&=\max_{\xi\in\pa X}\log\frac{d\omega_x}{d\omega_y}(\xi)
-\min_{\xi\in\pa X}\log\frac{d\omega_x}{d\omega_y}(\xi)=\osc_{\xi\in\pa X}\log\frac{d\omega_x}{d\omega_y}(\xi).
\end{aligned}
\end{align}
On a rank-one symmetric space of noncompact type, $d\omega_x/d\omega_y(\xi)=e^{-h\beta_\xi(x,y)}$, where $\beta_\xi(x,y)$ is the Busemann cocycle and $h$ is the volume entropy $\limsup_{r\to\infty}r^{-1}\log\Vol_g B(o,r)$. The oscillation of $\beta_\xi(x,y)$ over $\xi$ equals $2d(x,y)$, so
\begin{align}\label{eq:intro-symmetric}
\delta_\omega=2h\,d.
\end{align}
The principal question treated here is whether proportionality of $\delta_\omega$ and $d$ characterizes asymptotic harmonicity. If $X$ admits a closed quotient, proportionality of $\delta_\omega$ and $d$ characterizes local symmetry of the quotient (Theorem~\ref{thm:A}).

Does the infinitesimal version of \eqref{eq:intro-symmetric} suffice for rigidity? The infinitesimal form of $\delta_\omega$ is a seminorm that may a priori be degenerate.
Let $q_x(\xi)$ be the gradient at $x$ of the logarithm of the Poisson kernel with pole $\xi$, and let $\mathcal C_x$ be the closed convex hull of $\{q_x(\xi)\}_{\xi\in\pa X}$ in $T_xX$. Then
\begin{align}\label{eq:intro-width}
F_\omega(x,v)=\lim_{t\to0^+}\frac{\delta_\omega(x,\exp_xtv)}{t}=\max_{\xi,\eta\in\pa X}\bigl\langle q_x(\xi)-q_x(\eta),v\bigr\rangle
\end{align}
defines the \emph{width seminorm}. For $|v|=1$ its value is the width of $\mathcal C_x$ in direction $v$. Let $c>0$. The harmonic measure map is said to satisfy \emph{global homothety with constant $c$} if
\begin{align}\label{eq:intro-hyp}
\delta_\omega=c\,d\quad\text{on }X\times X,
\end{align}
and \emph{infinitesimal homothety with constant $c$} if
\begin{align}\label{eq:intro-hyp2}
F_\omega=c\,|\cdot|\quad\text{on }TX.
\end{align}
By \eqref{eq:intro-width}, global homothety implies infinitesimal homothety with the same constant.


\begin{theorem}\label{thm:A}
Let $M$ be a closed connected Riemannian manifold of dimension $n\ge2$ with negative sectional curvature, and let $X$ be its universal Riemannian cover. Let $\htop$ denote the topological entropy of the unit-speed geodesic flow on $SM$.
Then $\delta_\omega=c\,d$ on $X\times X$ for some constant $c>0$ if and only if $M$ is locally symmetric. In this case $c=2\htop$.
\end{theorem}

A first proof of Theorem~\ref{thm:A} based on Theorem~\ref{thm:B} is given in Section~\ref{sec:compact}. A second proof in Section~\ref{sec:consequences} uses Theorems~\ref{thm:C} and~\ref{thm:F}.

\begin{theorem}\label{thm:B}
Let $M$ be a closed connected Riemannian manifold of dimension $n\ge2$ with negative sectional curvature, and let $X$ be its universal Riemannian cover. The width seminorm on $TX$ is invariant under deck transformations and hence descends to a seminorm on $TM$, also denoted by $F_\omega$. Let $\htop$ and $\mu_\BM$ be respectively the topological entropy and the Bowen--Margulis probability measure of the unit-speed geodesic flow on $SM$. Then
\begin{align}\label{eq:intro-widthineq}
\int_{SM}F_\omega\,d\mu_\BM\ \ge\ 2\htop,
\end{align}
with equality if and only if $M$ is locally symmetric. In particular, if $F_\omega=c\,|\cdot|$ on $TM$ for a constant $c>0$, then $c\ge2\htop$, with equality if and only if $M$ is locally symmetric.
\end{theorem}

The Katok--Ledrappier--Sullivan question asks whether coincidence of the harmonic and Patterson--Sullivan measure classes forces local symmetry (see \cite{Led89,Led90,Yue}). The distinction between this question and that addressed by Theorem~\ref{thm:A} can be expressed in terms of the error in the proportionality of $\delta_\omega$ and $d$. Let $\Green$ be the minimal positive Green function of $-\Delta_g$. By Lemma~\ref{lem:greenfunk}, the harmonic Funk metric $D^+(x,y)$ defined in \eqref{eq:defsfunk} satisfies
\begin{align}\label{eq:intro-funk-green}
D^+(x,y)=-\log\Green(x,y)+O(1)
\end{align}
uniformly for $x,y\in X$ with $d(x,y)\ge2$. Since $\Green$ is symmetric and $\delta_\omega(x,y)=D^+(x,y)+D^+(y,x)$, it follows that
\begin{align}\label{eq:intro-hilbert-green}
\delta_\omega(x,y)=-2\log\Green(x,y)+O(1)
\end{align}
under the same conditions. In the setting of Theorem~\ref{thm:B}, coincidence of the harmonic and Patterson--Sullivan measure classes is equivalent to
\begin{align}\label{eq:intro-coarse-homothety}
\delta_\omega(x,y)=2\htop d(x,y)+O(1)
\end{align}
uniformly for $x,y\in X$ (see \cite{BHM,Led90}). Indeed, the discretization in \cite[Theorem~6.1]{BHM} preserves harmonic measure and gives proportional Green functions on distinct points of a deck orbit. The step distribution of the resulting random walk on the deck group $\Gamma$ is symmetric and has full support. For a compact quotient the Green metric of this walk belongs to $\mathcal D(\Gamma)$ and the step distribution has a finite exponential moment \cite[Theorems~6.2 and~6.3]{BHM}. Since the orbit growth exponent is $\htop$, the equivalence follows on the orbit from \cite[Theorem~1.5, (ii) and (iv)]{BHM} and \eqref{eq:intro-hilbert-green}. Cocompactness, the triangle inequality, and the upper bound in Theorem~\ref{thm:qi} extend the estimate to all pairs.

The exact identity $\delta_\omega=c\,d$ determines which poles realize the oscillation along each geodesic. In fact, Lemma~\ref{lem:calibration} gives
\begin{align}
q_x(\xi_+(v))-q_x(\xi_-(v))=c\,v
\end{align}
for every $x\in X$ and $v\in S_xX$, where $\xi_\pm(v)$ are the endpoints of the geodesic with initial velocity $v$.

The geometry of the harmonic measure map $x\mapsto\omega_x$ has been studied by Itoh, Shishido, and Satoh with the Fisher information metric in place of the Hilbert metric \cite{ItSa10,ItSa11,ItSaSurvey,ItSh}. For rank-one symmetric spaces and Damek--Ricci spaces this map is homothetic and minimal \cite{ItSa10,ItSh}. Conversely, if it is homothetic and minimal, then the Poisson kernel has Busemann form and the manifold is an asymptotically harmonic visibility manifold \cite[Theorem~1.3]{ItSa11}, as restated in \cite[Theorem~1.7]{ItSa13}. When $n\ge3$ and $X$ admits a compact quotient, the Busemann form alone gives a rank-one symmetric space \cite[Theorem~C]{ItSh}.
Theorem~\ref{thm:A} shows that, when $X$ admits a compact quotient, global homothety alone forces both the Busemann form of the Poisson kernel and local symmetry. No analogue of the minimality hypothesis is required.

The width seminorm $F_\omega(x,v)$ is the oscillation of the function $\xi\mapsto\langle q_x(\xi),v\rangle$, whereas the seminorm induced by the Fisher form is its quadratic mean with respect to $\omega_x$.
The ambient Fisher distance is bounded. By Theorem~\ref{thm:qi}, $\delta_\omega$ grows linearly with $d$ at large distances.

On a closed negatively curved manifold, the passage from asymptotic harmonicity of the universal cover to local symmetry is a rigidity theorem in its own right (Theorem~\ref{thm:ahrigidity}). Without a compact quotient, this step requires separate consideration. Nonsymmetric Damek--Ricci spaces are asymptotically harmonic and have Poisson kernels of the form $P_o(x,\xi)=e^{-h\beta_\xi(x,o)}$, where $h$ is the common mean curvature of their horospheres. They admit planes of zero sectional curvature and hence lie outside the strictly pinched class considered here \cite[Introduction]{Heber}.

By Lemma~\ref{lem:if}, all horospheres have the same constant mean curvature $h>0$ if and only if $P_o(x,\xi)=e^{-h\beta_\xi(x,o)}$ for every $x\in X$ and $\xi\in\pa X$. In that case, taking the oscillation of $\log P_o(x,\cdot)$ gives $\delta_\omega(x,o)=2h\,d(x,o)$ for every $x,o\in X$.

Let $X$ be a pinched Hadamard manifold. If $\delta_\omega=2h\,d$ for some constant $h>0$, does the Poisson kernel satisfy
\begin{align}\label{eq:question-gauge}
P_o(x,\xi)=e^{-h\beta_\xi(x,o)}
\end{align}
for all $o,x\in X$ and $\xi\in\pa X$?

Theorem~\ref{thm:C} gives a partial answer. Global homothety determines the Poisson kernel up to a positive factor independent of the pole.

\begin{theorem}\label{thm:C}
Let $(X,g)$ be a pinched Hadamard manifold and suppose $\delta_\omega=2h\,d$ for a constant $h>0$. Fix $o\in X$.
\begin{enumerate}[label=(\arabic*), ref=(\arabic*)]
\item\label{item:C-gauge}
There is a bounded function $\phi\in C^\infty(X)$, unique up to an additive constant, such that
\begin{align}\label{eq:intro-gauge}
P_o(x,\xi)=\exp\bigl(\phi(x)-\phi(o)-h\beta_\xi(x,o)\bigr)
\end{align}
for all $x\in X$ and $\xi\in\pa X$. The function $\phi$ is constant if and only if harmonic measure is visually balanced, that is, if
\begin{align}
\int_{\pa X}v_{x,\xi}\,d\omega_x(\xi)=0
\end{align}
for every $x\in X$.

\item\label{item:C-naim}
Let $\Theta_o$ be the Na\"im kernel defined by \eqref{eq:naim} and let $(\cdot|\cdot)_o$ be the Gromov product, both based at $o$. There is a constant $C_o>0$ such that
\begin{align}\label{eq:intro-naim}
\Theta_o(\xi,\eta)=C_o e^{2h(\xi|\eta)_o}
\end{align}
for every ordered pair $(\xi,\eta)$ of distinct points of $\pa X$. In particular, for all quadruples of pairwise distinct points $\xi_1,\xi_2,\xi_3,\xi_4\in\pa X$,
\begin{align}\label{eq:intro-cr}
\begin{aligned}
\log\frac{\Theta_o(\xi_1,\xi_3)\,\Theta_o(\xi_2,\xi_4)}
{\Theta_o(\xi_1,\xi_4)\,\Theta_o(\xi_2,\xi_3)}
&=2h\bigl[(\xi_1|\xi_3)_o+(\xi_2|\xi_4)_o
-(\xi_1|\xi_4)_o-(\xi_2|\xi_3)_o\bigr].
\end{aligned}
\end{align}

\item\label{item:C-affine}
The unnormalized horospherical mean curvature is affine as a function of the visual direction $v_{x,\xi}$. With $B_\xi=\beta_\xi(\cdot,o)$,
\begin{align}\label{eq:intro-affine}
\Delta B_\xi(x)=h+\frac{\Delta\phi(x)+|\grad\phi(x)|^2}{h}
+2\,d\phi_x(v_{x,\xi})
\end{align}
for all $x\in X$ and $\xi\in\pa X$.

\item\label{item:C-green}
There is a constant $C_1\ge1$ such that the minimal positive Green function $\Green$ of $-\Delta_g$ satisfies
\begin{align}\label{eq:intro-green-estimate}
C_1^{-1}e^{-hd(x,y)}\le\Green(x,y)\le C_1e^{-hd(x,y)}
\end{align}
for all $x,y\in X$ with $d(x,y)\ge1$.
\end{enumerate}
\end{theorem}

The proof uses the symmetry of the Na\"im kernel (Lemma~\ref{lem:naim}) and a cyclic identity for a boundary defect function, without assuming the existence of a cocompact group of isometries or transverse differentiability of the Martin kernel. By the change of base point formula \eqref{eq:naimchange} and the Busemann cocycle identity, the same function $\phi$ works for every base point, and the corresponding constants are related by
\begin{align}
C_x=C_o e^{-2(\phi(x)-\phi(o))}
\end{align}
for all $o,x\in X$. Thus the question of whether global homothety implies \eqref{eq:question-gauge} reduces to that of whether $\phi$ is necessarily constant.

The appearance of the scalar factor $e^{\phi(x)-\phi(o)}$ in \eqref{eq:intro-gauge} reflects the invariance of the Hilbert metric under independent positive rescalings of the measures. The Fisher form $\mathcal I$ detects this factor through the identity
\begin{align}
\operatorname{tr}_g \mathcal I=h^2-|\grad\phi|^2
\end{align}
of Lemma~\ref{cor:balance}. In particular, constancy of the Fisher trace implies constancy of $\phi$, without any additional minimality hypothesis.

\begin{theorem}\label{thm:D}
Let $(X,g)$ be a homogeneous pinched Hadamard manifold and let $h>0$. Then $\delta_\omega=2h\,d$ if and only if $X$ is asymptotically harmonic with horospherical mean curvature $h$.
\end{theorem}

For Heintze groups $\mathbb R^k\rtimes_D\mathbb R$ with positive definite symmetric derivation $D$ and the metric described in Section~\ref{sec:heintze}, global homothety forces $D$ to be scalar and hence the metric to have constant sectional curvature (Corollary~\ref{cor:abelianheintze}).

Without assuming homogeneity, Theorem~\ref{thm:E} recovers $\phi$ up to an additive constant from the determinant of the difference of the unstable and stable Riccati operators.

\begin{theorem}\label{thm:E}
Let $(X,g)$ be a pinched Hadamard manifold of dimension $n\ge2$ with pinching constants $0<a\le b$ as in \eqref{eq:pinching}. Suppose that $\delta_\omega=2h\,d$ for a constant $h>0$. Fix $o\in X$, let $\phi$ be any function satisfying \eqref{eq:intro-gauge}, let $\pi:SX\to X$ be the unit tangent bundle projection, and let $U_v,S_v:v^\perp\to v^\perp$ be the unstable and stable Riccati operators. There is a constant $C>0$ such that
\begin{align}\label{eq:intro-det}
\det\bigl(U_v-S_v\bigr)=C\,e^{4\phi(\pi v)}\qquad(v\in SX),
\end{align}
where the determinant is taken on $v^\perp$. In particular,
\begin{align}\label{eq:intro-gaugeosc}
\osc_{x\in X}\phi(x)\le\frac{n-1}{4}\log\frac ba.
\end{align}
If $\dim X=3$, then $X$ has constant sectional curvature $-h^2/4$.
\end{theorem}

On an asymptotically harmonic manifold the determinant in \eqref{eq:intro-det} is invariant under the geodesic flow. This observation is attributed in \cite[Lemma~28]{Zimmer} to \cite{HKS,SS}, and it is used for manifolds with reversible horospherical mean curvature in \cite{KPP}.

\begin{theorem}\label{thm:F}
Let $(X,g)$ be a pinched Hadamard manifold of dimension $n\ge2$. Suppose $\delta_\omega=2h\,d$ for a constant $h>0$. There are constants $c_0,C_0>0$ such that
\begin{align}\label{eq:intro-area}
c_0e^{hr}\le\operatorname{Area}_g(\partial B(x,r))\le C_0e^{hr}
\end{align}
for every $x\in X$ and $r\ge2$, where $B(x,r)$ is the open metric ball and $\operatorname{Area}_g$ is the $(n-1)$-dimensional Riemannian measure. If a discrete group of isometries acts freely and properly discontinuously on $X$ with finite-volume quotient, then for any $o\in X$ the function $\phi$ of \eqref{eq:intro-gauge} is constant and $X$ is asymptotically harmonic with horospherical mean curvature $h$.
\end{theorem}

Thus global homothety implies \eqref{eq:question-gauge} for homogeneous manifolds, manifolds admitting finite-volume quotients, surfaces, and three-manifolds. Theorems~\ref{thm:isotropicwarp} and~\ref{thm:compactperturb} show that global homothety forces constant sectional curvature for isotropic warped products and for compact perturbations of real hyperbolic space, respectively. It remains open whether the bounded function $\phi$ of Theorem~\ref{thm:C} is necessarily constant on every pinched Hadamard manifold on which global homothety holds.

In dimension two, infinitesimal homothety alone forces constant curvature (Theorem~\ref{thm:surfaces}). Whether it forces local symmetry on closed negatively curved manifolds of dimension at least three remains open. Under infinitesimal homothety the convex bodies $\mathcal C_x$ have constant width. On a closed quotient, suppose in addition that the harmonic Funk function is $C^3$ off the zero section and strongly convex, and that $q_x(\pa X)=\pa\mathcal C_x$ for every $x\in X$. Theorem~\ref{thm:reverse} expresses the asymptotic mean reverse length defect of Funk geodesics in terms of the surface areas and volumes of the bodies $\mathcal C_x$. The defect vanishes precisely when the quotient is locally symmetric.

\begin{samepage}
\emph{Historical note.}
Around 1999, Tatiana Toro suggested adapting her work with Carlos Kenig \cite{KT97,KT99}, relating asymptotically optimal doubling properties of harmonic measure on Euclidean domains to the regularity of their boundaries, to the setting of manifolds of pinched negative curvature, using the results of Anderson and Schoen \cite{AS}. At the time I was unable to bring the requisite analytic tools to bear on the problem, and in my hands the project foundered. It is satisfying to return to it now, albeit in a modified form.
\par\end{samepage}

\section{Geometric and analytic preliminaries}\label{sec:prelim}

Let $(X,g)$ be a pinched Hadamard manifold of dimension $n\ge2$. Fix constants $0<a\le b$ such that
\begin{align}\label{eq:pinching}
-b^2\le\sec_g(\sigma)\le-a^2<0
\end{align}
for every tangent two-plane $\sigma$. Write $\nabla$ for the Levi-Civita connection of $g$. The curvature conventions are $R(Y,Z)W=\nabla_Y\nabla_ZW-\nabla_Z\nabla_YW-\nabla_{[Y,Z]}W$ and $\sec_g(Y,Z)=-g(R(Y,Z)Y,Z)$ for orthonormal $Y,Z$.

Write $\langle\cdot,\cdot\rangle$ for $g_x$ on $T_xX$ and $Y^\flat=\langle Y,\cdot\rangle$ for the covector dual to $Y\in T_xX$. The norm $|\cdot|$ of a tensor is the one induced by $g$ by complete contraction, so that its square is the sum of the squares of the components of the tensor in an orthonormal frame. In particular, if $L$ is an endomorphism of a subspace of $T_xX$, then $|L|^2=\operatorname{tr}(L^*L)$, where $L^*$ is the metric adjoint. Write $\|L\|$ for the operator norm. For $\lambda\in T_x^*X$, let $\lambda^\sharp$ be the vector characterized by $\langle\lambda^\sharp,Y\rangle=\lambda(Y)$ for all $Y\in T_xX$. For $f\in C^2(X)$, write $\grad f=(df)^\sharp$. The \emph{Hessian} $\nabla^2f=\nabla df$ is a symmetric bilinear form. The covariant derivative $\nabla\grad f$ of the gradient is the self-adjoint endomorphism $Y\mapsto\nabla_Y\grad f$. Thus $\nabla^2 f(Y,Z)=\langle(\nabla\grad f)Y,Z\rangle$ and $\Delta f=\operatorname{div}_g\grad f=\operatorname{tr}(\nabla\grad f)$. Let $d=d_g$ and let $B(x,r)$ be the open metric ball of radius $r$ centered at $x$.

Let $\pi:SX\to X$ be the unit tangent bundle projection. For $v\in S_xX$ let $\gamma_v:\mathbb R\to X$ be the geodesic with $\gamma_v'(0)=v$. The geodesic flow is $\varphi_t(v)=\gamma_v'(t)$, its generator is $\Xf$, and the flip is $\iota(v)=-v$. For a function on $TX$ or $SX$, the notations $f(v)$ and $f(x,v)$ are used interchangeably when $v$ lies in the corresponding fiber over $x$.

The visual boundary $\pa X$ consists of equivalence classes of unit-speed geodesic rays, two rays being equivalent if their distance at equal times remains bounded. The cone topology makes $\overline X=X\cup\pa X$ compact. Throughout, $\overline X$ and $\pa X$ carry this topology, and limits such as $z\to\xi$ with $z\in X$ and $\xi\in\pa X$ are taken in it. Every isometry of $X$ extends to a homeomorphism of $\overline X$, denoted by the same letter. For a unit-speed geodesic $\gamma:\mathbb R\to X$, write $\gamma(+\infty)\in\pa X$ for the class of the ray $t\mapsto\gamma(t)$, $t\ge0$, and $\gamma(-\infty)\in\pa X$ for the class of the ray $t\mapsto\gamma(-t)$, $t\ge0$. These are the limits of $\gamma(t)$ in $\overline X$ as $t\to\pm\infty$, and they are called the \emph{endpoints} of $\gamma$. Write $\xi_\pm(v)=\gamma_v(\pm\infty)$. For $x\in X$ and $\xi\in\pa X$ there is a unique $v_{x,\xi}\in S_xX$ with $\xi_+(v_{x,\xi})=\xi$. The map $(x,\xi)\mapsto v_{x,\xi}$ is a homeomorphism from $X\times\pa X$ onto $SX$ with inverse $v\mapsto(\pi v,\xi_+(v))$. Each ordered pair $(\xi,\eta)$ of distinct points of $\pa X$ determines a unit-speed geodesic from $\xi$ to $\eta$, unique up to translation of its parameter. Write $\pa^2X$ for the space of these ordered pairs.

For $x,y\in X$ and $\xi\in\pa X$, the Busemann cocycle and its gradient in the first variable are given by
\begin{align}\label{eq:busemann}
\beta_\xi(x,y)=\lim_{z\to\xi}\bigl(d(x,z)-d(y,z)\bigr),\qquad \grad_x\beta_\xi(x,y)=-v_{x,\xi},
\end{align}
where $z\in X$ tends to $\xi$. For all $x,y,z\in X$ the cocycle identity is $\beta_\xi(x,z)=\beta_\xi(x,y)+\beta_\xi(y,z)$. Fix a base point $o\in X$. The Busemann function $B_\xi$ normalized at $o$ satisfies
\begin{align}
B_\xi(x)=\beta_\xi(x,o),\qquad \beta_\xi(x,y)=B_\xi(x)-B_\xi(y).
\end{align}
Changing $o$ adds a constant to $B_\xi$. For each $\xi\in\pa X$, $B_\xi$ is of class $C^2$ and $a\,g_x\le(\nabla^2B_\xi)_x\le b\,g_x$ on $v_{x,\xi}^\perp$ \cite{HIH}. Since $|\grad B_\xi|=1$, the endomorphism $(\nabla\grad B_\xi)_x$ annihilates $v_{x,\xi}$ and preserves $v_{x,\xi}^\perp$.

The \emph{horospheres} centered at $\xi$ are the level sets of $B_\xi$. Their mean curvature is taken to be the divergence of the unit normal field $\grad B_\xi$, without division by $n-1$. For $v\in S_xX$ let $H(x,v)$ denote the mean curvature at $x$ of the horosphere through $x$ centered at $\xi_+(v)$. Its chosen normal at $x$ is $-v$. Thus
\begin{align}\label{eq:meancurv}
H(x,v)=(\Delta B_{\xi_+(v)})(x)\in[(n-1)a,(n-1)b].
\end{align}
The manifold $X$ is \emph{asymptotically harmonic} if $H$ is constant on $SX$.

The Gromov product based at $o \in X$,
\begin{align}
(x|y)_o=\tfrac12\bigl(d(o,x)+d(o,y)-d(x,y)\bigr),
\end{align}
extends continuously to $\overline X\times\overline X$ with values in $[0,+\infty]$ and is infinite precisely on the diagonal of $\pa X$. Indeed, $(X,a\,d)$ is a proper $\mathrm{CAT}(-1)$ space, so its Gromov product extends continuously by \cite[Proposition~3.4.2, p.~32]{BuSc}. This product is $a$ times the one for $d$. In particular,
\begin{align}
\beta_\eta(z,o)=d(o,z)-2(z|\eta)_o
\end{align}
for $z\in X$ and $\eta\in\pa X$.

Fix $v\in S_xX$. To a vector $A\in T_vSX$ associate a pair $(Y,Z)$ as follows. Choose a smooth curve $w$ in $SX$ with $w(0)=v$ and $w'(0)=A$, and put $\gamma=\pi\circ w$. Regard $w$ as a section of $\gamma^*TX$ and denote the pullback connection by $\gamma^*\nabla$. Set
\begin{align}
Y=d\pi_v(A)=\gamma'(0),\qquad
Z=\bigl((\gamma^*\nabla)_{\partial_s}w\bigr)(0).
\end{align}
In a local frame, $Z$ depends only on the values and first derivatives at zero of the base coordinates and the components of $w$, hence only on $A$. Differentiating $\langle w,w\rangle=1$ gives $Z\perp v$. The resulting linear map $T_vSX\to T_xX\oplus v^\perp$ is an isomorphism. Indeed, if $Y=0$, then $A\in T_vS_xX$ and $Z$ is its image under the usual identification $T_vS_xX=v^\perp$. This proves injectivity, and the dimensions agree.

Write $A=(Y,Z)$ in this splitting. Its horizontal and vertical components in $T_vSX$ are $(Y,0)$ and $(0,Z)$, respectively. Under the identifications of the summands with $T_xX$ and $v^\perp$, these components are represented by $Y$ and $Z$. The vector $(Y,0)$ is the velocity at zero of the parallel lift of $\gamma$ through $v$, and $(0,Z)$ is tangent to the fiber $S_xX$. The Sasaki metric is the orthogonal direct sum of $g_x$ on $T_xX$ and its restriction to $v^\perp$.

The canonical contact form $\alpha_g$ on $SX$ is defined by $(\alpha_g)_v(A)=\langle v,d\pi_v(A)\rangle$. Consequently
\begin{align}
(\alpha_g)_v(Y,Z)=\langle v,Y\rangle,\qquad
\ker\bigl((\alpha_g)_v\bigr)=v^\perp\oplus v^\perp.
\end{align}
Since $\gamma_v'$ is parallel along $\gamma_v$, the generator of the geodesic flow is $\Xf_v=(v,0)$. The differential of the flip is $d\iota_v(Y,Z)=(Y,-Z)$.

Write $\xi=\xi_+(v)$. The weak stable leaf $W^s(v)$ is the image of the section $z\mapsto v_{z,\xi}=-\grad B_\xi(z)$ of $SX$. Its restriction to the horosphere $B_\xi^{-1}(B_\xi(x))$ has image the strong stable leaf $W^{ss}(v)$. The weak and strong unstable leaves are $W^u(v)=\iota(W^s(-v))$ and $W^{uu}(v)=\iota(W^{ss}(-v))$. All four foliations are continuous and their leaves are $C^1$ submanifolds. Indeed, in the coordinates $(z,\xi)$ on $SX$ the weak stable leaves are the level sets of the map $(z,\xi)\mapsto\xi$, and the strong stable leaves are the level sets of the map $(z,\xi)\mapsto\bigl(\xi,B_\xi(z)\bigr)$. Near a point $(z_0,\xi_0)$, choose coordinates $(z^1,\dots,z^n)$ on $X$ with $\partial B_{\xi_0}/\partial z^1\ne0$ at $z_0$, which is possible since $|\grad B_{\xi_0}|=1$. Joint continuity of $B_\xi(z)$ and its gradient shows that $z^1\mapsto B_\xi(z)$ is strictly monotone on a product neighborhood of $(z_0,\xi_0)$, with continuous inverse. Hence $(B_\xi(z),z^2,\dots,z^n,\xi)$ are coordinates there in which the strong stable leaves are the sets where $\xi$ and $B_\xi(z)$ are constant. The flip gives the unstable foliations.

The differential at $x$ of $z\mapsto v_{z,\xi}$ sends $Y\in T_xX$ to $(Y,-(\nabla\grad B_\xi)_xY)$. Restricting this differential to $v^\perp$ gives the description of the strong stable distribution, and applying the flip gives that of the strong unstable distribution. Thus
\begin{align}\label{eq:riccati}
E^{ss}(v)=T_vW^{ss}(v)&=\{(Y,S_vY):Y\in v^\perp\}, &
S_v&=-(\nabla\grad B_{\xi_+(v)})_x|_{v^\perp},\\
\label{eq:riccati2}
E^{uu}(v)=T_vW^{uu}(v)&=\{(Y,U_vY):Y\in v^\perp\}, &
U_v&=(\nabla\grad B_{\xi_-(v)})_x|_{v^\perp}.
\end{align}
Thus $T_vW^s(v)=E^{ss}(v)\oplus\mathbb R\Xf_v$ and $T_vW^u(v)=E^{uu}(v)\oplus\mathbb R\Xf_v$. The stable and unstable Riccati operators $S_v$ and $U_v$ are self-adjoint on $v^\perp$ and satisfy $S_{-v}=-U_v$.

Let $I$ denote the identity endomorphism of $v^\perp$. For self-adjoint endomorphisms $L_1,L_2$ of $v^\perp$, write $L_1\le L_2$ if $\langle L_1Y,Y\rangle\le\langle L_2Y,Y\rangle$ for every $Y\in v^\perp$. The bounds on $\nabla^2B_\xi$ and the definition of $H$ give
\begin{align}
-bI&\le S_v\le-aI, & aI&\le U_v\le bI,\\
H(x,v)&=-\operatorname{tr}S_v, & H(x,-v)&=\operatorname{tr}U_v.
\end{align}
In particular $U_v-S_v\ge 2aI$, so the two graphs are complementary in $\ker(\alpha_g)_v$.

The curvature endomorphism $\mathcal R_v$ of $v^\perp$ is defined by $\mathcal R_vY=R(Y,v)v$. Its trace is $\operatorname{Ric}(v,v)$. Along $\gamma_v$ write $S(t)=S_{\varphi_t v}$, $U(t)=U_{\varphi_t v}$, and $\mathcal R(t)=\mathcal R_{\varphi_t v}$. A prime denotes covariant differentiation along $\gamma_v$.

A \emph{Jacobi field} along $\gamma_v$ is a vector field $V$ satisfying $V''+R(V,\gamma_v')\gamma_v'=0$. A \emph{Jacobi operator} along $\gamma_v$ is a family of linear maps $J(t):v^\perp\to\gamma_v'(t)^\perp$ such that $t\mapsto J(t)Y$ is a Jacobi field for every $Y\in v^\perp$. Thus $J''+\mathcal RJ=0$. Parallel transport along $\gamma_v$ identifies all the normal spaces with $v^\perp$. Products, inverses, and determinants of operators at different times are understood using this identification.

For $A=(Y,Z)\in T_vSX$, variation of the initial data gives $d(\varphi_t)_v A=(V(t),V'(t))$, where $V$ is the Jacobi field with $V(0)=Y$ and $V'(0)=Z$. Let $J^s_v$ and $J^u_v$ denote the \emph{stable} and \emph{unstable Jacobi operators} along $\gamma_v$. Both have value $I$ at zero, and their initial derivatives are $S_v$ and $U_v$, respectively. The flow carries $W^{ss}(v)$ onto $W^{ss}(\varphi_t v)$ since $B_\xi(\gamma_w(t))=B_\xi(\pi w)-t$ whenever $\xi_+(w)=\xi$. The analogous assertion for $W^{uu}$ follows by the flip. Invariance of the tangent graphs therefore gives $(J^s_v)'=SJ^s_v$ and $(J^u_v)'=UJ^u_v$ in parallel frames. The restriction of $d(\varphi_t)_v$ to each graph is an isomorphism onto the corresponding graph at $\varphi_t v$. Projection onto the first summand thus shows that both Jacobi operators are invertible at every time. For either pair $(J,L)=(J^s_v,S)$ or $(J^u_v,U)$, differentiation of $L=J'J^{-1}$ gives
\begin{align}\label{eq:riccatieq}
L'+L^2+\mathcal R=0.
\end{align}
The bounds on $S$ and $U$ applied to $(|J(t)Y|^2)'=2\langle L(t)J(t)Y,J(t)Y\rangle$ for $Y\in v^\perp$ in parallel frames yield
\begin{align}\label{eq:stablejacobi}
\|J^s_v(t)\|\le e^{-at},\qquad \|J^u_v(t)^{-1}\|\le e^{-at}\qquad(t\ge0).
\end{align}
On $E^{ss}(v)$ the Sasaki operator norm of $d(\varphi_t)_v$ is therefore at most $\sqrt{1+b^2}\,e^{-at}$ for $t\ge0$. Write $d_{SX}$ for the distance on $SX$ induced by the Sasaki metric. Applying this estimate to a piecewise $C^1$ path in $W^{ss}(v)$ of Sasaki length $\ell$ joining $v$ to $w$ gives
\begin{align}\label{eq:sasakicontract}
d_{SX}(\varphi_tv,\varphi_tw)\le\sqrt{1+b^2}\,e^{-at}\,\ell\qquad(t\ge0).
\end{align}
In particular, $d_{SX}(\varphi_tv,\varphi_tw)\to0$ as $t\to+\infty$ for every $w\in W^{ss}(v)$.

By \eqref{eq:riccati} and \eqref{eq:riccati2}, Lemma~\ref{lem:riccontinuity} implies that the distributions $E^{ss}$ and $E^{uu}$ are continuous.

\begin{lemma}\label{lem:riccontinuity}
Let $(X,g)$ be a pinched Hadamard manifold and let $\pi:SX\to X$ be the unit tangent bundle projection. Let $\mathcal E\subset\pi^*TX$ be the vector subbundle with fiber $\mathcal E_v=v^\perp\subset T_{\pi v}X$. The stable and unstable Riccati operators $S_v$ and $U_v$ defined by \eqref{eq:riccati} and \eqref{eq:riccati2} are continuous sections of $\operatorname{End}(\mathcal E)$.
\end{lemma}

\begin{proof}
Fix $T>0$. Since $X$ has no conjugate points, there is a unique Jacobi operator $J_{v,T}$ along $\gamma_v$ with $J_{v,T}(0)=I$ and $J_{v,T}(T)=0$. Write $S_v^{(T)}=J_{v,T}'(0)$. In a parallel orthonormal frame put
\begin{align}
\Lambda_v(t)=\int_0^t\bigl(J^s_v(s)^*J^s_v(s)\bigr)^{-1}\,ds.
\end{align}
The operator $\Lambda_v(T)$ is positive definite. Since $(J^s_v)'=SJ^s_v$ and $S$ is self-adjoint, differentiation gives $J^s_v\Lambda_v''+2(J^s_v)'\Lambda_v'=0$. Thus $J^s_v\Lambda_v$ solves the Jacobi equation. The endpoint conditions give
\begin{align}
J_{v,T}(t)=J^s_v(t)\bigl(I-\Lambda_v(t)\Lambda_v(T)^{-1}\bigr).
\end{align}
By \eqref{eq:stablejacobi}, $\Lambda_v'(t)\ge e^{2at}I$ for $t\ge0$. Differentiating the formula for $J_{v,T}$ at zero and using this bound gives
\begin{align}\label{eq:finitejac}
S_v^{(T)}=S_v-\Lambda_v(T)^{-1},\qquad
\|S_v^{(T)}-S_v\|\le\frac{2a}{e^{2aT}-1}.
\end{align}
For fixed $T$ the solution of the two-point boundary problem depends continuously on $v$ by continuous dependence for the Jacobi equation and the absence of conjugate points, so $v\mapsto S_v^{(T)}$ is continuous. By \eqref{eq:finitejac}, $S$ is a uniform limit of continuous sections, hence continuous. The continuity of $U$ follows from $U_v=-S_{-v}$.
\end{proof}

For $x,y\in X$ and $\xi\in\pa X$ define the Poisson kernel, the relative Poisson kernel, and the \emph{score}, respectively, by
\begin{align}\label{eq:poisson}
P_o(x,\xi)=\frac{d\omega_x}{d\omega_o}(\xi),\qquad K(x,y,\xi)=\frac{P_o(x,\xi)}{P_o(y,\xi)}=\frac{d\omega_x}{d\omega_y}(\xi),\qquad q_x(\xi)=\grad_x\log P_o(x,\xi).
\end{align}
Here the Radon--Nikodym derivatives are their positive continuous representatives. The term score is taken from statistics, where it denotes the gradient of the logarithm of a probability density with respect to the parameter of a family of probability measures. Here the family is $x\mapsto\omega_x$, with parameter $x\in X$ and densities $P_o(x,\cdot)$ relative to $\omega_o$. Write $u_\xi=\log P_o(\cdot,\xi)$. Changing $o$ adds a constant to $u_\xi$, so both $K$ and $q_x(\xi)=\grad u_\xi(x)$ are independent of $o$.

Let $\Green$ be the minimal positive Green function of $-\Delta$, normalized by $-\Delta\Green(x,\cdot)=\delta_x$ in the sense of distributions. Every isometry $s$ of $X$ satisfies $\Green(sx,sy)=\Green(x,y)$ for $x\ne y$ and $\omega_{sx}=s_*\omega_x$. Consequently
\begin{align}
P_{so}(sx,s\xi)=P_o(x,\xi),\qquad K(sx,sy,s\xi)=K(x,y,\xi),\qquad
q_{sx}(s\xi)=ds_x(q_x(\xi)).
\end{align}
Likewise $\beta_{s\xi}(sx,sy)=\beta_\xi(x,y)$. Differentiating twice shows that for $v\in S_xX$ the isometry $ds_x:v^\perp\to(ds_xv)^\perp$ intertwines $S_v$ with $S_{ds_xv}$ and $U_v$ with $U_{ds_xv}$.

The identification of the Martin and visual boundaries by Ancona and Anderson--Schoen \cite{Ancona,AS} gives
\begin{align}\label{eq:martin}
P_o(x,\eta)=\lim_{z\to\eta}\frac{\Green(x,z)}{\Green(o,z)}.
\end{align}
The function $P_o(\cdot,\eta)$ is the \emph{Martin kernel} with pole $\eta$ normalized at $o$. Thus $K(x,y,\eta)=P_y(x,\eta)$ is the value at $x$ of the Martin kernel with pole $\eta$ normalized at $y$. The Martin kernel with pole $\eta$ is harmonic and tends to zero at every point of $\pa X$ distinct from $\eta$ \cite{Ancona,AS}. Since $\operatorname{Ric}\ge-(n-1)b^2g$, the sharp global form of the Cheng--Yau gradient estimate \cite{CY,Yau} given in \cite[Lemma~2.1]{LiWang} (see also \cite[Theorem~1]{Munteanu} for a sharper local estimate), applied to the positive harmonic function $P_o(\cdot,\xi)$, yields
\begin{align}\label{eq:yau}
|q_x(\xi)|\le(n-1)b.
\end{align}
The function $P_o$ is continuous on $X\times\pa X$ \cite{Ancona,AS}. Lemma~\ref{lem:jointcont} extends this continuity to the derivatives in the first variable.

\begin{lemma}\label{lem:jointcont}
Let $(X,g)$ be a pinched Hadamard manifold and let $o\in X$. For every integer $j\ge0$, the $j$-th covariant derivative of $P_o(\cdot,\xi)$ at $x$ depends continuously on $(x,\xi)\in X\times\pa X$, and the same holds for $\log P_o(\cdot,\xi)$. Equivalently, if $\xi_i\to\xi$ in $\pa X$, then $P_o(\cdot,\xi_i)\to P_o(\cdot,\xi)$ and $\log P_o(\cdot,\xi_i)\to\log P_o(\cdot,\xi)$ in $C^j$ on every compact subset of $X$. In particular, the score $q_x(\xi)$ depends continuously on $(x,\xi)\in X\times\pa X$.
\end{lemma}

\begin{proof}
Let $\xi_i\to\xi$ in $\pa X$. The functions $P_o(\cdot,\xi_i)$ are positive, harmonic, and equal to $1$ at $o$, so by the Harnack inequality they are bounded on each compact subset of $X$ uniformly in $i$. Interior elliptic estimates for harmonic functions then bound their covariant derivatives of each order on each compact subset of $X$ uniformly in $i$. By the Arzel\`a--Ascoli theorem, every subsequence has a further subsequence that converges in $C^j$ on compact subsets, and its limit is $P_o(\cdot,\xi)$ by the continuity of $P_o$. Hence $P_o(\cdot,\xi_i)\to P_o(\cdot,\xi)$ in $C^j$ on compact subsets. Joint continuity of the derivatives follows, and the assertions for $\log P_o$ follow from positivity.
\end{proof}

The \emph{Na\"im kernel} based at $o$ is the function on $\pa^2X$ given by the joint limit
\begin{align}\label{eq:naim}
\Theta_o(\zeta,\eta)=\lim_{\substack{w\to\zeta\\z\to\eta}}
\frac{\Green(w,z)}{\Green(w,o)\,\Green(o,z)},
\end{align}
where $w,z\in X$ approach $\zeta,\eta$ independently. Kaimanovich \cite[Section~4.3, Remark~2, (4.23)]{Kai} first takes the limit as $z\to\eta$ and then the lower limit as $w\to\zeta$, and notes finiteness for $\zeta\ne\eta$. For universal covers of closed negatively curved manifolds, Hamenst\"adt \cite[Lemma~2.1]{Ham96} proves existence of the joint limit and continuity off the diagonal. With $\epsilon=\delta_0$ in her notation, her function $\beta_\epsilon$ on pairs of distinct unit vectors at $o$ is $\tfrac12\log\Theta_o$ evaluated at their forward endpoints.

Lemma~\ref{lem:naim} establishes the joint limit and continuity on an arbitrary pinched Hadamard manifold. The key is that the boundary oscillation estimate in Lemma~\ref{lem:bhp} is uniform in the pair of positive harmonic functions. This permits its application in each variable while the other also tends to the boundary. The oscillation argument follows Anderson--Schoen \cite[Section~6]{AS}.

\begin{lemma}\label{lem:bhp}
Let $(X,g)$ be a pinched Hadamard manifold. Let $\eta\in\pa X$ and let $\mathcal U$ be an open neighborhood of $\eta$ in $\overline X$. There are a point $z_0\in\mathcal U\cap X$, a constant $C_{\mathrm H}>1$, a decreasing sequence $(\mathcal U_j)_{j\ge1}$ of open neighborhoods of $\eta$ in $\overline X$ contained in $\mathcal U$, and nonnegative numbers $\varepsilon_j\to0$ with the following property. If $u_1$ and $u_2$ are positive harmonic functions on $\mathcal U\cap X$ that tend to zero at every point of $\mathcal U\cap\pa X$, then
\begin{align}\label{eq:bhp-harnack}
&C_{\mathrm H}^{-1}\,\frac{u_1(z_0)}{u_2(z_0)}\le\frac{u_1(z)}{u_2(z)}\le C_{\mathrm H}\,\frac{u_1(z_0)}{u_2(z_0)}&& (z\in\mathcal U_1\cap X),\\
\label{eq:bhp-osc}
&\sup_{z,z'\in\mathcal U_j\cap X}\left|\frac{u_1(z)}{u_2(z)}-\frac{u_1(z')}{u_2(z')}\right|\le\varepsilon_j\,\frac{u_1(z_0)}{u_2(z_0)}&& (j\ge1).
\end{align}
In particular $u_1/u_2$ has a finite positive limit at $\eta$.
\end{lemma}

\begin{proof}
The closed rough half-spaces $\mathcal H^t=\{z\in\overline X:(z|\eta)_o\ge t\}$, for $t>0$, form a neighborhood basis of $\eta$. Choose $t>0$ with $\mathcal H^t\subset\mathcal U$. For $s>0$, call a pair $(f_1,f_2)$ of functions \emph{admissible on $\mathcal H^s$} if $f_1$ and $f_2$ are positive and continuous on $\mathcal H^s\cap X$, harmonic in its interior, and tend to zero at every point of $\mathcal H^s\cap\pa X$. The strong boundary Harnack inequality of \cite[Fact~2.4]{BHbounded}, which applies by \cite[Remark~2.5]{BHbounded}, provides constants $t_0>0$ and $C_{\mathrm H}>1$ such that, for every $s>0$ and every pair $(f_1,f_2)$ admissible on $\mathcal H^s$,
\begin{align}\label{eq:bhp-fact}
&\frac{f_1(z)}{f_2(z)}\le C_{\mathrm H}\,\frac{f_1(z')}{f_2(z')}&& (z,z'\in\mathcal H^{s+t_0}\cap X).
\end{align}
Put $\mathcal H_j=\mathcal H^{t+jt_0}$ for $j\ge0$, let $\mathcal U_j$ be the interior of $\mathcal H_j$ in $\overline X$ for $j\ge1$, and choose $z_0\in\mathcal U_1\cap X$. The pair $(u_1,u_2)$ is admissible on $\mathcal H_0$, so \eqref{eq:bhp-fact}, applied with $z'=z_0$ and with $z=z_0$, gives \eqref{eq:bhp-harnack} on $\mathcal H_1\cap X$. For $j\ge1$ put $m_j=\inf_{z\in\mathcal H_j\cap X}(u_1/u_2)(z)$ and $M_j=\sup_{z\in\mathcal H_j\cap X}(u_1/u_2)(z)$, which are finite and positive by \eqref{eq:bhp-harnack}. For $\epsilon>0$, the pairs $(u_1-m_ju_2+\epsilon u_2,u_2)$ and $(M_ju_2-u_1+\epsilon u_2,u_2)$ are admissible on $\mathcal H_j$. Applying \eqref{eq:bhp-fact} to each of them, taking the supremum over $z$ and the infimum over $z'$ in $\mathcal H_{j+1}\cap X$, and letting $\epsilon\downarrow0$ gives
\begin{align}\label{eq:bhp-step}
M_{j+1}-m_j\le C_{\mathrm H}(m_{j+1}-m_j),\qquad M_j-m_{j+1}\le C_{\mathrm H}(M_j-M_{j+1}).
\end{align}
Adding the two inequalities gives $M_{j+1}-m_{j+1}\le\frac{C_{\mathrm H}-1}{C_{\mathrm H}+1}(M_j-m_j)$. Since $M_1\le C_{\mathrm H}\,u_1(z_0)/u_2(z_0)$ by \eqref{eq:bhp-harnack}, the bound \eqref{eq:bhp-osc} holds with $\varepsilon_j=C_{\mathrm H}\bigl(\frac{C_{\mathrm H}-1}{C_{\mathrm H}+1}\bigr)^{j-1}$. These bounds are independent of the pair $(u_1,u_2)$. The nested intervals $[m_j,M_j]$ shrink to a single point of $(0,\infty)$, which is the limit of $u_1/u_2$ at $\eta$.
\end{proof}

\begin{lemma}\label{lem:naim}
Let $(X,g)$ be a pinched Hadamard manifold. Let $o\in X$. For $\zeta\ne\eta$ in $\pa X$ the joint limit in \eqref{eq:naim} exists and is finite and positive. The function $\Theta_o$ is symmetric and continuous on $\pa^2X$. For every $x\in X$,
\begin{align}\label{eq:naimchange}
\Theta_x(\zeta,\eta)=\frac{\Theta_o(\zeta,\eta)}{P_o(x,\zeta)\,P_o(x,\eta)}.
\end{align}
For every isometry $s$ of $X$,
\begin{align}\label{eq:naimequiv}
\Theta_{so}(s\zeta,s\eta)=\Theta_o(\zeta,\eta).
\end{align}
Consequently the measure $\Theta_o(\zeta,\eta)\,d\omega_o(\zeta)\,d\omega_o(\eta)$ on $\pa^2X$, called the \emph{harmonic current}, does not depend on $o$ and is invariant under the isometries of $X$. For $\xi,\eta,\zeta\in\pa X$ with $\zeta\notin\{\xi,\eta\}$,
\begin{align}\label{eq:bhp}
\lim_{z\to\zeta}\frac{P_o(z,\eta)}{P_o(z,\xi)}=\frac{\Theta_o(\zeta,\eta)}{\Theta_o(\zeta,\xi)}.
\end{align}
\end{lemma}

\begin{proof}
For distinct $w,z\in X\setminus\{o\}$ put
\begin{align}\label{eq:naimF}
\Phi(w,z)=\frac{\Green(w,z)}{\Green(w,o)\,\Green(o,z)}.
\end{align}
By the symmetry of $\Green$, $\Phi(w,z)=\Phi(z,w)$. Fix $\zeta\ne\eta$ and choose neighborhoods $\mathcal V$ of $\zeta$ and $\mathcal U$ of $\eta$ in $\overline X$ with disjoint closures that do not contain $o$. Lemma~\ref{lem:bhp} applied to $(\eta,\mathcal U)$ gives $z_0$, $C_{\mathrm H}$, $\mathcal U_j$, and $\varepsilon_j$. Applied to $(\zeta,\mathcal V)$ it gives $w_0$, $C_{\mathrm H}'$, $\mathcal V_j$, and $\varepsilon_j'$.

Let $w\in\mathcal V\cap X$. The functions $z\mapsto\Green(w,z)/\Green(w,o)$ and $z\mapsto\Green(o,z)$ are positive and harmonic on $\mathcal U\cap X$, and tend to zero at every point of $\mathcal U\cap\pa X$ by \cite[Fact~2.2(b)]{BHbounded}. Their quotient is $\Phi(w,\cdot)$, so \eqref{eq:bhp-osc} gives
\begin{align}\label{eq:naim1}
\left|\Phi(w,z)-\Phi(w,z')\right|\le\varepsilon_j\,\Phi(w,z_0)\qquad(w\in\mathcal V\cap X,\ z,z'\in\mathcal U_j\cap X).
\end{align}
By the symmetry of $\Phi$ the same argument in the first variable gives
\begin{align}\label{eq:naim2}
\left|\Phi(w,z)-\Phi(w',z)\right|\le\varepsilon_j'\,\Phi(w_0,z)\qquad(z\in\mathcal U\cap X,\ w,w'\in\mathcal V_j\cap X).
\end{align}
By \eqref{eq:bhp-harnack}, $\Phi(w,z_0)\le C_{\mathrm H}'\Phi(w_0,z_0)$ for $w\in\mathcal V_1\cap X$ and $\Phi(w_0,z)\le C_{\mathrm H}\Phi(w_0,z_0)$ for $z\in\mathcal U_1\cap X$. Hence, for $w,w'\in\mathcal V_j\cap X$ and $z,z'\in\mathcal U_j\cap X$,
\begin{align}\label{eq:naim3}
\left|\Phi(w,z)-\Phi(w',z')\right|\le\bigl(\varepsilon_jC_{\mathrm H}'+\varepsilon_j'C_{\mathrm H}\bigr)\Phi(w_0,z_0).
\end{align}
As $j\to\infty$ the right-hand side tends to zero, so the Cauchy criterion gives a finite joint limit. The lower bounds in \eqref{eq:bhp-harnack} give
\begin{align}\label{eq:naim5}
\Phi(w,z)\ge(C_{\mathrm H}C_{\mathrm H}')^{-1}\Phi(w_0,z_0)\qquad(w\in\mathcal V_1\cap X,\ z\in\mathcal U_1\cap X),
\end{align}
so the limit is positive. It is symmetric because $\Phi$ is. Since the sets $\mathcal V_j$ and $\mathcal U_j$ are open, \eqref{eq:naim3} passes to the limit and bounds $|\Theta_o(\zeta',\eta')-\Theta_o(\zeta,\eta)|$ by the same quantity for all $\zeta'\in\mathcal V_j\cap\pa X$ and $\eta'\in\mathcal U_j\cap\pa X$. This proves continuity.

For \eqref{eq:naimchange}, write
\begin{align}\label{eq:naim4}
\frac{\Green(w,z)}{\Green(w,x)\,\Green(x,z)}=\Phi(w,z)\,\frac{\Green(o,w)}{\Green(x,w)}\,\frac{\Green(o,z)}{\Green(x,z)}
\end{align}
and let $w\to\zeta$ and $z\to\eta$, using \eqref{eq:martin}. An isometry $s$ of $X$ preserves $\Green$ and extends to a homeomorphism of $\overline X$, so replacing $(w,z,o)$ by $(sw,sz,so)$ in \eqref{eq:naim} gives \eqref{eq:naimequiv}. Since $d\omega_x=P_o(x,\cdot)\,d\omega_o$, \eqref{eq:naimchange} shows that the harmonic current does not depend on the base point. Its invariance under $s$ then follows from \eqref{eq:naimequiv} and $\omega_{so}=s_*\omega_o$.

For fixed $z\in X\setminus\{o\}$, \eqref{eq:martin} gives $\lim_{y\to\eta}\Phi(z,y)=P_o(z,\eta)/\Green(o,z)$. Since the joint limit exists, the iterated limit has the same value. Thus
\begin{align}
\lim_{z\to\zeta}\frac{P_o(z,\eta)}{\Green(o,z)}=\Theta_o(\zeta,\eta)
\qquad(\zeta\ne\eta).
\end{align}
Dividing by the corresponding limit with pole $\xi$ gives \eqref{eq:bhp}, since $\Theta_o(\zeta,\xi)>0$.
\end{proof}

The joint limit in \eqref{eq:naim} agrees with the iterated expression in \cite[(4.23)]{Kai}. Thus the harmonic current of Lemma~\ref{lem:naim} is the measure $\Lambda^*$ of \cite[(4.25)]{Kai}, whose invariance under isometries is noted there.

Let $h>0$ and $o\in X$. The Poisson kernel $P_o$ is called a \emph{Busemann--Poisson kernel} with exponent $h$ if
\begin{align}\label{eq:busemann-poisson}
P_o(x,\xi)=e^{-h\beta_\xi(x,o)}
\end{align}
for every $x\in X$ and $\xi\in\pa X$. The choice of base point is immaterial. If \eqref{eq:busemann-poisson} holds at $o$, then for any $y\in X$ the identity $P_y(x,\xi)=P_o(x,\xi)/P_o(y,\xi)$ and the cocycle identity give $P_y(x,\xi)=e^{-h\beta_\xi(x,y)}$. Lemma~\ref{lem:if} identifies this condition with asymptotic harmonicity with horospherical mean curvature $h$.

Knieper and Peyerimhoff \cite[Theorems~1.4 and~1.5]{KnPe16} obtain a Busemann--Poisson kernel on rank-one asymptotically harmonic manifolds without conjugate points under uniform bounds on $R$ and $\nabla R$. In their setting the exponent is the common mean curvature of the horospheres and the harmonic measures coincide with the visibility measures.

\begin{lemma}\label{lem:if}
Let $(X,g)$ be a pinched Hadamard manifold, $o\in X$, and $h>0$. The following are equivalent.
\begin{enumerate}[label=(\arabic*),ref=(\arabic*)]
\item\label{item:ah-horo} All horospheres in $X$ have mean curvature $h$, that is, $H\equiv h$ on $SX$, or equivalently $\Delta B_\xi=h$ for every $\xi\in\pa X$.
\item\label{item:ah-poisson} The Poisson kernel $P_o$ is a Busemann--Poisson kernel with exponent $h$, that is, \eqref{eq:busemann-poisson} holds for every $x\in X$ and $\xi\in\pa X$.
\end{enumerate}
Either condition implies $q_x(\xi)=h\,v_{x,\xi}$ and $\delta_\omega=2h\,d$.
\end{lemma}

\begin{proof}
Since $|\grad B_\xi|=1$,
\begin{align}
\Delta e^{-hB_\xi}=h(h-\Delta B_\xi)e^{-hB_\xi}.
\end{align}
Thus \ref{item:ah-poisson} implies \ref{item:ah-horo}. Conversely, under \ref{item:ah-horo} the function $e^{-hB_\xi}$ is positive, harmonic, and equal to $1$ at $o$. As $x$ tends to a point $\zeta\in\pa X$ distinct from $\xi$, the Gromov product $(x|\xi)_o$ tends to the finite limit $(\zeta|\xi)_o$, so $\beta_\xi(x,o)=d(o,x)-2(x|\xi)_o$ tends to $+\infty$. Uniqueness of the positive harmonic function equal to $1$ at $o$ and tending to zero at every point of $\pa X\setminus\{\xi\}$ \cite{AS} gives \eqref{eq:busemann-poisson}.

Logarithmic differentiation gives $q_x(\xi)=h\,v_{x,\xi}$. By the cocycle identity, $\log K(x,y,\xi)=-h\beta_\xi(x,y)$. For $x\ne y$ the extremal values $\pm d(x,y)$ of $\beta_\xi(x,y)$ are attained at the endpoints of the geodesic through $x$ and $y$. Hence $\delta_\omega=2h\,d$.
\end{proof}

\begin{lemma}\label{lem:continuousleaf}
Let $\mathcal F_1$ and $\mathcal F_2$ be continuous foliations
of a manifold $N$ of class $C^1$ with $C^1$ leaves and continuous
complementary tangent distributions. Suppose $f:N\to\mathbb R$
is continuous, its restrictions to the leaves of both
foliations are $C^1$, and the leafwise differentials are
continuous sections of $T^*\mathcal F_1$ and
$T^*\mathcal F_2$, respectively. Then $f$ is $C^1$.
\end{lemma}

\begin{proof}
Since $TN=T\mathcal F_1\oplus T\mathcal F_2$, the leafwise
differentials determine a unique continuous one-form $\alpha$
on $N$ whose restriction to each tangent distribution is the
corresponding leafwise differential.

Fix $x\in N$ and choose $C^1$ coordinates centered at $x$ with values in $\mathbb R^p\times\mathbb R^q$, where $p$ and $q$ are the leaf dimensions of $\mathcal F_1$ and $\mathcal F_2$, respectively. By straightening a plaque of $\mathcal F_1$ through $x$ and making a linear change of coordinates, arrange that the plaque is given locally by $\mathbb R^p\times\{0\}$ and that $T_x\mathcal F_2=\{0\}\times\mathbb R^q$. Choose a coordinate ball of radius $r>0$ centered at zero with closure contained in a foliation box for $\mathcal F_2$ in the coordinate domain. By continuity, $r$ can be chosen so that throughout the closed ball the differential of the second projection restricts to an isomorphism on $T\mathcal F_2$ with inverse of norm at most $2$.

Let $y=(u,v)$ with $|y|<r/3$. Lift the path $t\mapsto(1-t)v$, $0\le t\le1$, to the plaque of $\mathcal F_2$ through $y$, starting at $y$. The inverse function theorem gives a unique local lift. Its speed is at most $2|v|$, so it remains in the closed ball of radius $3|y|<r$. At any finite endpoint of its interval of definition it has a limit by the speed bound. The limit belongs to the same plaque because plaques are relatively closed in the foliation box. The inverse function theorem therefore extends the lift up to $t=1$.

The endpoint $z$ has second coordinate zero and satisfies $|z|\le3|y|$. The segment from $0$ to $z$ in the first plaque followed by the reversed lift gives a piecewise $C^1$ path $\gamma$ from $0$ to $y$ of length at most $5|y|$. Along each piece the derivative of $f$ is given by $\alpha$. Regarding $\alpha_x$ as a constant covector in the chosen coordinates gives
\begin{align}
\begin{aligned}
|f(y)-f(x)-\alpha_x(y)|
&=\left|\int_\gamma(\alpha-\alpha_x)\right|\le 5|y|\sup_{w\in\gamma}|\alpha_w-\alpha_x|
=o(|y|)
\end{aligned}
\end{align}
as $y\to x$. Thus $df=\alpha$, and continuity of $\alpha$
implies that $f$ is $C^1$.
\end{proof}

\begin{theorem}[Foulon--Labourie, Benoist--Foulon--Labourie, Besson--Courtois--Gallot]\label{thm:ahrigidity}
Let $M$ be a closed connected Riemannian manifold of dimension $n\ge2$ with negative sectional curvature. If its universal Riemannian cover is asymptotically harmonic, then $M$ is locally symmetric.
\end{theorem}

\begin{proof}
For $n\ge3$ this is \cite[Corollaire~9.18]{BCG}. Its proof uses the smooth conjugacy of geodesic flows obtained by Foulon and Labourie \cite{FL} and the rigidity result \cite[Theorem~9.12]{BCG}. See also \cite{BFL} and \cite[Theorem~1]{Zimmer}.

For $n=2$, let $h$ be the common mean curvature of the horospheres in the universal cover. Since $v^\perp$ is one-dimensional and
$\operatorname{tr}U_v=H(x,-v)=h$, the unstable Riccati
operator is $U_v=hI_{v^\perp}$. The Riccati equation
then gives $\sec_g=-h^2$.
\end{proof}

\section{Harmonic Hilbert and Funk geometry}\label{sec:hilbert}

Let $(X,g)$ be a pinched Hadamard manifold. The maximum and minimum in \eqref{eq:intro-delta} can be expressed in terms of a single weak metric by interchanging $x$ and $y$.

\begin{definition}
For $x,y\in X$ set
\begin{align}\label{eq:defs}
\delta_\omega(x,y)&=\osc_{\xi\in\pa X}\log K(x,y,\xi),\\
\label{eq:defsfunk} D^+(x,y)&=\log\max_{\xi\in\pa X}K(y,x,\xi),\\
\label{eq:defs2} d_{\mathrm{part}}(x,y)&=\max\bigl(D^+(x,y),D^+(y,x)\bigr).
\end{align}
\end{definition}
Here $\delta_\omega(x,y)$ is the Hilbert projective distance between $\omega_x$ and $\omega_y$. The function $D^+$ is called the \emph{harmonic Funk metric}. It satisfies the triangle inequality by the multiplicativity $K(x,z,\xi)=K(x,y,\xi)K(y,z,\xi)$, and it is nonnegative since $K(y,x,\cdot)$ has integral $1$ with respect to $\omega_x$. Thus it is a weak metric in the sense of \cite{PT}. The function $d_{\mathrm{part}}$ is the part (Harnack) metric of Bear \cite{Bear} for the cone of positive harmonic functions, in the sense that
\begin{align}\label{eq:partmetric}
d_{\mathrm{part}}(x,y)=\sup_{\substack{u\in C^2(X),\ u>0\\ \Delta u=0}}\left|\log\frac{u(y)}{u(x)}\right|.
\end{align}
Indeed, for every positive harmonic function $u$ on $X$, the Martin representation shows that $u(y)/u(x)$ is the average of $K(y,x,\xi)$ over $\xi\in\pa X$ with respect to $P_o(x,\xi)\,d\nu_u(\xi)/u(x)$, where $\nu_u$ represents $u$ at $o$, and the Martin kernel $u=P_o(\cdot,\xi)$ realizes the value $K(y,x,\xi)$. Lemma~\ref{lem:hilbert} gives the classical comparison of these weak metrics \cite{PT}.

\begin{lemma}\label{lem:hilbert}
Let $(X,g)$ be a pinched Hadamard manifold. Let $\delta_\omega$, $D^+$, and $d_{\mathrm{part}}$ be defined by \eqref{eq:defs}, \eqref{eq:defsfunk}, and \eqref{eq:defs2}, respectively. For all $x,y\in X$,
\begin{align}\label{eq:funk}
\delta_\omega(x,y)=D^+(x,y)+D^+(y,x),\qquad d_{\mathrm{part}}(x,y)\le\delta_\omega(x,y)\le2d_{\mathrm{part}}(x,y).
\end{align}
Moreover, $\delta_\omega$ is a pseudodistance.
\end{lemma}

\begin{proof}
The additive decomposition of $\delta_{\omega}$ follows from
\begin{align}
\max_{\xi\in\pa X} K(x,y,\xi)=1/\min_{\xi\in\pa X} K(y,x,\xi).
\end{align}
Both $\omega_x$ and $\omega_y$ are probability measures, so $\max_{\xi\in\pa X} K(y,x,\xi)\ge1$ and $D^+\ge0$. The comparison with $d_{\mathrm{part}}$ follows. The triangle inequality for $\delta_\omega$ follows from the multiplicativity $K(x,z,\xi)=K(x,y,\xi)K(y,z,\xi)$.
\end{proof}

\begin{definition}
For $x\in X$, the \emph{Poisson-gradient body} (a compact convex set, not necessarily of full dimension) and its support function are defined by
\begin{align}\label{eq:body}
&\mathcal C_x=\conv\{q_x(\xi):\xi\in\pa X\}, &&p_x(v)=\max_{\xi\in\pa X}\langle q_x(\xi),v\rangle.
\end{align}
For $v\in S_xX$, a point $w\in\mathcal C_x$ satisfying $\langle w,v\rangle=p_x(v)$ is called a \emph{support point} of $\mathcal C_x$ in direction $v$.
The function $p$ on $TX$ given by $p(x,v)=p_x(v)$ is called the \emph{harmonic Funk function}. The \emph{width seminorm} is $F_\omega(x,v)=p_x(v)+p_x(-v)$. On $S_xX$ it gives the width of $\mathcal C_x$ in direction $v$. For $v,w\in T_xX$, the \emph{Fisher form} is defined by
\begin{align}\label{eq:fisherform}
\mathcal I_x(v,w)=\int_{\pa X}\langle q_x(\xi),v\rangle\langle q_x(\xi),w\rangle\,d\omega_x(\xi).
\end{align}
It is symmetric and positive semidefinite.
\end{definition}

For a function $f$ on $TX$ that is positively homogeneous of degree one on each fiber, the \emph{$f$-length} of a piecewise $C^1$ curve $\gamma\colon[t_0,t_1]\to X$ is
\begin{align}\label{eq:flength}
L_f(\gamma)=\int_{t_0}^{t_1}f\bigl(\gamma(t),\dot\gamma(t)\bigr)\,dt.
\end{align}
It is unchanged by orientation-preserving reparametrization. For $f=|\cdot|$ it is the Riemannian length, written $L_g(\gamma)$. The reverse of $\gamma$ is the curve $\bar\gamma(t)=\gamma(t_0+t_1-t)$.

Let $\Gamma$ be a discrete group of isometries of $(X,g)$ acting freely and properly discontinuously. Equip $M=\Gamma\backslash X$ with the metric for which the quotient map is a local isometry. By equivariance of harmonic measures and scores, $p$, $F_\omega$, and $\mathcal I$ are $\Gamma$-invariant and descend to $M$. The same symbols denote these objects on $X$ and their descendants on $M$. This convention applies also to $H$, $S_v$, and $U_v$.

\begin{lemma}\label{lem:width}
Let $(X,g)$ be a pinched Hadamard manifold of dimension $n\ge2$ with pinching constants $0<a\le b$ as in \eqref{eq:pinching}. Let $\mathcal C_x$ and $p_x$ be given by \eqref{eq:body}, let $F_\omega$ be the width seminorm, and let $\mathcal I$ be the Fisher form of \eqref{eq:fisherform}. For $x,y\in X$ and $v\in T_xX$ the following hold.
\begin{enumerate}[label=(\arabic*), ref=(\arabic*)]
\item\label{item:existing-3} The width satisfies $F_\omega(x,v)=\lim_{t\to0^+}t^{-1}\delta_\omega(x,\exp_xtv)$, and $\delta_\omega(x,y)$ is at most the $F_\omega$-length of any piecewise $C^1$ curve from $x$ to $y$.
\item\label{item:existing-4} The score has mean zero, that is, $\int_{\pa X}q_x\,d\omega_x=0$. In particular $0\in\mathcal C_x$ and $p_x\ge0$.
\item\label{item:existing-5} The body satisfies $\mathcal C_x\subset \{w\in T_xX:|w|\le(n-1)b\}$, so $F_\omega\le2(n-1)b\,|\cdot|$.
\item\label{item:existing-6} The width satisfies $F_\omega(x,v)\ge2\sqrt{\mathcal I_x(v,v)}$.
\end{enumerate}
If $X$ is a rank-one symmetric space of noncompact type with volume entropy $h$, then $\mathcal C_x$ is the closed ball centered at zero of radius $h$, $F_\omega=2h|\cdot|$, and $\mathcal I=\frac{h^2}{n}g$.
\end{lemma}

\begin{proof}
By Lemma~\ref{lem:jointcont} and the compactness of $\pa X$, the second derivatives of $\log P_o(\cdot,\xi)$ are bounded on a neighborhood of $x$ uniformly in $\xi\in\pa X$. Hence $\log K(\exp_xtv,x,\xi)=t\langle q_x(\xi),v\rangle+O(t^2)$ as $t\to0$, uniformly in $\xi\in\pa X$. Taking the oscillation in $\xi$ gives the limit. For the length bound, integrate the differential of each fixed difference of logarithmic kernels along the curve and then maximize over the two poles. Differentiating $\int_{\pa X} P_o(x,\xi)\,d\omega_o(\xi)=1$ gives \ref{item:existing-4}. Item~\ref{item:existing-5} is \eqref{eq:yau}. For~\ref{item:existing-6}, $\langle q_x,v\rangle$ is a random variable of mean zero under $\omega_x$ with values in an interval of length $F_\omega(x,v)$. Its variance is at most its mean squared deviation from the midpoint of the interval, hence at most $F_\omega(x,v)^2/4$. In the symmetric case the isotropy group acts transitively on $S_xX$, so $\mathcal I_x$ is a multiple of $g_x$. Since $q_x(\xi)=hv_{x,\xi}$, its trace is $\int_{\pa X}|q_x(\xi)|^2\,d\omega_x(\xi)=h^2$.
\end{proof}

The normalization $\mathcal I_x=\frac{h^2}{n}g_x$ is the one of \cite{ItSa10}.

\begin{lemma}\label{lem:interior}
Let $(X,g)$ be a pinched Hadamard manifold and let $x\in X$. If $\mathcal C_x$ has nonempty interior in $T_xX$, then $0$ is an interior point of $\mathcal C_x$, and there is $\epsilon>0$ such that $p_x(v)\ge\epsilon|v|$ for every $v\in T_xX$. This is the case for every $x\in X$ if $F_\omega=c\,|\cdot|$ on $TX$ for a constant $c>0$.
\end{lemma}

\begin{proof}
By item~\ref{item:existing-4} of Lemma~\ref{lem:width}, $0\in\mathcal C_x$. Suppose that $0$ is a boundary point of $\mathcal C_x$. Then there is a nonzero $w\in T_xX$ such that $\langle y,w\rangle\le0$ for every $y\in\mathcal C_x$. The continuous function $\xi\mapsto\langle q_x(\xi),w\rangle$ on $\pa X$ is nonpositive and, by the same item, has mean zero with respect to $\omega_x$. Since $\omega_x$ has full support, this function vanishes identically. Hence $\mathcal C_x$ is contained in the hyperplane $w^\perp$, contrary to the assumption. If the closed ball of radius $\epsilon$ centered at $0$ is contained in $\mathcal C_x$, then $p_x(v)\ge\epsilon|v|$. Finally, if $F_\omega=c\,|\cdot|$, then $\mathcal C_x$ has positive width in every direction, so it is contained in no affine hyperplane of $T_xX$, and a convex set with this property has nonempty interior.
\end{proof}

\begin{lemma}\label{lem:greenfunk}
Let $(X,g)$ be a pinched Hadamard manifold. Let $\Green$ be the minimal positive Green function of $-\Delta_g$ and $D^+$ the harmonic Funk metric of \eqref{eq:defsfunk}. There is a constant $C>0$, independent of the points $x,y\in X$, such that
\begin{align}\label{eq:greenfunk}
\bigl|D^+(x,y)+\log\Green(x,y)\bigr|&\le C \qquad (d(x,y)\ge2),\\
\label{eq:asymmetry} \bigl|D^+(x,y)-D^+(y,x)\bigr|&\le C \qquad (x,y\in X).
\end{align}
Moreover, for every $o\in X$ and $\xi\in\pa X$, $P_o(x,\xi)$ tends to $+\infty$ as $x$ tends to $\xi$ along the geodesic ray from $o$ to $\xi$, and $\omega_o$ has no atoms.
\end{lemma}

\begin{proof}
For $d(x,y)\ge2$, let $z$ tend to infinity along the ray from $x$ through $y$. The Ancona inequality \cite{Ancona}, in the form stated in \cite[Fact~2.3]{BHbounded}, gives
\begin{align}\label{eq:anconaineq}
\Green(x,z)\le C_A\,\Green(x,y)\,\Green(y,z)
\end{align}
once $d(y,z)\ge2$, with $C_A$ independent of the points. Dividing by $\Green(x,z)\Green(x,y)$ and letting $z$ tend to the endpoint $\xi$ of the ray, the Martin limit \eqref{eq:martin} gives $K(y,x,\xi)\ge(C_A\Green(x,y))^{-1}$, which is the lower bound for $D^+(x,y)$ in \eqref{eq:greenfunk}. The geometric and spectral hypotheses of \cite[Fact~2.3]{BHbounded} hold on a pinched Hadamard manifold. Its injectivity radius is infinite, its sectional curvature is bounded, it is Gromov hyperbolic, and the negative upper curvature bound gives a positive spectral gap. In particular, bounded geometry in the stronger sense of uniform bounds on all curvature derivatives is not needed here.

For the upper bound, fix $x,y\in X$ with $d(x,y)\ge2$. The function $\Green(x,\cdot)$ is positive and harmonic on $B(y,1)$, so the Harnack inequality gives $\Green(x,z)\ge c_1\Green(x,y)$ for $z\in\pa B(y,1/2)$, with $c_1>0$ independent of the points. The function $\Green(y,\cdot)$ is bounded above on that sphere by a constant independent of $y$, by \cite[Lemma~3.4(a)]{BH}. Consequently $\Green(x,z)\ge c_2\Green(x,y)\Green(y,z)$ for $z\in\pa B(y,1/2)$, with $c_2>0$ independent of the points. On the open set $\Omega=X\setminus\overline{B(y,1/2)}$ consider the function
\begin{align}\label{eq:greencomparison}
f=\Green(x,\cdot)-c_2\,\Green(x,y)\,\Green(y,\cdot).
\end{align}
It is superharmonic on $\Omega$, because $\Green(x,\cdot)$ is superharmonic on $X$ and $\Green(y,\cdot)$ is harmonic on $\Omega$. It is nonnegative on $\pa\Omega$, and its lower limit at infinity is nonnegative, because $\Green(y,\cdot)$ tends to zero at infinity. The minimum principle, applied on $\Omega\cap B(y,\rho)$ for $\rho\to\infty$, gives $f\ge0$ on $\Omega$. Dividing by $\Green(x,z)$ and letting $z$ tend to $\xi\in\pa X$, the Martin limit \eqref{eq:martin} gives $K(y,x,\xi)\le c_2^{-1}/\Green(x,y)$ for every $\xi\in\pa X$. This proves \eqref{eq:greenfunk}. Symmetry of $\Green$ gives \eqref{eq:asymmetry} for $d(x,y)\ge2$, and the gradient bound \eqref{eq:yau} handles shorter distances after enlargement of the constant.

The lower-bound argument, applied to the pair $(o,x)$ with $x$ on the ray from $o$ to $\xi$ and $d(o,x)\ge2$, shows that $P_o(x,\xi)=K(x,o,\xi)\ge(C_A\Green(o,x))^{-1}$. Since $\Green(o,x)\to0$ as $d(o,x)\to\infty$, this proves the assertion about rays. An atom of $\omega_o$ at $\xi$ would give $P_o(x,\xi)\,\omega_o(\{\xi\})=\omega_x(\{\xi\})\le1$ for all $x\in X$, a contradiction.
\end{proof}

\begin{lemma}\label{lem:endpoints}
Let $(X,g)$ be a pinched Hadamard manifold and let $o\in X$. For $\zeta,\eta\in\pa X$ put
\begin{align}\label{eq:u}
u_{\zeta\eta}=\log P_o(\cdot,\zeta)-\log P_o(\cdot,\eta).
\end{align}
Let $\gamma:\mathbb R\to X$ be a unit-speed geodesic with endpoints $\xi_\pm=\gamma(\pm\infty)$.
\begin{enumerate}[label=(\arabic*), ref=(\arabic*)]
\item\label{item:endpoint-plus} If $\zeta\ne\xi_+$, then $t\mapsto u_{\zeta\eta}(\gamma(t))$ is bounded above on $[0,\infty)$.
\item\label{item:endpoint-minus} If $\eta\ne\xi_-$, then $t\mapsto u_{\zeta\eta}(\gamma(t))$ is bounded below on $(-\infty,0]$.
\end{enumerate}
In particular, if there is a constant $c>0$ such that $u_{\zeta\eta}(\gamma(t))=u_{\zeta\eta}(\gamma(0))+ct$ for all $t\in\mathbb R$, then $\zeta=\xi_+$ and $\eta=\xi_-$.
\end{lemma}

\begin{proof}
Suppose that $\zeta\ne\xi_+$. If also $\eta\ne\xi_+$, then by \eqref{eq:bhp} the ratio $P_o(\gamma(t),\zeta)/P_o(\gamma(t),\eta)$ has a finite positive limit as $t\to+\infty$. If $\eta=\xi_+$, then $P_o(\gamma(t),\zeta)\to0$ as $t\to+\infty$, because the Martin kernel with pole $\zeta$ tends to zero at $\xi_+$. Moreover $P_o(\gamma(t),\xi_+)\to+\infty$ by Lemma~\ref{lem:greenfunk} with base point $\gamma(0)$, since $P_o(\cdot,\xi_+)$ and $P_{\gamma(0)}(\cdot,\xi_+)$ differ by a constant factor. So $u_{\zeta\eta}(\gamma(t))\to-\infty$ in this case. In both cases the continuous function $t\mapsto u_{\zeta\eta}(\gamma(t))$ is bounded above on $[0,\infty)$. This proves~\ref{item:endpoint-plus}. Item~\ref{item:endpoint-minus} follows by applying~\ref{item:endpoint-plus} to the geodesic $t\mapsto\gamma(-t)$, whose forward endpoint is $\xi_-$, and to the function $u_{\eta\zeta}=-u_{\zeta\eta}$. If $u_{\zeta\eta}(\gamma(t))=u_{\zeta\eta}(\gamma(0))+ct$ for all $t\in\mathbb R$ with $c>0$, then \ref{item:endpoint-plus} and \ref{item:endpoint-minus} force $\zeta=\xi_+$ and $\eta=\xi_-$.
\end{proof}

\begin{theorem}\label{thm:qi}
Let $(X,g)$ be a pinched Hadamard manifold of dimension $n\ge2$ with pinching constants $0<a\le b$ as in \eqref{eq:pinching}. There is a constant $C>0$, independent of $x,y\in X$, such that
\begin{align}\label{eq:qi}
2(n-1)a\,d(x,y)-C\le\delta_\omega(x,y)\le2(n-1)b\,d(x,y).
\end{align}
\end{theorem}

\begin{proof}
By \cite[Lemma~3.4(b)]{BH}, $\Green(x,y)\le C_0e^{-(n-1)a d(x,y)}$ for $d(x,y)\ge2$. The lower bound follows from \eqref{eq:greenfunk} and \eqref{eq:funk}, with shorter distances absorbed into the additive constant. The upper bound follows from Lemma~\ref{lem:width}.
\end{proof}

The two slopes in \eqref{eq:qi} are optimal for the pinched class, as witnessed by the real hyperbolic metrics of curvature $-a^2$ and $-b^2$, respectively. For direct estimates of the Martin kernel see also \cite{BDP}.

The Fisher form is the pullback of a round metric. Since $\int_{\pa X}P_o(x,\xi)\,d\omega_o(\xi)=1$, the map
\begin{align}\label{eq:sqrtmap}
\Psi\colon X\to L^2(\pa X,\omega_o),\qquad \Psi(x)=2\sqrt{P_o(x,\cdot)},
\end{align}
takes values in the sphere of radius $2$. Lemma~\ref{lem:jointcont} shows that $\Psi$ is differentiable with $d\Psi_x(v)=\langle q_x(\cdot),v\rangle\sqrt{P_o(x,\cdot)}$, so the pullback of the $L^2$ inner product via $\Psi$ is the Fisher form. The map $\sqrt{P_o}$ of a symmetric space into the unit sphere of $L^2(\pa X,\omega_o)$ is the starting point of \cite{BCG}. The spherical distance between $\Psi(x)$ and $\Psi(y)$ is
\begin{align}\label{eq:fisherrao}
d_{\mathrm{FR}}(\omega_x,\omega_y)=2\arccos\int_{\pa X}\sqrt{P_o(x,\xi)\,P_o(y,\xi)}\,d\omega_o(\xi)<\pi.
\end{align}
The distance \eqref{eq:fisherrao} is independent of $o$ and agrees with the Fisher distance computed in \cite[Theorem~1.8]{ItSa23} for probability measures with positive density on a compact manifold. This ambient distance is bounded, while the intrinsic length pseudodistance induced on $X$ by $\mathcal I$ can be unbounded. On a rank-one symmetric space of noncompact type with volume entropy $h$, the intrinsic distance equals $\frac{h}{\sqrt n}\,d$.

\begin{theorem}\label{thm:surfaces}
Let $(X,g)$ be a complete simply connected Riemannian surface whose Gaussian curvature $K_g$ satisfies $-b^2\le K_g\le-a^2<0$ for constants $0<a\le b$. Let $\delta_\omega$ and $F_\omega$ be the harmonic Hilbert pseudodistance and width seminorm determined by the harmonic measures of $(X,g)$. There is a unique complete metric $g_{\rm hyp}$ of curvature $-1$ on $X$ conformal to $g$. If $d_g$ and $d_{\rm hyp}$ denote the distances induced by $g$ and $g_{\rm hyp}$, respectively, then
\begin{align}\label{eq:surfaces}
&\delta_\omega=2\,d_{\rm hyp},&&  F_\omega=2|\cdot|_{g_{\rm hyp}},&& 2a\,d_g\le\delta_\omega\le2b\,d_g.
\end{align}
For every constant $c>0$, the following are equivalent.
\begin{enumerate}[label=(\arabic*),ref=(\arabic*)]
\item\label{item:surface-global} $\delta_\omega=c\,d_g$ on $X\times X$.
\item\label{item:surface-infinitesimal} $F_\omega=c|\cdot|_g$ on $TX$.
\item\label{item:surface-curvature} $K_g=-c^2/4$ on $X$.
\end{enumerate}
\end{theorem}

\begin{proof}
The uniformization theorem gives the existence and uniqueness of $g_{\rm hyp}$ once the conformal type of $X$ is known to be the disc. The surface is noncompact by the Cartan--Hadamard theorem, and applying the Ahlfors--Schwarz lemma to $a^2g$ on discs of arbitrarily large radius excludes the plane. The Ahlfors--Schwarz lemma \cite{Ahlfors} applied to $a^2g$ and the Yau Schwarz lemma \cite{YauSchwarz} applied to $b^2g$ give $a^2g\le g_{\rm hyp}\le b^2g$.

The identity map from $(X,g)$ to $(X,g_{\rm hyp})$ is bilipschitz. Since both spaces are proper, geodesic, and Gromov hyperbolic, it induces a homeomorphism of their visual boundaries \cite[Chapter~III.H, Theorem~3.9, p.~430]{BrHa}. To check continuity on the compactifications, suppose $x_j\to\xi$ in the $g$-cone topology with $x_j\in X$. The endpoints $\xi_j$ of the $g$-rays from $o$ through $x_j$ converge to $\xi$. By stability of quasi-geodesics \cite[Chapter~III.H, Theorem~1.7]{BrHa} applied to initial segments of these rays and passage to the limit as the segment lengths tend to infinity, $x_j$ lies at uniformly bounded $d_{\rm hyp}$-distance from the hyperbolic ray from $o$ to the image of $\xi_j$. Since $d_{\rm hyp}(o,x_j)\to\infty$, the nearby points on these rays converge to the image of $\xi$, and so do the $x_j$. Thus the extended identity is a continuous bijection between compact Hausdorff spaces, hence a homeomorphism.

Harmonic functions are conformally invariant in dimension two, so the two metrics have the same solutions of the Dirichlet problem at infinity and, under this identification of the boundaries, the same harmonic measures. Since $(X,g_{\rm hyp})$ is isometric to $\mathbb H^2$, \eqref{eq:intro-symmetric} with $h=1$ gives $\delta_\omega=2d_{\rm hyp}$. The comparison of metrics gives the inequalities.

By item~\ref{item:existing-3} of Lemma~\ref{lem:width}, $F_\omega(x,v)=\lim_{t\to0^+}2t^{-1}d_{\rm hyp}(x,\exp_xtv)=2|v|_{g_{\rm hyp}}$. Global homothety implies infinitesimal homothety, and $F_\omega=c|\cdot|_g$ gives $g_{\rm hyp}=(c^2/4)g$, so $g$ has curvature $-c^2/4$. Conversely, for this curvature $(c^2/4)g$ is the complete hyperbolic metric in the conformal class of $g$, and hence $\delta_\omega=c\,d_g$.
\end{proof}

\section{Global homothety and calibration}\label{sec:calibration}

Infinitesimal homothety specifies the width of $\mathcal C_x$ in each unit direction $v$. Global homothety also identifies the poles that realize this width.

\begin{lemma}\label{lem:calibration}
Let $(X,g)$ be a pinched Hadamard manifold. Suppose that $\delta_\omega=c\,d$ on $X\times X$ for a constant $c>0$. Then for every $x\in X$ and $v\in S_xX$,
\begin{align}\label{eq:calib}
q_x\bigl(\xi_+(v)\bigr)-q_x\bigl(\xi_-(v)\bigr)=c\,v.
\end{align}
Consequently, for every $x\in X$, the convex body $\mathcal C_x$ has constant width $c$, and for every $v\in S_xX$, $q_x(\xi_+(v))$ and $q_x(\xi_-(v))$ are its unique support points in directions $v$ and $-v$, respectively.
\end{lemma}

\begin{proof}
By item~\ref{item:existing-3} of Lemma~\ref{lem:width}, global homothety gives $F_\omega=c|\cdot|$. Hence for any $\zeta,\eta\in\pa X$ the function $u_{\zeta\eta}$ of \eqref{eq:u} satisfies $|du_{\zeta\eta}(w)|\le F_\omega(w)=c|w|$, so it is $c$-Lipschitz.

Fix a complete unit-speed geodesic $\gamma$ with endpoints $\xi_\pm=\gamma(\pm\infty)$. For $T>0$ choose points $\zeta_T$ and $\eta_T$ of $\pa X$ at which the function $\log K(\gamma(T),\gamma(-T),\cdot)$ attains its maximum and its minimum, respectively. This is possible because $\pa X$ is compact and $K$ is continuous in $\xi$. Then $u_T=u_{\zeta_T\eta_T}$ satisfies $u_T(\gamma(T))-u_T(\gamma(-T))=2cT$. Since $u_T$ is $c$-Lipschitz, $u_T\circ\gamma$ has slope exactly $c$ on $[-T,T]$.

Along a sequence of positive times tending to infinity, pass to a subsequence with $\zeta_T\to\zeta$ and $\eta_T\to\eta$. By Lemma~\ref{lem:jointcont}, $u_T\to u_{\zeta\eta}$ in $C^1$ on compact subsets of $X$. Since $u_T\circ\gamma$ has slope $c$ on $[-T,T]$,
\begin{align}\label{eq:linear}
u_{\zeta\eta}(\gamma(t))=u_{\zeta\eta}(\gamma(0))+ct\qquad\text{for all }t\in\mathbb R.
\end{align}
By Lemma~\ref{lem:endpoints}, $\zeta=\xi_+$ and $\eta=\xi_-$. Then $u_{\xi_+\xi_-}\circ\gamma$ has slope $c$ and $|\grad u_{\xi_+\xi_-}|\le c$, so $\grad u_{\xi_+\xi_-}=c\gamma'$ along $\gamma$. This is \eqref{eq:calib}.

Pairing \eqref{eq:calib} with $v$ gives $\langle q_x(\xi_+),v\rangle+\langle q_x(\xi_-),-v\rangle=c=p_x(v)+p_x(-v)$. Each term on the left is at most the corresponding term on the right, so both are equalities. For uniqueness, call the set of points of a compact convex set at which $\langle\,\cdot\,,v\rangle$ attains its maximum the support face of that set in direction $v$. The Minkowski sum $\mathcal C_x+(-\mathcal C_x)$ has support function $w\mapsto p_x(w)+p_x(-w)=c|w|$, so it is the closed ball of radius $c$ centered at the origin, whose support face in direction $v$ is $\{cv\}$. The support face of a Minkowski sum is the sum of the support faces of the summands, and the support face of $-\mathcal C_x$ in direction $v$ is the negative of that of $\mathcal C_x$ in direction $-v$. Hence the support faces of $\mathcal C_x$ in directions $v$ and $-v$ are singletons.
\end{proof}

For $v\in S_xX$ define
\begin{align}\label{eq:tau}
\tau(v)=\bigl\langle q_x(\xi_+(v)),v\bigr\rangle=\frac{d}{dt}\Big|_{t=0}\log P_o\bigl(\gamma_v(t),\xi_+(v)\bigr).
\end{align}
Under global homothety, Lemma~\ref{lem:calibration} gives
\begin{align}\label{eq:tausum}
\tau+\tau\circ\iota\equiv c.
\end{align}
In general $F_\omega\ge\tau+\tau\circ\iota$ on $SX$, since the visual pair $(\xi_+(v),\xi_-(v))$ is one of the pairs in the maximum in \eqref{eq:intro-width}.

Under global homothety, $0$ lies in the interior of each $\mathcal C_x$ by Lemma~\ref{lem:interior}. Thus $p_x$ is positive away from zero, positively homogeneous, and subadditive, that is, it is an asymmetric norm on $T_xX$. No smoothness or strong convexity is asserted. For $x,y\in X$, let $d_p(x,y)$ be the infimum of the $p$-lengths $L_p(\gamma)$, defined by \eqref{eq:flength}, of the piecewise $C^1$ curves $\gamma$ from $x$ to $y$.

\begin{lemma}\label{lem:funk}
Let $(X,g)$ be a pinched Hadamard manifold. Suppose that $\delta_\omega=c\,d$ on $X\times X$ for a constant $c>0$. Let $p$ be the harmonic Funk function, $d_p$ its induced length distance, and $D^+$ the harmonic Funk metric of \eqref{eq:defsfunk}. Then $D^+(x,y)=d_p(x,y)$ for all $x,y\in X$. Every Riemannian geodesic segment, with either orientation, has the least $p$-length among the piecewise $C^1$ curves with the same initial and final points.
\end{lemma}

\begin{proof}
For each $\xi\in\pa X$ and $w\in T_zX$, $(du_\xi)_z(w)=\langle q_z(\xi),w\rangle\le p_z(w)$. Integrating along a curve from $x$ to $y$ and then maximizing over $\xi$ gives $D^+(x,y)\le d_p(x,y)$. Let $\gamma$ be the geodesic segment from $x$ to $y$ and $\bar\gamma$ its reverse. Then $L_p(\gamma)+L_p(\bar\gamma)=L_{F_\omega}(\gamma)=c\,d(x,y)$. Hence
\begin{align}\label{eq:funkchain}
c\,d(x,y)=D^+(x,y)+D^+(y,x)\le d_p(x,y)+d_p(y,x)\le L_p(\gamma)+L_p(\bar\gamma)=c\,d(x,y),
\end{align}
and all inequalities are equalities.
\end{proof}

Under global homothety, the harmonic Funk metric $D^+$ is thus the length metric of the possibly nonsmooth harmonic Funk function $p$, and Riemannian geodesic segments are minimizing for it in both orientations. This places the problem in the setting of the asymmetric version of the fourth Hilbert problem \cite{AP}. There, geodesic reversibility does not in general force the form ``reversible metric plus closed one-form'' on noncompact spaces.

\section{Mean-width entropy rigidity}\label{sec:compact}

Let $(X,g)$ be a pinched Hadamard manifold and let $\Gamma$ be a discrete group of isometries of $(X,g)$ acting freely, properly discontinuously, and cocompactly. The quotient $M=\Gamma\backslash X$, equipped with the induced Riemannian metric, is a closed negatively curved manifold with universal Riemannian cover $(X,g)$. The action of $\Gamma$ on $SX$ by differentials commutes with the geodesic flow of $X$, which therefore descends to the geodesic flow of $M$ on $SM=\Gamma\backslash SX$. Both flows are denoted by $\varphi_t$.

Let $\mathcal M_\varphi(SM)$ denote the set of Borel probability measures on $SM$ invariant under $\varphi_t$ for every $t\in\mathbb R$. For $m\in\mathcal M_\varphi(SM)$, let $h_m$ be the entropy of the time-one map $\varphi_1$ with respect to $m$. The \emph{pressure} of a continuous function $f:SM\to\mathbb R$ is
\begin{align}\label{eq:pressuredef}
\Press(f)=\sup_{m\in\mathcal M_\varphi(SM)}\left(h_m+\int_{SM}f\,dm\right).
\end{align}
An \emph{equilibrium state} of $f$ is a measure $m\in\mathcal M_\varphi(SM)$ attaining the supremum in \eqref{eq:pressuredef}. The geodesic flow on $SM$ is a transitive Anosov flow since $M$ is closed, connected, and negatively curved. Every H\"older function on $SM$ has a unique equilibrium state with full support \cite[Theorem~3.3]{BR}. The topological entropy of the geodesic flow is $\htop=\Press(0)$, and the Bowen--Margulis probability measure $\mu_\BM$ is the equilibrium state of the zero function, that is, the measure of maximal entropy. The measure $\mu_\BM$ is flip invariant because time reversal preserves entropy and the measure of maximal entropy is unique. Let $m_L$ be the normalized Liouville measure and $h_L=h_{m_L}$ its entropy.

The function $\tau$ is $\Gamma$-invariant and descends to $SM$. It is H\"older by \cite[Proposition~3.9]{LedLim} at spectral parameter zero, where the potential denoted by $\varphi_0$ in \cite{LedLim} is $-2\tau$. For this parameter the regularity goes back to Hamenst\"adt \cite{Ham90}, see \cite[Proposition~2.4]{LedLim}.

\begin{lemma}\label{lem:pressure}
Let $(M,g)$ be a closed connected negatively curved Riemannian manifold of dimension $n\ge2$ with universal Riemannian cover $X$. Let $\tau$ be the function on $SM$ induced by \eqref{eq:tau}. The pressure of $-\tau$ with respect to the unit-speed geodesic flow on $SM$ vanishes. The equilibrium state $m_{\rm harm}$ of $-\tau$ is invariant under the flip $\iota(v)=-v$.
\end{lemma}

\begin{proof}
Let $\Press$ denote the pressure defined by \eqref{eq:pressuredef}. The identity $\Press(-\tau)=0$ is due to Ledrappier \cite{Led88}. See also \cite[Proposition~2]{Led95} and the proof of \cite[Lemma~2.5]{Ham96}. To check the sign, the function $\langle X,\xi_{\delta_0}\rangle$ in \cite{Ham96} is the derivative in \eqref{eq:tau}, and the pressure convention there is $\operatorname{pr}(f)=\Press(-f)$.

For flip invariance, set $\varrho(v)=\log\Theta_{\pi v}(\xi_+(v),\xi_-(v))$ for $v\in SX$. It is continuous by \eqref{eq:naimchange} and the continuity of $\Theta_o$ and $P_o$, and it is $\Gamma$-invariant by \eqref{eq:naimequiv}, so it descends to a continuous function on $SM$. The transformation rule \eqref{eq:naimchange} gives, for $t\in\mathbb R$,
\begin{align}\label{eq:naimcoboundary}
\begin{aligned}
\varrho(\varphi_tv)-\varrho(v)&=-\log K(\gamma_v(t),\gamma_v(0),\xi_+(v))-\log K(\gamma_v(t),\gamma_v(0),\xi_-(v))\\
&=\int_0^t(\tau\circ\iota-\tau)(\varphi_sv)\,ds.
\end{aligned}
\end{align}
The second equality is \eqref{eq:tau} applied to $v$ and to $-v$. Taking $t=1$ in \eqref{eq:naimcoboundary}, integrating over $SM$ against $m\in\mathcal M_\varphi(SM)$, and using flow invariance gives $\int_{SM}\tau\,dm=\int_{SM}\tau\circ\iota\,dm$. By \eqref{eq:pressuredef}, $-\tau$ and $-\tau\circ\iota$ have the same pressure and the same equilibrium state. The equilibrium state of $-\tau\circ\iota$ is $\iota_*m_{\rm harm}$, because $\iota\circ\varphi_t=\varphi_{-t}\circ\iota$, so that $\iota_*$ preserves the set of flow-invariant measures and their entropies. Hence $\iota_*m_{\rm harm}=m_{\rm harm}$. The analogous cohomology at the bottom of the spectrum is \cite[Remark~2.9]{LedLim}.
\end{proof}

\begin{lemma}\label{lem:widthineq}
Let $(M,g)$ be a closed connected negatively curved Riemannian manifold of dimension $n\ge2$ with universal Riemannian cover $X$. Let $\htop$ and $\mu_\BM$ denote the topological entropy and the Bowen--Margulis probability measure of the unit-speed geodesic flow on $SM$. Write $F_\omega$ and $\tau$ for the functions on $SM$ induced by the width seminorm and \eqref{eq:tau}, respectively, and let $\iota(v)=-v$. The Bowen--Margulis mean of the width seminorm satisfies
\begin{align}\label{eq:widthineq}
\int_{SM}F_\omega\,d\mu_\BM\ \ge\ \int_{SM}(\tau+\tau\circ\iota)\,d\mu_\BM\ =\ 2\int_{SM}\tau\,d\mu_\BM\ \ge\ 2\htop.
\end{align}
\end{lemma}

\begin{proof}
The first inequality is $F_\omega\ge\tau+\tau\circ\iota$. The equality uses the flip invariance of $\mu_\BM$. The last inequality follows from \eqref{eq:pressuredef} and Lemma~\ref{lem:pressure}, since $h_{\mu_\BM}=\htop$ gives $\htop-\int_{SM}\tau\,d\mu_\BM\le\Press(-\tau)=0$.
\end{proof}

\begin{lemma}\label{lem:livsic}
Let $(M,g)$ be a closed connected negatively curved Riemannian manifold of dimension $n\ge2$ with universal Riemannian cover $X$. Let $\htop$ and $\mu_\BM$ denote the topological entropy and the Bowen--Margulis probability measure of the unit-speed geodesic flow on $SM$. Write $\Xf$ for the generator of this flow, $\tau$ for the function on $SM$ induced by \eqref{eq:tau}, and $m_{\rm harm}$ for the equilibrium state of $-\tau$. If $\delta_\omega=c\,d$ on $X\times X$ for a constant $c>0$, then $c=2\htop$ and $m_{\rm harm}=\mu_\BM$. Whenever $m_{\rm harm}=\mu_\BM$, whether or not $\delta_\omega$ is proportional to $d$, there is a H\"older function $\vartheta$ on $SM$, differentiable along flow orbits, with
\begin{align}\label{eq:livsic}
\Xf \vartheta=\tau-\htop.
\end{align}
Its lift to $SX$, also denoted by $\vartheta$, satisfies, for all $o,x\in X$ and $\xi\in\pa X$,
\begin{align}\label{eq:transfer}
\log P_o(x,\xi)=-\htop\,\beta_\xi(x,o)+\vartheta(v_{x,\xi})-\vartheta(v_{o,\xi}).
\end{align}
\end{lemma}

\begin{proof}
Write $h=\htop$. Under global homothety, integrating \eqref{eq:tausum} against $\mu_\BM$ and using \eqref{eq:widthineq} gives $c\ge2h$. The equilibrium state satisfies $h_{m_{\rm harm}}-\int_{SM}\tau\,dm_{\rm harm}=\Press(-\tau)=0$. Integrating \eqref{eq:tausum} against the flip-invariant $m_{\rm harm}$ gives $c=2h_{m_{\rm harm}}\le2h$. Hence $c=2h$ and $h_{m_{\rm harm}}=h$. By uniqueness of the measure of maximal entropy, $m_{\rm harm}=\mu_\BM$.

Suppose now that $m_{\rm harm}=\mu_\BM$. For a periodic vector $v$ of period $L$, apply the Gibbs property for H\"older potentials on a transitive Anosov flow \cite{Clim} to the same Bowen ball of sufficiently small fixed radius and duration $kL$ for the potentials $-\tau$ and $0$. Here the Bowen ball consists of the $w\in SM$ with $d_{SM}(\varphi_t v,\varphi_t w)$ less than the chosen radius for all $0\le t\le kL$, where $d_{SM}$ is the Sasaki distance. The pressures of the two potentials are $0$ and $h$, respectively. Comparing the logarithms of the two estimates gives
\begin{align}\label{eq:gibbsperiod}
k\left|\int_0^L\bigl(\tau(\varphi_t v)-h\bigr)\,dt\right|\le C\qquad(k=1,2,\ldots),
\end{align}
where $C$ is independent of $k$. Thus all periods of $\tau-h$ vanish, and the Liv\v{s}ic theorem \cite{Livsic} gives \eqref{eq:livsic}.

For \eqref{eq:transfer}, let $v=v_{x,\xi}$ and $w=v_{o,\xi}$. Integrating \eqref{eq:livsic} along the two rays gives
\begin{align}\label{eq:first-ray}
\log P_o(\gamma_v(T),\xi)-\log P_o(x,\xi)&=hT+\vartheta(\varphi_Tv)-\vartheta(v),\\
\label{eq:rays} \log P_o(\gamma_w(T'),\xi)&=hT'+\vartheta(\varphi_{T'}w)-\vartheta(w).
\end{align}
Put $t_0=-\beta_\xi(x,o)$ and $T'=T+t_0$. Since $B_\xi(\gamma_w(t_0))=B_\xi(o)-t_0=B_\xi(x)$, the vector $\varphi_{t_0}w$ belongs to $W^{ss}(v)$. By \eqref{eq:sasakicontract}, the Sasaki distance between $\varphi_Tv$ and $\varphi_{T'}w=\varphi_T(\varphi_{t_0}w)$ tends to zero as $T\to\infty$. By \eqref{eq:yau} and uniform continuity of $\vartheta$, subtracting \eqref{eq:rays} from \eqref{eq:first-ray} and letting $T\to\infty$ gives \eqref{eq:transfer}.
\end{proof}

Formula \eqref{eq:transfer} appears in the thesis of Yue \cite[Ch.~III, Section~6, p.~44]{Yue} under the hypothesis $m_{\rm harm}=\mu_\BM$, following Ledrappier. Transverse smoothness of $\tau$ cannot in general be assumed, so the proof of Theorem~\ref{thm:B} establishes the required regularity directly.

\begin{proof}[Proof of Theorem~\ref{thm:B}]
The inequality is Lemma~\ref{lem:widthineq}. If equality holds, all inequalities in \eqref{eq:widthineq} are equalities. Full support of $\mu_\BM$ and continuity give $F_\omega=\tau+\tau\circ\iota$. Since $p_x(v)\ge\tau(v)$ and $p_x(-v)\ge\tau(-v)$ for $v\in S_xM$, it follows that
\begin{align}\label{eq:visualsupport}
p_x(v)=\tau(v)\qquad(v\in SM).
\end{align}
Equality in the last inequality of \eqref{eq:widthineq} says that $\mu_\BM$ is an equilibrium state of $-\tau$, so $m_{\rm harm}=\mu_\BM$ by uniqueness. Set $h=\htop$ and take $\vartheta$ as in Lemma~\ref{lem:livsic}.

Lift $\tau$ and $\vartheta$ to $SX$, retaining the same notation. In local coordinates on $SX$, the function $\widehat\tau(z,\xi)=\langle q_x(\xi),v\rangle$, where $z=(x,v)$, is smooth in $z$ for fixed $\xi$, and its first $z$-derivatives are jointly continuous in $(z,\xi)$ by Lemma~\ref{lem:jointcont}. The visual endpoint $\xi_+(z)$ is a continuous maximizing selection by \eqref{eq:visualsupport}. The inequalities
\begin{align}\label{eq:envelopevisual}
\widehat\tau(z',\xi_+(z))-\widehat\tau(z,\xi_+(z))&\le\tau(z')-\tau(z)\le \widehat\tau(z',\xi_+(z'))-\widehat\tau(z,\xi_+(z'))
\end{align}
give the same first-order expansion on both sides. Indeed, the mean value formula in $z$ and the continuity of $\xi_+$ show that both differences equal $d_z\widehat\tau(z,\xi_+(z))(z'-z)+o(|z'-z|)$. Thus $\tau$ is $C^1$ without any differentiability assumption on $\xi_+$. In particular, the vertical gradient $\grad^{\rm vert}\tau(v)\in v^\perp$, defined by $d\tau_v(0,Z)=\langle\grad^{\rm vert}\tau(v),Z\rangle$ for $Z\perp v$, is
\begin{align}\label{eq:verticaltau}
\grad^{\rm vert}\tau(v)=q_x(\xi_+(v))-\tau(v)v.
\end{align}

For fixed $\xi$, formula \eqref{eq:transfer} expresses $\vartheta(v_{x,\xi})$ as a function of $x$ on a weak stable leaf. Its gradient in $x$ is $q_x(\xi)-hv_{x,\xi}$, jointly continuous in $(x,\xi)$. Thus $\vartheta$ is $C^1$ along weak stable leaves with continuous leafwise differential.

For $w\in W^{uu}(v)$, integrate \eqref{eq:livsic} from $-T$ to $0$ along the orbits of $w$ and $v$, subtract, and let $T\to\infty$. Uniform continuity of $\vartheta$ and backward contraction on $W^{uu}(v)$ give
\begin{align}\label{eq:unstabletransfer}
\vartheta(w)-\vartheta(v)=\int_{-\infty}^0\bigl(\tau(\varphi_t w)-\tau(\varphi_t v)\bigr)\,dt.
\end{align}
For $t\le0$, the flip, \eqref{eq:riccati}, and \eqref{eq:stablejacobi} bound the norm of $d(\varphi_t)_w$ on $E^{uu}(w)$ by $\sqrt{1+b^2}\,e^{at}$. Multiplication by $\sup_{u\in SM}|(d\tau)_u|$ gives an integrable bound for the strong unstable differential of the integrand. Integrating this bound along a leafwise path from $v$ to $w$ also gives absolute convergence of \eqref{eq:unstabletransfer}. Differentiation under the integral gives a continuous leafwise differential, since the differentiated integrals converge uniformly and $E^{uu}$ is continuous by Lemma~\ref{lem:riccontinuity}.

The distributions $E^{ss}\oplus\mathbb R\Xf$ and $E^{uu}$ are continuous and complementary. Lemma~\ref{lem:continuousleaf} applied to the weak stable and strong unstable foliations gives $\vartheta\in C^1(SX)$.

For $(Y,Z)$ in the contact distribution at $v$, that is, for $Y,Z\perp v$, write $(d\vartheta)_v(Y,Z)=\langle\vartheta_{\rm hor}(v),Y\rangle+\langle\vartheta_{\rm vert}(v),Z\rangle$ with $\vartheta_{\rm hor}(v),\vartheta_{\rm vert}(v)\in v^\perp$. Differentiating \eqref{eq:transfer} along a strong stable leaf and using \eqref{eq:verticaltau} yields
\begin{align}\label{eq:stablegradtau}
\vartheta_{\rm hor}+S\vartheta_{\rm vert}=\grad^{\rm vert}\tau.
\end{align}
To differentiate $d\vartheta$ along an orbit, first integrate \eqref{eq:livsic} from $0$ to $t$ and differentiate with respect to the initial vector. As an identity of covectors on $T_vSX$ this gives
\begin{align}\label{eq:dgtransport}
(d\vartheta)_{\varphi_t v}\circ d(\varphi_t)_v-(d\vartheta)_v
=\int_0^t(d\tau)_{\varphi_s v}\circ d(\varphi_s)_v\,ds.
\end{align}
The right-hand side is $C^1$ in $t$. Composing with the inverse of $d(\varphi_t)_v$ shows that in parallel frames both components of $d\vartheta$ are differentiable along the orbit. Evaluate \eqref{eq:dgtransport} on $(0,Z)$, where $Z\perp v$. Its image under $d(\varphi_t)_v$ is $(J(t),J'(t))$ with $J(0)=0$, $J'(0)=Z$, and $J''(0)=0$ by the Jacobi equation. Differentiating at $t=0$ therefore gives $\vartheta_{\rm hor}+\vartheta_{\rm vert}'=\grad^{\rm vert}\tau$, where the prime denotes covariant differentiation along $\gamma_v$. Subtracting \eqref{eq:stablegradtau} gives
\begin{align}\label{eq:transport}
\vartheta_{\rm vert}'=S\vartheta_{\rm vert}.
\end{align}
Because $S\le-aI$, $|\vartheta_{\rm vert}(\varphi_{-t}v)|\ge e^{at}|\vartheta_{\rm vert}(v)|$ for $t\ge0$. Compactness of $SM$ and continuity of $\vartheta_{\rm vert}$ force $\vartheta_{\rm vert}=0$. Since the fibers of $\pi$ are connected, $\vartheta=\phi\circ\pi$ for a function $\phi$ on $M$, whose lift to $X$ is denoted by the same letter. Formula \eqref{eq:transfer} at a fixed pole shows that $\phi$ is $C^2$ and gives
\begin{align}\label{eq:affinekernel}
\log P_o(x,\xi)&=-h\beta_\xi(x,o)+\phi(x)-\phi(o).
\end{align}
By harmonicity of $P_o(\cdot,\xi)$,
\begin{align}\label{eq:affineH}
hH(x,v)&=h^2+\Delta\phi(x)+|\grad\phi(x)|^2+2h\langle\grad\phi(x),v\rangle.
\end{align}
By Freire--Ma\~n\'e \cite{FM}, the Liouville entropy is $h_L=\int_{SM}\operatorname{tr}U_v\,dm_L(v)=\int_{SM}H(x,v)\,dm_L(v)$, where the second equality uses flip invariance. In the integral of \eqref{eq:affineH} against $m_L$, the linear term in $v$ vanishes by flip invariance. The projection of $m_L$ is normalized volume and $\int_M\Delta\phi\,d\operatorname{vol}_g=0$ since $M$ is closed. Hence
\begin{align}\label{eq:entropy}
h_L=h+\frac{1}{h\Vol(M)}\int_M|\grad\phi|^2\,d\operatorname{vol}_g.
\end{align}
Since $h_L\le\htop=h$ by \eqref{eq:pressuredef}, the function $\phi$ is constant. Hence $H\equiv h$ and $X$ is asymptotically harmonic. By Theorem~\ref{thm:ahrigidity}, $M$ is locally symmetric. Conversely, if $M$ is locally symmetric, let $h_X$ be the volume entropy of $X$. Then $\tau\equiv h_X$ by the symmetric space kernel formula. Lemma~\ref{lem:pressure} and \eqref{eq:pressuredef} give $0=\Press(-\tau)=\htop-h_X$. Thus $F_\omega=2\htop|\cdot|$ by Lemma~\ref{lem:width}, giving equality in \eqref{eq:intro-widthineq}.
\end{proof}

\begin{proof}[Proof of Theorem~\ref{thm:A}]
If global homothety holds, Lemma~\ref{lem:livsic} gives $c=2\htop$. By item~\ref{item:existing-3} of Lemma~\ref{lem:width}, the width is identically $2\htop$ on $SM$. The equality case of Theorem~\ref{thm:B} gives local symmetry. Conversely, if $M$ is locally symmetric, the volume entropy of $X$ equals $\htop$, as shown at the end of the proof of Theorem~\ref{thm:B}. Hence \eqref{eq:intro-symmetric} gives $\delta_\omega=2\htop\,d$.
\end{proof}

\section{Scalar-gauge rigidity}\label{sec:noncompact}

The main step in the proof of Theorem~\ref{thm:C} is to show that $\log P_o(x,\xi)+h\beta_\xi(x,o)$ is independent of $\xi$. Calibration first gives an identity along each geodesic. Symmetry of the Na\"im kernel then relates the identities on the three sides of an ideal triangle.

\subsection{The scalar-gauge representation}\label{sec:gauge}

The function $\phi$ of Theorem~\ref{thm:C}, determined up to an additive constant by \eqref{eq:intro-gauge}, is called the \emph{scalar gauge}.

Throughout this subsection, suppose that global homothety holds with constant $2h$, and fix $o\in X$. Define
\begin{align}\label{eq:Gdef}
G(x,\xi)=\log P_o(x,\xi)+h\,\beta_\xi(x,o),\qquad G_0(v_{x,\xi})=G(x,\xi).
\end{align}
Along the flow the forward endpoint is fixed and its Busemann function decreases at unit rate. Thus $\Xf G_0=\tau-h$ by \eqref{eq:tau}. The function $G_0$ is continuous with continuous first derivatives along weak stable leaves. By \eqref{eq:tausum}, $\Xf(G_0-G_0\circ\iota)=0$, so $G_0-G_0\circ\iota$ is constant along each orbit of the geodesic flow. Since every pair in $\pa^2X$ is the pair of endpoints of a geodesic that is unique up to translation of its parameter, there is a function $k$ on $\pa^2X$, called the \emph{defect}, such that
\begin{align}\label{eq:defect}
k\bigl(\xi_-(v),\xi_+(v)\bigr)=G_0(v)-G_0(-v)=G\bigl(\pi v,\xi_+(v)\bigr)-G\bigl(\pi v,\xi_-(v)\bigr)\qquad(v\in SX).
\end{align}
The defect is antisymmetric. To see that it is continuous, consider the map
\begin{align}\label{eq:hopfcoordinates}
SX\longrightarrow\pa^2X\times\mathbb R,\qquad
v\longmapsto\bigl(\xi_-(v),\xi_+(v),B_{\xi_+(v)}(\pi v)\bigr).
\end{align}
It is a continuous bijection since the first two coordinates determine an oriented geodesic and the third fixes the parameter. Both spaces are manifolds of dimension $2n-1$, since $\pa X$ is homeomorphic to $S_oX$. By invariance of domain, \eqref{eq:hopfcoordinates} is a homeomorphism. The endpoint map is therefore open, since in these coordinates it is projection onto $\pa^2X$. Evaluating \eqref{eq:defect} at third coordinate zero proves continuity of $k$.

For $\psi\in C(\pa X)$, replacing $G_0$ by $G_0-\psi\circ\xi_+$ replaces the defect $k(\xi,\eta)$ by $k(\xi,\eta)-\psi(\eta)+\psi(\xi)$. A change of base point is a particular instance of such a replacement. Thus $G_0-\psi\circ\xi_+$ is even if and only if $k(\xi,\eta)=\psi(\eta)-\psi(\xi)$ for every $(\xi,\eta)\in\pa^2X$. A defect admitting such a representation is called a \emph{continuous coboundary}.

For pairwise distinct $\xi_1,\xi_2,\xi_3\in\pa X$, define
\begin{align}\label{eq:ck}
c_k(\xi_1,\xi_2,\xi_3)=k(\xi_1,\xi_2)+k(\xi_2,\xi_3)+k(\xi_3,\xi_1).
\end{align}
This cyclic sum is unchanged by the replacement of $G_0$ by $G_0-\psi\circ\xi_+$. It vanishes identically if and only if $k$ is a continuous coboundary, as shown in the proof of Lemma~\ref{lem:N1}.

\begin{lemma}\label{lem:N1}
Let $(X,g)$ be a pinched Hadamard manifold. Suppose that $\delta_\omega=2h\,d$ on $X\times X$ for a constant $h>0$. Fix $o\in X$ and define $G$, $k$, and $c_k$ by \eqref{eq:Gdef}, \eqref{eq:defect}, and \eqref{eq:ck}, respectively. Suppose $c_k$ vanishes on all triples of pairwise distinct boundary points. Then there is a function $\phi\in C^\infty(X)$ such that $G(x,\xi)=\phi(x)-\phi(o)$ for every $x\in X$ and $\xi\in\pa X$. Moreover, for every $x\in X$ and $v\in S_xX$,
\begin{align}\label{eq:affineN}
H(x,v)=h+\frac{\Delta\phi(x)+|\grad\phi(x)|^2}{h}+2\langle\grad\phi(x),v\rangle.
\end{align}
\end{lemma}

\begin{proof}
Fix $\xi_0\in\pa X$, set $\psi(\eta)=k(\xi_0,\eta)$ for $\eta\ne\xi_0$, and set $\psi(\xi_0)=0$. The function $\psi$ is continuous on $\pa X\setminus\{\xi_0\}$ because $k$ is continuous. Fix $\xi_1\ne\xi_0$. For $\eta\notin\{\xi_0,\xi_1\}$, the vanishing of $c_k(\xi_0,\xi_1,\eta)$ and the antisymmetry of $k$ give $\psi(\eta)=k(\xi_0,\xi_1)+k(\xi_1,\eta)$. Thus $\lim_{\eta\to\xi_0}\psi(\eta)=k(\xi_0,\xi_1)+k(\xi_1,\xi_0)=0$, so $\psi$ is continuous at $\xi_0$. For distinct $\xi,\eta\in\pa X\setminus\{\xi_0\}$, the vanishing of $c_k(\xi_0,\xi,\eta)$ gives $k(\xi,\eta)=\psi(\eta)-\psi(\xi)$, and the same identity holds by the definition of $\psi$ when $\xi=\xi_0$ or $\eta=\xi_0$. By \eqref{eq:defect}, the function $\widetilde G_0=G_0-\psi\circ\xi_+$ therefore satisfies
\begin{align}
\widetilde G_0(v)-\widetilde G_0(-v)=k\bigl(\xi_-(v),\xi_+(v)\bigr)-\psi\bigl(\xi_+(v)\bigr)+\psi\bigl(\xi_-(v)\bigr)=0\qquad(v\in SX),
\end{align}
so it is even. It is continuous, with continuous first derivatives along weak stable leaves, because $\psi\circ\xi_+$ is constant on them and $\grad_xG(x,\xi)=q_x(\xi)-hv_{x,\xi}$ is continuous on $X\times\pa X$ by Lemma~\ref{lem:jointcont}. By evenness it has continuous first derivatives along weak unstable leaves. Apply Lemma~\ref{lem:continuousleaf} to the complementary strong stable and weak unstable foliations, whose tangent distributions are continuous by Lemma~\ref{lem:riccontinuity}, restricting the weak stable differential to the strong stable leaves. This gives $\widetilde G_0\in C^1(SX)$. For $v\in S_xX$ and $Y\perp v$, differentiation along the strong stable leaf gives $(d\widetilde G_0)_v(Y,S_vY)=\langle q_x(\xi_+(v)),Y\rangle$. Since $d\iota_v(Y,U_vY)=(Y,S_{-v}Y)$, applying this at $-v$ and using evenness gives $(d\widetilde G_0)_v(Y,U_vY)=\langle q_x(\xi_-(v)),Y\rangle$. Subtraction and \eqref{eq:calib} yield
\begin{align}\label{eq:vertical}
(d\widetilde G_0)_v(0,(U_v-S_v)Y)=0\qquad(Y\perp v).
\end{align}
Since $U_v-S_v\ge 2aI$, every vertical derivative of $\widetilde G_0$ vanishes. Since the fibers of $\pi$ are connected, $\widetilde G_0=\phi\circ\pi$ for a function $\phi$ on $X$. Evaluating $G(x,\xi)=\phi(x)+\psi(\xi)$ at $x=o$ gives $\psi(\xi)=-\phi(o)$ for every $\xi$, as required.

Differentiating at fixed $\xi$ gives $q_x(\xi)=\grad\phi(x)+hv_{x,\xi}$. Thus the scores fill the sphere of radius $h$ centered at $\grad\phi(x)$. Near any given point choose fixed poles $\xi_0,\ldots,\xi_n$ whose scores $q_i=q_x(\xi_i)$ remain affinely independent. Subtracting the squared radius identities gives
\begin{align}\label{eq:gaugecenter}
2\langle\grad\phi(x),q_i-q_0\rangle=|q_i|^2-|q_0|^2\qquad(1\le i\le n).
\end{align}
This nonsingular linear system has smooth coefficients, so $\phi$ is smooth. Since $P_o(\cdot,\xi)$ is harmonic, $\Delta\log P_o(\cdot,\xi)+|\grad\log P_o(\cdot,\xi)|^2=0$. With $\grad B_\xi(x)=-v_{x,\xi}$ and $\Delta B_\xi(x)=H(x,v_{x,\xi})$ this is \eqref{eq:affineN}.
\end{proof}

For $\xi\ne\eta$ let $k_{\xi\eta}=G(\cdot,\eta)-G(\cdot,\xi)$, a $C^2$ function on $X$. By \eqref{eq:defect}, $k_{\xi\eta}$ is constant on the image of every geodesic from $\xi$ to $\eta$, with value $k(\xi,\eta)$.

\begin{lemma}\label{lem:facts}
Let $(X,g)$ be a pinched Hadamard manifold. Suppose that $\delta_\omega=2h\,d$ on $X\times X$ for a constant $h>0$. Fix $o\in X$, define $G$ by \eqref{eq:Gdef}, and let $\Theta_o$ be the Na\"im kernel based at $o$. For distinct $\xi,\eta\in\pa X$ put $k_{\xi\eta}=G(\cdot,\eta)-G(\cdot,\xi)$.
\begin{enumerate}[label=(\arabic*), ref=(\arabic*)]
\item\label{item:existing-10} Each $k_{\xi\eta}$ is $4h$-Lipschitz.
\item\label{item:existing-11} For $\zeta\in\pa X\setminus\{\xi,\eta\}$ the limit $L_\zeta(\xi,\eta)=\lim_{z\to\zeta}k_{\xi\eta}(z)$ exists, and
\begin{align}\label{eq:N}
&L_\zeta(\xi,\eta)=N(\zeta,\eta)-N(\zeta,\xi),&&  N(\zeta,\eta)=\log\Theta_o(\zeta,\eta)-2h\,(\zeta|\eta)_o.
\end{align}
The function $N$ is symmetric on $\pa^2X$.
\end{enumerate}
\end{lemma}

\begin{proof}
Differentiation gives $\grad k_{\xi\eta}(x)=(q_x(\eta)-q_x(\xi))-h(v_{x,\eta}-v_{x,\xi})$. The first term has norm at most $2h$, because $\langle q_x(\eta)-q_x(\xi),w\rangle\le F_\omega(x,w)=2h|w|$ for every $w\in T_xX$, and the second has norm at most $2h$. For~\ref{item:existing-11}, \eqref{eq:bhp} gives the limit of $\log P_o(z,\eta)-\log P_o(z,\xi)$, and $\beta_\eta(z,o)-\beta_\xi(z,o)=2(z|\xi)_o-2(z|\eta)_o$ tends to $2(\zeta|\xi)_o-2(\zeta|\eta)_o$.
\end{proof}

\begin{lemma}\label{lem:defectformula}
Let $(X,g)$ be a pinched Hadamard manifold. Suppose that $\delta_\omega=2h\,d$ on $X\times X$ for a constant $h>0$. Fix $o\in X$. Let $k$ and $c_k$ be given by \eqref{eq:defect} and \eqref{eq:ck}, and let $L_\zeta(\xi,\eta)$ be the limit in item~\ref{item:existing-11} of Lemma~\ref{lem:facts}. Then for pairwise distinct $\xi_1,\xi_2,\xi_3\in\pa X$,
\begin{align}\label{eq:defectformula}
c_k(\xi_1,\xi_2,\xi_3)=L_{\xi_2}(\xi_1,\xi_3)-k(\xi_1,\xi_3).
\end{align}
\end{lemma}

\begin{proof}
Parametrize the geodesics $\gamma$ from $\xi_1$ to $\xi_2$ and $\sigma$ from $\xi_3$ to $\xi_2$ at unit speed with $B_{\xi_2}(\gamma(0))=B_{\xi_2}(\sigma(0))=0$. Their initial velocities lie on the same strong stable leaf, so $d(\gamma(t),\sigma(t))\to0$ as $t\to\infty$ by \eqref{eq:sasakicontract}. By \eqref{eq:defect} and the Lipschitz bound in Lemma~\ref{lem:facts},
\begin{align}
\begin{aligned}
k(\xi_1,\xi_2)+k(\xi_2,\xi_3)
&=k_{\xi_1\xi_2}(\gamma(t))+k_{\xi_2\xi_3}(\sigma(t))\\
&=k_{\xi_1\xi_3}(\gamma(t))+o(1).
\end{aligned}
\end{align}
Letting $t\to\infty$ and adding $k(\xi_3,\xi_1)=-k(\xi_1,\xi_3)$ gives \eqref{eq:defectformula}.
\end{proof}

\begin{lemma}\label{lem:green}
Let $(X,g)$ be a pinched Hadamard manifold. Suppose that $\delta_\omega=2h\,d$ on $X\times X$ for a constant $h>0$. Let $\Green$ be the minimal positive Green function of $-\Delta_g$. There is a constant $C\ge1$, independent of the points $o,x\in X$, such that
\begin{align}\label{eq:greenest}
C^{-1}e^{-h\,d(o,x)}\le\Green(o,x)\le Ce^{-h\,d(o,x)}
\end{align}
whenever $d(o,x)\ge1$.
\end{lemma}

\begin{proof}
Sum the estimates \eqref{eq:greenfunk} for the pairs $(o,x)$ and $(x,o)$, and use the symmetry of $\Green$ and $D^+(o,x)+D^+(x,o)=2h\,d(o,x)$. This proves the assertion for $d(o,x)\ge2$. For $1\le d(o,x)\le2$, the Green function $\Green(o,x)$ is bounded above and below by positive constants independent of the points \cite[Lemma~3.4(b)]{BH}, and so is $e^{-h\,d(o,x)}$.
\end{proof}

\begin{proof}[Proof of Theorem~\ref{thm:C}]
By Lemma~\ref{lem:defectformula} and \eqref{eq:N}, using the symmetry of $N$, for any three distinct boundary points,
\begin{align}\label{eq:cyclicpair}
k(\xi_1,\xi_2)+k(\xi_2,\xi_3)=N(\xi_2,\xi_3)-N(\xi_1,\xi_2).
\end{align}
Adding this identity and its two cyclic permutations cancels all terms on the right, whereas the left equals $2c_k(\xi_1,\xi_2,\xi_3)$. Therefore $c_k\equiv0$. Lemma~\ref{lem:N1} gives $G(x,\xi)=\phi(x)-\phi(o)$, independently of $\xi$, so $k\equiv0$. Equation \eqref{eq:cyclicpair} now implies that $N$ has the same value on all distinct pairs sharing a boundary point. Symmetry and the existence of third points give constancy on $\pa^2X$. Exponentiating \eqref{eq:N} gives \eqref{eq:intro-naim}. Taking the indicated quotient gives \eqref{eq:intro-cr}. Lemma~\ref{lem:N1} gives \eqref{eq:intro-gauge} and \eqref{eq:intro-affine}. The kernel determines $\phi(x)-\phi(o)$ for every $x$, proving uniqueness up to a constant. For $x\ne y$, the minimum of $\beta_\xi(y,x)$ over $\xi\in\pa X$ is $-d(x,y)$, attained at the endpoint of the ray from $x$ through $y$. Maximizing $\log K(y,x,\xi)$ therefore gives
\begin{align}\label{eq:scalarfunk}
D^+(x,y)=h\,d(x,y)+\phi(y)-\phi(x).
\end{align}
Hence \eqref{eq:asymmetry} bounds the oscillation of $\phi$.

The Green function estimate follows from Lemma~\ref{lem:green}, which uses only global homothety and pinching. Finally, integrating $q_x(\xi)=\grad\phi(x)+hv_{x,\xi}$ against $\omega_x$ and using the mean-zero identity of Lemma~\ref{lem:width} gives
\begin{align}\label{eq:bary}
\grad\phi(x)=-h\int_{\pa X}v_{x,\xi}\,d\omega_x(\xi).
\end{align}
Thus harmonic measure is visually balanced if and only if $\phi$ is constant.
\end{proof}

\subsection{Riccati identities and the scalar gauge}\label{sec:second}

Throughout this subsection, suppose that global homothety holds with constant $2h$, and let $\phi$ be the scalar gauge of Theorem~\ref{thm:C}. Set
\begin{align}\label{eq:gaugeA}
A=h+h^{-1}(\Delta\phi+|\grad\phi|^2).
\end{align}
By \eqref{eq:affineN}, $H(x,v)=A(x)+2d\phi_x(v)$ for $v\in S_xX$. Subtracting the value at $-v$ gives $H(x,v)-H(x,-v)=4d\phi_x(v)$. Along the orbit of $v$ the left-hand side is $-\operatorname{tr}(S+U)$. Differentiating and applying \eqref{eq:riccatieq} gives
\begin{align}\label{eq:obsB}
&4\,\nabla^2\phi(v,v)=|S_v|^2+|U_v|^2+2\operatorname{Ric}(v,v),&& H(x,v)-H(x,-v)=4\langle\grad\phi(x),v\rangle.
\end{align}
Thus the odd part of $H$ is a derivative along the flow. To relate it to the Riccati operators, set, as in \cite{HKS,KPP,SS,Zimmer},
\begin{align}\label{eq:Dop}
D_v=U_v-S_v=\bigl(\nabla\grad B_{\xi_-(v)}+\nabla\grad B_{\xi_+(v)}\bigr)_x\big|_{v^\perp}\qquad(v\in S_xX).
\end{align}
It satisfies $2aI\le D_v\le2bI$ and $D_{-v}=D_v$. As in Section~\ref{sec:prelim}, $D$ stands for $t\mapsto D_{\varphi_tv}$ along an orbit. The Riccati equation gives
\begin{align}\label{eq:scalarDric}
D'=S^2-U^2=-\tfrac12\bigl((S+U)D+D(S+U)\bigr).
\end{align}
Taking the trace after multiplication by $D^{-1}$ and using $(\log\det D)'=\operatorname{tr}(D^{-1}D')$ gives
\begin{align}\label{eq:logdet}
\Xf\log\det D=-\operatorname{tr}(S+U)=H(x,v)-H(x,-v).
\end{align}
For reversible horospherical mean curvature the right-hand side vanishes. Here \eqref{eq:obsB} shows instead that $\log\det D-4\phi\circ\pi$ is flow invariant.

\begin{lemma}\label{lem:weightedgauge}
Let $(X,g)$ be a pinched Hadamard manifold. Suppose that $\delta_\omega=2h\,d$ on $X\times X$ for a constant $h>0$. Fix $o\in X$, let $\phi$ satisfy \eqref{eq:intro-gauge}, and define $A$ by \eqref{eq:gaugeA}. Put $D_v=U_v-S_v$ for $v\in SX$. For every $v\in SX$,
\begin{align}\label{eq:traceD}
\operatorname{tr}D_v&=2A(\pi v),\\
\label{eq:traceDprime} 2dA(v)&=|S_v|^2-|U_v|^2,\\
\label{eq:weightedRic} (\operatorname{Ric}-2\nabla^2\phi)(v,v)&=-\tfrac12(|S_v|^2+|U_v|^2).
\end{align}
For every $\xi\in\pa X$, the divergence of the unit vector field $\grad B_\xi$ with respect to the weighted measure $e^{2\phi}d\operatorname{vol}_g$, namely $\Delta B_\xi+2d\phi(\grad B_\xi)$, equals $A$. Moreover, for every $s\in\mathbb R$ and $\xi\in\pa X$ the positive function $w_{s,\xi}=e^{\phi-sB_\xi}$ satisfies
\begin{align}\label{eq:schrodingergauge}
\Delta w_{s,\xi}=(s-h)(s+h-A)w_{s,\xi}.
\end{align}
In particular, for every $s\in\mathbb R$, $\xi\in\pa X$, and real-valued $f\in C_c^\infty(X)$,
\begin{align}\label{eq:groundstate}
&\int_X\bigl(|\grad f|^2-(h-s)(s+h-A)f^2\bigr)\,d\operatorname{vol}_g=\int_X w_{s,\xi}^2\left|\grad\left(f/w_{s,\xi}\right)\right|^2\,d\operatorname{vol}_g\ge0.
\end{align}
\end{lemma}

\begin{proof}
Since $\operatorname{tr}D_v=H(x,-v)+H(x,v)$, equation \eqref{eq:affineN} gives \eqref{eq:traceD}. Taking the trace of \eqref{eq:scalarDric} and using \eqref{eq:traceD} gives \eqref{eq:traceDprime}. Equation \eqref{eq:weightedRic} is a rearrangement of \eqref{eq:obsB}. By \eqref{eq:affineN} at $v=v_{x,\xi}=-\grad B_\xi(x)$, $\Delta B_\xi+2d\phi(\grad B_\xi)=A$. Since $\Delta e^\phi=h(A-h)e^\phi$ by \eqref{eq:gaugeA} and $|\grad B_\xi|^2=1$, differentiation gives
\begin{align}
\frac{\Delta w_{s,\xi}}{w_{s,\xi}}=h(A-h)+s^2-sA=(s-h)(s+h-A).
\end{align}
Substituting $f=w_{s,\xi}(f/w_{s,\xi})$ and integrating the mixed term by parts gives \eqref{eq:groundstate}.
\end{proof}

Lemma~\ref{lem:uniformgauge} supplies the uniform continuity needed to apply Lemma~\ref{lem:flowconstant}, without any bound on the covariant derivative of curvature.

\begin{lemma}\label{lem:uniformgauge}
Let $(X,g)$ be a pinched Hadamard manifold. Suppose that $\delta_\omega=2h\,d$ on $X\times X$ for a constant $h>0$. Then $v\mapsto\log\det(U_v-S_v)$ is uniformly continuous for the Sasaki distance on $SX$.
\end{lemma}

\begin{proof}
Fix $0<\alpha<1$. Since the Ricci tensor is bounded and the injectivity radius is infinite, the $C^{1,\alpha}$ harmonic radius has a positive lower bound \cite[Theorem~1.2, $k=0$]{Hebey}. Thus about every $x\in X$ there are harmonic coordinates centered at $x$ on a Euclidean coordinate ball of fixed radius in which the metric is uniformly elliptic with uniformly bounded $C^{1,\alpha}$ norm. The fixed coordinate radius follows from uniform metric comparability on a geodesic ball of fixed radius. All subsequent shrinkings are independent of $x$.

For $\xi\in\pa X$ the function $P_x(\cdot,\xi)$ equals $1$ at $x$, so \eqref{eq:yau} bounds it above and away from zero on this ball, uniformly in $x$ and $\xi$. In harmonic coordinates the Laplacian has the form $\sum_{i,j=1}^n g^{ij}\partial_i\partial_j$. The interior Schauder estimate \cite[Theorem~6.2]{GT} therefore gives a uniform $C^{2,\alpha}$ bound for $P_x(\cdot,\xi)$ on a smaller ball. The positive lower bound gives the same regularity estimate for its logarithm. In particular the components of the scores are uniformly bounded in $C^{1,\alpha}$.

Let $\phi$ satisfy \eqref{eq:intro-gauge}. Choose poles $\xi_0,\ldots,\xi_n$ so that the vectors $v_{x,\xi_i}$ are the vertices of a regular simplex inscribed in $S_xX$. By $q_x(\xi)=\grad\phi(x)+hv_{x,\xi}$ the differences $q_x(\xi_i)-q_x(\xi_0)$, $1\le i\le n$, form a basis with uniformly bounded inverse matrix. The $C^{1,\alpha}$ bounds just obtained preserve this inverse bound, up to a fixed factor, on a smaller ball with the poles held fixed. Solving \eqref{eq:gaugecenter} there gives a uniform $C^{1,\alpha}$ bound for the components of $d\phi$. Since
\begin{align}\label{eq:gaugegradientbound}
h\,dB_\xi=d\phi-d\log P_x(\cdot,\xi),
\end{align}
the components of $dB_\xi$ have a uniform $C^{1,\alpha}$ bound for all poles.

It remains to control changes of pole. For $v,w\in SX$ put $x=\pi v$, $y=\pi w$, $\xi=\xi_+(v)$, and $\eta=\xi_+(w)$. For every $z\in X$ and $T>0$,
\begin{align}\label{eq:polecomparison}
T|v_{z,\xi}-v_{z,\eta}|
\le d(z,x)+d(\gamma_v(T),\gamma_w(T))+d(y,z).
\end{align}
Indeed, $\exp_z^{-1}$ is distance nonincreasing, and the distance between two rays with the same endpoint is nonincreasing by convexity and boundedness. Apply these facts to the rays from $z$ to $\xi$ and $\eta$ and insert $\gamma_v(T)$ and $\gamma_w(T)$ between their time-$T$ points. For fixed $T$, the middle term is at most $C_T d_{SX}(v,w)$ by the Jacobi equation and the curvature bounds. On the coordinate ball about $x$ the other two terms are uniformly bounded when $d_{SX}(v,w)\le1$. Choosing $T$ large and then $d_{SX}(v,w)$ small proves that $dB_\xi-dB_\eta$ tends uniformly to zero there as $d_{SX}(v,w)\to0$.

The same holds for the first coordinate derivatives on a smaller ball. Indeed, a difference quotient with step $s>0$ approximates each first derivative with error at most $Cs^\alpha$, uniformly by the uniform $C^{1,\alpha}$ bound on the components of $dB_\xi$ and $dB_\eta$. First choose $s$ small and then use uniform convergence of the component differences to zero. Thus the matrices of $\nabla\grad B_\xi$ and $\nabla\grad B_\eta$ at $x$ approach one another uniformly. The uniform $C^\alpha$ bound for these matrices also permits replacing $x$ by $y$ in the second matrix. Applying the same argument to $-v,-w$ controls the backward endpoints.

Finally, on $T_xX$ the endomorphism
\begin{align}\label{eq:augmentedD}
(\nabla\grad B_{\xi_+(v)})_x+(\nabla\grad B_{\xi_-(v)})_x+v\otimes v^\flat
\end{align}
equals $D_v=U_v-S_v$ on $v^\perp$ and the identity on $\mathbb Rv$. Its matrix and the corresponding matrix for $w$ in the same chart approach one another uniformly, since $d_{SX}(v,w)\to0$ also forces the coordinate components of $v$ and $w$ to approach one another by the uniform Christoffel symbol bounds. The matrices are bounded and their determinants are at least $(2a)^{n-1}$. Taking logarithms of determinants proves the assertion.
\end{proof}

\begin{lemma}\label{lem:flowconstant}
Let $(X,g)$ be a pinched Hadamard manifold. Equip $SX$ with the Sasaki metric. Every uniformly continuous function $Q:SX\to\mathbb R$ invariant under the geodesic flow and satisfying $Q(-v)=Q(v)$ is constant.
\end{lemma}

\begin{proof}
For $w\in W^{ss}(v)$ the Sasaki distance between $\varphi_tw$ and $\varphi_tv$ tends to zero as $t\to+\infty$ by \eqref{eq:sasakicontract}, so flow invariance and uniform continuity give $Q(w)=Q(v)$. Thus $Q$ is constant on each strong stable leaf. Flow invariance then gives constancy on each weak stable leaf, so $Q(v)=\widehat Q(\xi_+(v))$ for some function $\widehat Q$ on $\pa X$. The identity $Q(-v)=Q(v)$ gives $\widehat Q(\xi_+(v))=\widehat Q(\xi_-(v))$. Every pair of distinct boundary points is joined by a geodesic, hence $\widehat Q$ is constant.
\end{proof}

\begin{lemma}\label{thm:detD}
Let $(X,g)$ be a pinched Hadamard manifold of dimension $n\ge2$ with pinching constants $0<a\le b$ as in \eqref{eq:pinching}. Suppose that $\delta_\omega=2h\,d$ on $X\times X$ for a constant $h>0$. Fix $o\in X$ and let $\phi$ satisfy \eqref{eq:intro-gauge}. Then there is a constant $C>0$ such that $\det(U_v-S_v)=C e^{4\phi(\pi v)}$ for every $v\in SX$, and $\osc_{x\in X}\phi(x)\le\frac{n-1}{4}\log(b/a)$.
\end{lemma}
\begin{proof}
Let $Q(v)=\log\det D_v-4\phi(\pi v)$. By \eqref{eq:logdet} and \eqref{eq:obsB}, $\Xf Q=0$. Since $D_{-v}=D_v$, $Q\circ\iota=Q$. By Lemma~\ref{lem:uniformgauge}, $\log\det D$ is uniformly continuous. The bound $|\grad\phi|\le h$ from \eqref{eq:bary} and the fact that $\pi$ is distance nonincreasing show that $Q$ is uniformly continuous. By Lemma~\ref{lem:flowconstant}, $Q$ is constant. The oscillation bound follows from $(2a)^{n-1}\le\det D_v\le(2b)^{n-1}$, which holds because $2aI\le D_v\le2bI$.
\end{proof}

\begin{lemma}\label{cor:balance}
Let $(X,g)$ be a pinched Hadamard manifold. Suppose that $\delta_\omega=2h\,d$ on $X\times X$ for a constant $h>0$. Fix $o\in X$ and let $\phi$ satisfy \eqref{eq:intro-gauge}. For every $x\in X$,
\begin{align}\label{eq:fishergauge}
\mathcal I_x&=h^2\int_{\pa X}v_{x,\xi}^\flat\otimes v_{x,\xi}^\flat
\,d\omega_x(\xi)-d\phi_x\otimes d\phi_x,\\
\label{eq:fishertrace}
\operatorname{tr}_g\mathcal I_x&=h^2-|\grad\phi(x)|^2.
\end{align}
In particular $\operatorname{tr}_g\mathcal I\le h^2$.
The following are equivalent.
\begin{enumerate}[label=(\arabic*), ref=(\arabic*)]
\item\label{item:existing-16}
The function $\phi$ is constant, so that
$P_o(x,\xi)=e^{-h\beta_\xi(x,o)}$ for all $x\in X$ and $\xi\in\pa X$.
\item\label{item:existing-18}
For every $x\in X$ and $v\in S_xX$,
$H(x,v)=H(x,-v)$.
\item\label{item:existing-19}
For every $x\in X$,
$\int_{\pa X}v_{x,\xi}\,d\omega_x(\xi)=0$.
\item\label{item:fisher-trace}
The Fisher trace $\operatorname{tr}_g\mathcal I_x$ is independent of $x$.
\item\label{item:fisher-norm}
For every $x\in X$, $|q_x(\xi)|$ is independent of $\xi$.
\item\label{item:detconstant} The function $v\mapsto\det(U_v-S_v)$ is constant on $SX$.
\end{enumerate}
\end{lemma}

\begin{proof}
Substituting $q_x(\xi)=h\,v_{x,\xi}+\grad\phi(x)$
in the definition of $\mathcal I_x$ and using \eqref{eq:bary}
for the two mixed terms gives \eqref{eq:fishergauge}.
Taking its trace gives \eqref{eq:fishertrace} since
$|v_{x,\xi}|=1$ and $\omega_x$ is a probability measure.

The equivalences of \ref{item:existing-16} with
\ref{item:existing-18}, \ref{item:existing-19}, and
\ref{item:detconstant} follow from \eqref{eq:obsB},
\eqref{eq:bary}, and Lemma~\ref{thm:detD}, respectively.

By \eqref{eq:fishertrace}, \ref{item:existing-16} implies
\ref{item:fisher-trace}. Conversely, if
$\operatorname{tr}_g\mathcal I$ is constant, then
$|\grad\phi|$ is constant, say equal to $\kappa$.
Since $X$ is complete and $\grad\phi$ is bounded,
every maximal integral curve $\gamma$ of $\grad\phi$
is defined on $\mathbb R$ and satisfies
$\phi(\gamma(t))=\phi(\gamma(0))+\kappa^2t$
for all $t\in\mathbb R$. Since $\phi$ is bounded by
item~\ref{item:C-gauge} of Theorem~\ref{thm:C}, necessarily
$\kappa=0$, proving \ref{item:existing-16}.

Finally, for every $x\in X$ and $\xi\in\pa X$,
\begin{align}\label{eq:scorenorm}
|q_x(\xi)|^2=h^2+|\grad\phi(x)|^2
+2h\,d\phi_x(v_{x,\xi}).
\end{align}
Since $\xi\mapsto v_{x,\xi}$ maps $\pa X$ onto $S_xX$,
the left-hand side is independent of $\xi$ if and only if
the linear functional $d\phi_x$ is constant on $S_xX$,
equivalently, if and only if $d\phi_x=0$.
This proves the equivalence of \ref{item:existing-16}
and \ref{item:fisher-norm}.
\end{proof}

Condition~\ref{item:fisher-norm} characterizes harmonicity of the harmonic measure map $x\mapsto\omega_x$ with respect to the Fisher metric, as shown by Itoh and Satoh \cite[Theorem~1.2]{ItSa11}. In the present setting this can be seen directly in the square-root realization $\Psi(x)=2\sqrt{P_o(x,\cdot)}$ on the sphere of radius two in $L^2(\pa X,\omega_o)$. Differentiation in this Hilbert space is justified by Lemma~\ref{lem:jointcont}. The tension field of $\Psi$, regarded as a map into that sphere, is the component of $\Delta\Psi$ tangent to the sphere, namely $\mathcal T(\Psi)=\Delta\Psi+\tfrac14|d\Psi|^2\Psi$. Since $|d\Psi_x|^2=\operatorname{tr}_g \mathcal I_x$ and $P_o(\cdot,\xi)$ is harmonic, its value at $x\in X$ is the function of $\xi\in\pa X$ given by
\begin{align}\label{eq:fisher-tension}
\begin{aligned}
\mathcal T(\Psi)(x)&=\Delta\Psi(x)+\tfrac14|d\Psi_x|^2\Psi(x) =\tfrac12\sqrt{P_o(x,\cdot)}\bigl(\operatorname{tr}_g \mathcal I_x-|q_x(\cdot)|^2\bigr).
\end{aligned}
\end{align}
Continuity in the pole and full support of $\omega_o$ show that vanishing of the tension field is equivalent to pole independence of $|q_x(\xi)|$. If global Hilbert homothety holds and $\mathcal I=\lambda g$ for a constant $\lambda$, then $\phi$ is constant by \ref{item:fisher-trace} and $\lambda=h^2/n$ by \eqref{eq:fishertrace}. So global Hilbert homothety together with infinitesimal Fisher homothety gives asymptotic harmonicity, without the minimality assumption of \cite[Theorem~1.3]{ItSa11}.

Condition~\ref{item:existing-19} says that each $x\in X$ is the barycenter of $\omega_x$ in the sense of Besson, Courtois, and Gallot \cite{BCG}, so that the harmonic measure map is a section of their barycenter map, which is also studied by Itoh and Satoh \cite{ItSaSurvey}. In the Finsler language of Lemma~\ref{lem:funk}, under global homothety the harmonic Funk function is the Randers function $p=h|\cdot|+d\phi$, and the remaining scalar-gauge problem asks whether its exact part vanishes.

\section{Consequences of the scalar gauge}\label{sec:consequences}

Whenever global homothety holds with constant $2h$, $\phi$ denotes the scalar gauge of Theorem~\ref{thm:C}, and $D_v$ and $A$ are defined by \eqref{eq:Dop} and \eqref{eq:gaugeA}, respectively.

\subsection{Scalar directions, dimension three, and warped products}\label{sec:scalar}

\begin{lemma}\label{lem:scalardirection}
Let $(X,g)$ be a pinched Hadamard manifold of dimension $n\ge3$. Suppose that $\delta_\omega=2h\,d$ on $X\times X$ for a constant $h>0$. If for every $x\in X$ there is some $v\in S_xX$ for which $D_v=U_v-S_v$ is a scalar operator, that is, a multiple of the identity of $v^\perp$, then $X$ has constant sectional curvature $-h^2/(n-1)^2$.
\end{lemma}

\begin{proof}
By \eqref{eq:traceD} and Lemma~\ref{thm:detD}, the trace and determinant of $D_w$ are independent of $w\in S_xX$. If $D_v$ is scalar, equality holds in the arithmetic--geometric mean inequality for its positive eigenvalues, and hence for those of every $D_w$. Thus $D_w=2A(x)I/(n-1)$ for every $w\in S_xX$.

Since $D$ is a positive scalar operator along every geodesic, \eqref{eq:scalarDric} implies that $S+U$ is scalar, and so is $S$. By the Riccati equation \eqref{eq:riccatieq} for $S$, the curvature endomorphism $\mathcal R_v$ is scalar for every $v\in SX$. Thus the sectional curvature is isotropic at each point, and the Schur theorem on pointwise isotropic sectional curvature makes it constant. Compare the characterization of real space forms by totally umbilic horospheres in \cite[Theorem~1.1]{ItSa13}. A real hyperbolic metric of curvature $-\kappa^2$ has volume entropy $(n-1)\kappa$, so \eqref{eq:intro-symmetric} gives $2h=2(n-1)\kappa$ and identifies the curvature as $-h^2/(n-1)^2$.
\end{proof}

\begin{proof}[Proof of Theorem~\ref{thm:E}]
Lemma~\ref{thm:detD} gives the determinant identity and the oscillation bound.

Assume $n=3$. The trace and determinant of the positive self-adjoint operator $D_v$ of the two-dimensional space $v^\perp$ are independent of $v\in S_xX$ by \eqref{eq:traceD} and Lemma~\ref{thm:detD}, so its two eigenvalues are constant on the fiber. If they were distinct, Lemma~\ref{lem:riccontinuity} would imply that their eigenspaces give continuous real line subbundles of $TS_xX\simeq TS^2$. Every real line bundle over $S^2$ is trivial, contradicting the nonexistence of a nowhere-zero tangent vector field. Hence $D_v$ is scalar for every $v$. Lemma~\ref{lem:scalardirection} gives the conclusion.
\end{proof}

\begin{theorem}\label{thm:isotropicwarp}
Let $n\ge2$ and let $X=\mathbb R\times\mathbb R^{n-1}$ be a pinched Hadamard manifold whose metric has the form
\begin{align}
g=dt^2+f(t)^2g_{\mathbb R^{n-1}},
\end{align}
where $f:\mathbb R\to(0,\infty)$ is smooth and $g_{\mathbb R^{n-1}}$ is the Euclidean metric. If $\delta_\omega=c\,d$ on $X\times X$ for a constant $c>0$, then $X$ has constant sectional curvature $-c^2/(4(n-1)^2)$.
\end{theorem}

\begin{proof}
For $n=2$ the conclusion follows from Theorem~\ref{thm:surfaces}. For $n\ge3$ fix $(t,y)\in X$. The group $O(n-1)$ acting by rotations and reflections about $y$ in the $\mathbb R^{n-1}$ factor fixes $\partial_t$ at $(t,y)$ and acts on its orthogonal complement by the standard representation. By the equivariance of the Riccati operators under isometries, $D_{\partial_t}$ commutes with this action and hence is scalar, since each of its eigenspaces is invariant and the action is irreducible. Lemma~\ref{lem:scalardirection} with $h=c/2$ gives the stated curvature.
\end{proof}

\subsection{Homogeneous manifolds and abelian Heintze groups}\label{sec:heintze}

Connell \cite[Theorem~2]{Connell} gives several measure-theoretic characterizations of asymptotic harmonicity for negatively curved homogeneous spaces, including the condition $\tau=h$ with $h$ the volume entropy. His Theorem~1 also shows that coincidence of the natural boundary measure classes alone is insufficient in this setting. Theorem~\ref{thm:D} supplies a condition on the exact harmonic Hilbert pseudodistance implying asymptotic harmonicity.

\begin{lemma}\label{lem:N2}
Let $(X,g)$ be a homogeneous pinched Hadamard manifold. Suppose that $\delta_\omega=2h\,d$ on $X\times X$ for a constant $h>0$. Fix $o\in X$ and let $\phi$ satisfy \eqref{eq:intro-gauge}. Then $\phi$ is constant, and $X$ is asymptotically harmonic with horospherical mean curvature $h$.
\end{lemma}

\begin{proof}
Let $s$ be an isometry of $X$. Since \eqref{eq:intro-gauge} holds with the same $\phi$ for every base point, the identities $K(sx,sy,s\xi)=K(x,y,\xi)$ and $\beta_{s\xi}(sx,sy)=\beta_\xi(x,y)$ give $\phi(sx)-\phi(sy)=\phi(x)-\phi(y)$ for all $x,y\in X$. So $\phi(sx)-\phi(x)$ is independent of $x$, and consequently $\phi(s^jx)-\phi(x)=j\bigl(\phi(sx)-\phi(x)\bigr)$ for every positive integer $j$. Since $\phi$ is bounded by Theorem~\ref{thm:C}, $\phi(sx)=\phi(x)$. Since the isometry group acts transitively, $\phi$ is constant, and \eqref{eq:affineN} gives $H\equiv h$.
\end{proof}

\begin{proof}[Proof of Theorem~\ref{thm:D}]
Theorem~\ref{thm:C} and Lemma~\ref{lem:N2} give asymptotic harmonicity with mean curvature $h$. The converse follows from Lemma~\ref{lem:if}.
\end{proof}

Let $k\ge1$ and let $D$ be a positive definite symmetric endomorphism of Euclidean $\mathbb R^k$. The Heintze group $X=\mathbb R^k\rtimes_D\mathbb R$ is the manifold $\mathbb R^k\times\mathbb R$ with multiplication $(x,t)(y,s)=(x+e^{tD}y,t+s)$. Equip $X$ with the left-invariant metric $g$ whose value at the identity is the Euclidean inner product on $\mathbb R^k\oplus\mathbb R$. In coordinates $(x_1,\ldots,x_k,t)$ associated with an orthonormal eigenbasis of $D$ with eigenvalues $\lambda_1,\ldots,\lambda_k$, this metric is
\begin{align}\label{eq:heintzemetric}
g=dt^2+\sum_{i=1}^k e^{-2\lambda_i t}\,dx_i^2.
\end{align}

\begin{corollary}\label{cor:abelianheintze}
Let $k\ge1$ and let $D$ be a positive definite symmetric endomorphism of $\mathbb R^k$. The Heintze group $X=\mathbb R^k\rtimes_D\mathbb R$ with the metric \eqref{eq:heintzemetric} is a pinched Hadamard manifold. For every $h>0$, the identity $\delta_\omega=2h\,d$ holds on $X\times X$ if and only if $D=(h/k)I$.
\end{corollary}

\begin{proof}
Set $\Lambda=\sum_{i=1}^k\lambda_i$. The vector fields $\pa_t$ and $E_i=e^{\lambda_i t}\pa_{x_i}$, $1\le i\le k$, form a left-invariant orthonormal frame. The Koszul formula gives $\nabla_{\pa_t}\pa_t=\nabla_{\pa_t}E_i=0$, $\nabla_{E_i}\pa_t=-\lambda_i E_i$, and $\nabla_{E_i}E_j=\delta_{ij}\lambda_i\pa_t$. Consequently the curvature operator on bivectors is diagonal in the basis formed by the $\pa_t\wedge E_i$ and the $E_i\wedge E_j$ with $i<j$, with $\sec_g(\pa_t,E_i)=-\lambda_i^2$ and $\sec_g(E_i,E_j)=-\lambda_i\lambda_j$. The sectional curvature of any two-plane is a convex combination of these numbers, so it lies between $-\max_{1\le i\le k}\lambda_i^2$ and $-\min_{1\le i\le k}\lambda_i^2$. Since a homogeneous metric is complete, $\mathbb R^k\rtimes_D\mathbb R$ is a pinched Hadamard manifold. Moreover $\operatorname{Ric}(E_i,E_i)=-\Lambda\lambda_i$.

The curves $t\mapsto(x,t)$ are unit-speed geodesics, since $\nabla_{\pa_t}\pa_t=0$. The distance between any two of them at height $t$ tends to zero as $t\to+\infty$, so they have a common forward endpoint $\xi_\infty\in\pa X$. Thus $\pa_t$ is the field of unit vectors pointing to $\xi_\infty$, the Busemann function $B_{\xi_\infty}$ equals $-t$ up to an additive constant, and $\Delta B_{\xi_\infty}=-\operatorname{div}\pa_t=\Lambda$.

Suppose now that $\delta_\omega=2h\,d$. By Theorem~\ref{thm:D}, $H\equiv h$, and evaluation at the vectors $\pa_t$ gives $h=\Lambda$. Hence $\operatorname{tr}S_v=-H(x,v)=-\Lambda$ for every $v\in SX$. Differentiating this identity along an orbit and taking the trace of the Riccati equation \eqref{eq:riccatieq} gives $\operatorname{tr}(S_v^2)=-\operatorname{Ric}(v,v)$. With $v=E_i$ and the Cauchy--Schwarz inequality on the $k$-dimensional space $v^\perp$,
\begin{align}\label{eq:heintzeric}
&\Lambda\lambda_i=\operatorname{tr}(S_{E_i}^2)\ge\frac{(\operatorname{tr}S_{E_i})^2}{k}=\frac{\Lambda^2}{k}&& (1\le i\le k).
\end{align}
All $\lambda_i$ are at least $\Lambda/k$, and their sum is $\Lambda$, so they are all equal to $\Lambda/k=h/k$. Conversely, if $D=\lambda I$ with $\lambda>0$, then the metric \eqref{eq:heintzemetric} has constant curvature $-\lambda^2$ and volume entropy $k\lambda$, so $\delta_\omega=2k\lambda\,d$ by \eqref{eq:intro-symmetric}, and this equals $2h\,d$ exactly when $\lambda=h/k$.
\end{proof}

\begin{remark}
The classification of asymptotically harmonic homogeneous spaces in \cite[Theorem~1.1]{Heber} assumes that the metric is Einstein. Theorem~\ref{thm:D} does not establish this additional hypothesis.
\end{remark}

\subsection{Exponential volume growth and finite-volume quotients}\label{sec:finitevolume}

Castillon and Sambusetti \cite[Theorem~4.1]{CastillonSambusetti} characterize asymptotic harmonicity of Hadamard manifolds with $\sec_g\le-a^2<0$ by a uniform directional asymptotic equivalent for the radial volume density. Let $J_v$ be the radial Jacobi operator along $\gamma_v$ with $J_v(0)=0$ and $J'_v(0)=I$, and let $h$ be the volume entropy. The condition is the existence of a positive function $\rho$ on $SX$ such that
\begin{align}\label{eq:directional-asymptotic}
\lim_{t\to\infty}\frac{\det J_v(t)}{\rho(v)e^{ht}}=1
\end{align}
uniformly for $v\in SX$. Lemma~\ref{lem:spheregrowth} gives uniform two-sided bounds for the integrated radial density under global homothety, without assuming asymptotic harmonicity.

\begin{lemma}\label{lem:spheregrowth}
Let $(X,g)$ be a pinched Hadamard manifold of dimension $n\ge2$. Suppose that $\delta_\omega=2h\,d$ on $X\times X$ for a constant $h>0$. There are positive constants $c_0$ and $C_0$ such that, for every $x\in X$ and $r\ge2$, the $(n-1)$-dimensional Riemannian measure of the geodesic sphere $\pa B(x,r)$ satisfies
\begin{align}\label{eq:spheregrowth}
c_0e^{hr}\le\operatorname{Area}_g(\partial B(x,r))\le C_0e^{hr}.
\end{align}
\end{lemma}

\begin{proof}
By Lemma~\ref{lem:green}, uniformly for $x,y$ with $d(x,y)\ge1$, the positive Green function of $-\Delta$ is comparable to $e^{-h d(x,y)}$. Write $s=d(x,\cdot)$ and choose $\alpha=(n-1)a/2>0$. The continuous radial function $w_r$ equal to $1$ on $B(x,r)$ and to $e^{-\alpha(s-r)}$ outside it satisfies, in the distributional sense,
\begin{align}\label{eq:radialbarrier}
-\Delta w_r\ge \alpha^2e^{-\alpha}\,\mathbf 1_{\{r<s<r+1\}}.
\end{align}
Indeed $\Delta s\ge(n-1)a$ away from $x$, and the downward jump of the radial derivative at $r$ contributes a nonnegative surface measure to $-\Delta w_r$. Comparison with the Dirichlet Green potential of the right-hand side of \eqref{eq:radialbarrier} on balls centered at $x$, followed by exhaustion, gives
\begin{align}\label{eq:annuluspotential}
\int_{B(x,r+1)\setminus B(x,r)}\Green(x,y)\,d\operatorname{vol}_g(y)\le\alpha^{-2}e^\alpha w_r(x)=\alpha^{-2}e^\alpha.
\end{align}
The uniform lower bound for $\Green$ gives an upper bound $Ce^{hr}$ for the volume of this annulus. Geodesic sphere area is nondecreasing by the Hessian comparison theorem, so this also bounds the area at radius $r$.

For the lower bound, since $-\Delta\Green(x,\cdot)=\delta_x$, the flux of $-\grad\Green(x,\cdot)$ through $\partial B(x,r)$ is $1$. The local gradient estimate for positive harmonic functions, applied on balls of radius $1$ centered on $\partial B(x,r)$, gives $|\grad_y\Green(x,y)|\le C\Green(x,y)\le C'e^{-hr}$. Hence
\begin{align}
1=-\int_{\partial B(x,r)}\partial_s\Green(x,y)\,dA_g(y)\le C'e^{-hr}\operatorname{Area}_g(\partial B(x,r)),
\end{align}
which proves the lower bound.
\end{proof}

\begin{proof}[Proof of Theorem~\ref{thm:F}]
Lemma~\ref{lem:spheregrowth} gives \eqref{eq:intro-area}. Let $\Gamma$ be a discrete group of isometries acting freely and properly discontinuously on $X$ and suppose that $M=\Gamma\backslash X$ has finite volume in the induced metric. By isometry equivariance and boundedness of the scalar gauge, as in Lemma~\ref{lem:N2}, the function $\phi$ descends to $M$. By \eqref{eq:bary} the gradient of $\phi$ is bounded, and $H$ is bounded by \eqref{eq:meancurv}. Thus \eqref{eq:affineN} also bounds $\Delta\phi$.

Let $J_v$ be the radial Jacobi operator of \eqref{eq:directional-asymptotic}, and let $J^u_v$ and $J^s_v$ be the unstable and stable Jacobi operators along $\gamma_v$ defined in Section~\ref{sec:prelim}. Comparison of the initial values and initial derivatives gives
\begin{align}\label{eq:finitevoljacobi}
J_v(t)&=(J^u_v(t)-J^s_v(t))(U_v-S_v)^{-1}.
\end{align}
Equivalently,
\begin{align}\label{eq:finitevolfactor}
J_v(t)=J^u_v(t)\bigl(I-J^u_v(t)^{-1}J^s_v(t)\bigr)(U_v-S_v)^{-1}.
\end{align}
Since $(J^u_v)'=UJ^u_v$, $\det J^u_v(t)=\exp\int_0^t\operatorname{tr}U_{\varphi_sv}\,ds$. By \eqref{eq:stablejacobi}, $\|J^u_v(t)^{-1}J^s_v(t)\|\le e^{-2at}$ for $t\ge0$. For $t\ge2$ the singular values of the middle factor in \eqref{eq:finitevolfactor} therefore lie in $[1-e^{-4a},1+e^{-4a}]$, and its determinant is positive, because $I-\lambda J^u_v(t)^{-1}J^s_v(t)$ is invertible for $0\le\lambda\le1$. So this determinant lies between $(1-e^{-4a})^{n-1}$ and $(1+e^{-4a})^{n-1}$. The determinant of the last factor lies between $(2b)^{-(n-1)}$ and $(2a)^{-(n-1)}$, because $2aI\le U_v-S_v\le2bI$. Taking determinants in \eqref{eq:finitevolfactor} gives a constant $C_1$ independent of $v$ such that
\begin{align}\label{eq:finitevoljacest}
&\left|\log\det J_v(t)-\int_0^t\operatorname{tr}U_{\varphi_s v}\,ds\right|\le C_1 && (t\ge2).
\end{align}

Let $m_L$ be the Liouville probability measure on $SM$, which exists by the finite-volume hypothesis. It is geodesic-flow invariant and flip invariant. Integrating \eqref{eq:finitevoljacest}, using flow invariance, and then the Jensen inequality, gives
\begin{align}\label{eq:finitevoljensen}
\begin{aligned}
t\int_{SM}\operatorname{tr}U_v\,dm_L(v)
&\le C_1+\int_{SM}\log\det J_v(t)\,dm_L(v)\\
&\le C_1+\log\left(\int_{SM}\det J_v(t)\,dm_L(v)\right).
\end{aligned}
\end{align}
For $x\in M$, choose a lift $\tilde x\in X$. The integral on the right is the average of $\operatorname{Area}_g(\pa B(\tilde x,t))$ over $M$ with respect to normalized Riemannian volume, divided by the area of the Euclidean unit $(n-1)$-sphere. By \eqref{eq:spheregrowth} it is bounded by $C_2 e^{ht}$ with $C_2$ independent of $t$. Divide \eqref{eq:finitevoljensen} by $t$ and let $t\to\infty$ to obtain
\begin{align}\label{eq:finitevoltrace}
\int_{SM}\operatorname{tr}U_v\,dm_L(v)\le h.
\end{align}

Since $\grad\phi$ and $\Delta\phi$ are bounded, $\int_M\Delta\phi\,d\operatorname{vol}_g=0$. To see this, integrate by parts with compactly supported Lipschitz cutoffs equal to $1$ on the ball of radius $r$ about a fixed point of $M$, vanishing outside the ball of radius $2r$, and with gradients bounded by $1/r$. The error is at most $\Vol(M)\sup_{x\in M}|\grad\phi(x)|/r$, which tends to zero, and dominated convergence applies to the Laplacian term. Integrating \eqref{eq:affineN} and using flip invariance consequently gives
\begin{align}\label{eq:finitevolenergy}
\int_{SM}\operatorname{tr}U_v\,dm_L(v)=\int_{SM}H(x,v)\,dm_L(v)
=h+\frac{1}{h\Vol(M)}\int_M|\grad\phi|^2\,d\operatorname{vol}_g.
\end{align}
Together with \eqref{eq:finitevoltrace}, this implies $\grad\phi=0$. Formula \eqref{eq:affineN} gives $H\equiv h$.
\end{proof}

\begin{proof}[Second proof of Theorem~\ref{thm:A}]
If $\delta_\omega=c\,d$, Theorems~\ref{thm:C} and~\ref{thm:F} with $h=c/2$ give asymptotic harmonicity, since the quotient is closed. Theorem~\ref{thm:ahrigidity} gives local symmetry. Conversely, if $M$ is locally symmetric, the volume entropy of $X$ equals $\htop$, as shown at the end of the proof of Theorem~\ref{thm:B}. Hence \eqref{eq:intro-symmetric} gives $\delta_\omega=2\htop\,d$.
\end{proof}

\subsection{Compact perturbations of real hyperbolic space}\label{sec:compactperturb}

\begin{theorem}\label{thm:compactperturb}
Let $(X,g)$ be a pinched Hadamard manifold of dimension $n\ge2$. Suppose that there exist compact subsets $K_X\subset X$ and $K_0\subset\mathbb H^n$ and an isometry $\Phi_0$ of $X\setminus K_X$ onto $\mathbb H^n\setminus K_0$ for the restricted Riemannian metrics, where $\mathbb H^n$ has curvature $-1$. If $\delta_\omega=c\,d$ on $X\times X$ for a constant $c>0$, then $X$ is isometric to real hyperbolic space of curvature $-1$.
\end{theorem}

\begin{proof}
The dimension-two case follows from Theorem~\ref{thm:surfaces}, so suppose $n\ge3$, and write $m=n-1$ and $c=2h$. Objects attached to $\mathbb H^n$ are marked by the superscript $\mathbb H$.

Fix $y_0\in\mathbb H^n$ and $r>0$ such that $K_0$ lies in the open ball $B^{\mathbb H}(y_0,r)$. Put
\begin{align}\label{eq:exteriorregion}
&E=\Phi_0^{-1}\bigl(\mathbb H^n\setminus\overline{B^{\mathbb H}(y_0,r)}\bigr),&& K=X\setminus E,
\end{align}
and let $\Phi\colon E\to\mathbb H^n\setminus\overline{B^{\mathbb H}(y_0,r)}$ be the restriction of $\Phi_0$. It is an isometry, so it maps geodesics of $X$ contained in $E$ to hyperbolic geodesics, and $d\Phi$ maps the unit tangent bundle $SE$ of $E$ isometrically for the Sasaki metrics, preserving horizontal and vertical components. The set $\Sigma=\Phi_0^{-1}(\pa B^{\mathbb H}(y_0,r))$ is compact, and $X\setminus(K_X\cup\Sigma)$ is the disjoint union of the open sets $E$ and $\Phi_0^{-1}(B^{\mathbb H}(y_0,r)\setminus K_0)$. The set $E$ is unbounded, because the preimage under $\Phi$ of a hyperbolic ray issuing radially from $y_0$ outside the closed ball is a geodesic ray of $X$. The complement in $X$ of a sufficiently large closed metric ball is connected, does not meet $K_X\cup\Sigma$, and meets $E$, so it is contained in $E$. Hence $K$ is compact. To identify its boundary, each $x\in E$ can be joined to $\Sigma$ by the lift of the radial segment from $\Phi(x)$ to the sphere of radius $r$. This lift is a geodesic in $X$, hence minimizing. Its length $d_{\mathbb H}(y_0,\Phi(x))-r$ is therefore bounded for $x$ in any bounded subset of $E$, since $\Sigma$ is compact. A sequence in $E$ converging in $X$ thus has images in a compact hyperbolic annulus disjoint from $K_0$. Continuity of $\Phi_0^{-1}$ shows that its limit lies in $E\cup\Sigma$. Since $\Phi_0$ is defined across $\Sigma$, it follows that $\pa K=\Sigma$ is smooth.

Along a hyperbolic geodesic the distance to $y_0$ is a convex function of the parameter. So a geodesic of $X$ that passes from $K$ into $E$ remains in $E$ afterwards, and a geodesic issuing from a point of $E$ has at least one of its two rays contained in $E$. Since every geodesic of the Hadamard manifold $X$ leaves every compact set in both directions, each complete geodesic of $X$ meets $K$ in a compact, possibly empty, interval of parameters. A \emph{chord} of $K$ is a geodesic segment contained in $K$ with endpoints on $\pa K$ and initial velocity transverse to $\pa K$.

Every geodesic ray of $X$ has a subray contained in $E$, which $\Phi$ maps onto a hyperbolic ray. A minimizing segment of length at most $\ell$ of $X$ joining two points at distance greater than $\ell$ from $K$ lies in $E$, and its image under $\Phi$ has the same length. The same holds with the roles of $X$ and $\mathbb H^n$ exchanged. Hence two rays of $X$ are asymptotic if and only if the images under $\Phi$ of their subrays in $E$ are asymptotic. So $\Phi$ induces an injective map $\Phi_\pa\colon\pa X\to\pa\mathbb H^n$. It is surjective, because every point of $\pa\mathbb H^n$ is the endpoint of a hyperbolic ray outside the closed ball, whose preimage is a ray of $X$. In particular, for every $\xi\in\pa X$ there is a geodesic ray of $X$ contained in $E$ with endpoint $\xi$.

Through each point $x\in E$ there is a complete geodesic of $X$ contained in $E$, namely the preimage under $\Phi$ of a hyperbolic geodesic through $\Phi(x)$ tangent to the sphere of center $y_0$ through $\Phi(x)$. In parallel frames the normal Jacobi equation on this geodesic is $J''-J=0$. On any forward ray in $E$, the bound \eqref{eq:stablejacobi} eliminates the growing term of $J^s_v(t)$, so $J^s_v(t)=e^{-t}I$ and $S_v=-I$. Reversing time gives $U_v=I$ on any backward ray contained in $E$. Both identities hold on the complete geodesic just constructed. By Lemma~\ref{thm:detD} and \eqref{eq:traceD}, for $x \in E$,
\begin{align}\label{eq:exteriordata}
&Ce^{4\phi(x)}=2^m, &&  A(x)=m.
\end{align}
Thus $\phi$ is constant on the connected open set $E$, so \eqref{eq:gaugeA} gives $A=h$ there, and $h=m$. For every $v\in SE$, \eqref{eq:exteriordata} gives equality in the arithmetic--geometric mean inequality for the eigenvalues of $D_v$, so $D_v=2I$. At least one of the two rays of $\gamma_v$ is contained in $E$. Along it $\mathcal R=-I$, which gives $S_v=-I$ if it is the forward ray and $U_v=I$ if it is the backward ray. The identity $U_v-S_v=2I$ then gives both.

Let $\xi\in\pa X$. Since $S_v=-I$ for every $v\in SE$, the Busemann function $B_\xi$ of $X$ satisfies on $E$
\begin{align}\label{eq:exteriorbusemann}
\nabla^2 B_\xi=g-dB_\xi\otimes dB_\xi.
\end{align}
The function $\widetilde B_\xi=B^{\mathbb H}_{\Phi_\pa(\xi)}\circ\Phi$ on $E$ satisfies the same equation, because hyperbolic Busemann functions do and $\Phi$ is an isometry. At a point $x$ of a geodesic ray of $X$ contained in $E$ with endpoint $\xi$, both $\grad B_\xi(x)$ and $\grad\widetilde B_\xi(x)$ are the negative of the velocity of the ray. Along any smooth curve $\sigma$ in $E$, equation \eqref{eq:exteriorbusemann} is the first-order differential equation $\nabla_{\dot\sigma}W=\dot\sigma-\langle W,\dot\sigma\rangle W$ for the vector field $W=\grad B_\xi\circ\sigma$ along $\sigma$, whose solutions are determined by their initial values. Since $E$ is connected, $\grad B_\xi=\grad\widetilde B_\xi$ on $E$, and $B_\xi-\widetilde B_\xi$ is constant on $E$.

For $T>0$ let $\mathcal O_T=\{v\in SE:\varphi_Tv\in SE\}$, an open subset of $SE$. The claim is that
\begin{align}\label{eq:flowconjugacy}
d\Phi\circ\varphi_T=\varphi^{\mathbb H}_T\circ d\Phi\qquad\text{on }\mathcal O_T.
\end{align}
Let $v\in\mathcal O_T$ and $\xi_\pm=\xi_\pm(v)$. If $\gamma_v([0,T])\subset E$, then $\Phi\circ\gamma_v$ is a hyperbolic geodesic on $[0,T]$ and the claim is clear. Otherwise, for $t\in\{0,T\}$ the vector $\dot\gamma_v(t)$ equals $-\grad B_{\xi_+}=-\grad\widetilde B_{\xi_+}$ and its negative equals $-\grad B_{\xi_-}=-\grad\widetilde B_{\xi_-}$ at $\gamma_v(t)$. So $d\Phi(\dot\gamma_v(t))$ is the hyperbolic unit vector at $\Phi(\gamma_v(t))$ pointing to $\Phi_\pa(\xi_+)$, and its negative points to $\Phi_\pa(\xi_-)$. Hence $d\Phi(\dot\gamma_v(0))$ and $d\Phi(\dot\gamma_v(T))$ are velocity vectors of the hyperbolic geodesic from $\Phi_\pa(\xi_-)$ to $\Phi_\pa(\xi_+)$. Along a unit-speed geodesic the Busemann function of its forward endpoint decreases at unit rate. Since $B_{\xi_+}-\widetilde B_{\xi_+}$ is constant on $E$, the hyperbolic time elapsed between $\Phi(\gamma_v(0))$ and $\Phi(\gamma_v(T))$ is $B_{\xi_+}(\gamma_v(0))-B_{\xi_+}(\gamma_v(T))=T$. This proves \eqref{eq:flowconjugacy}.

Let $v\in\mathcal O_T$ and $Y\perp v$. Since $U_v=I$, the vector $(Y,Y)$ belongs to $E^{uu}(v)$, and the differential of $\varphi_T$ maps it to the vector with horizontal component $J^u_v(T)Y$. The differential of the map of unit tangent bundles induced by $\Phi$ sends $(Y,Y)$ to $(d\Phi(Y),d\Phi(Y))$, an unstable vector of the hyperbolic flow, which the differential of $\varphi^{\mathbb H}_T$ maps to a vector whose horizontal component has norm $e^T|Y|$. Differentiating \eqref{eq:flowconjugacy} on the open set $\mathcal O_T$ therefore gives $|J^u_v(T)Y|=e^T|Y|$ for every $Y\perp v$. Since $J^u_v(t)$ is invertible for all $t$ and $J^u_v(0)=I$, its determinant is positive. Thus $\det J^u_v(T)=e^{mT}$, that is,
\begin{align}\label{eq:perturbjacobi}
\int_0^T\operatorname{tr}U_{\varphi_t v}\,dt=mT\qquad(v\in\mathcal O_T).
\end{align}
Let $w$ be a unit vector at a point of $\pa K$ pointing into the interior of $K$, and let $\ell(w)>0$ be the length of the chord $\gamma_w([0,\ell(w)])$. For small $\epsilon>0$ the vector $\varphi_{-\epsilon}w$ belongs to $\mathcal O_{\ell(w)+2\epsilon}$. Since $\operatorname{tr}U=m$ at the vectors of $SE$, \eqref{eq:perturbjacobi} gives $\int_0^{\ell(w)}\operatorname{tr}U_{\varphi_tw}\,dt=m\,\ell(w)$. By \eqref{eq:affineN}, $\operatorname{tr}U_{\varphi_t w}=H(\gamma_w(t),-\dot\gamma_w(t))=A(\gamma_w(t))-2d\phi(\dot\gamma_w(t))$. Since $\phi$ is constant on $E$, it takes the same value at the two ends of the chord, so
\begin{align}\label{eq:perturbchord}
\int_0^{\ell(w)} (A(\gamma_w(t))-m)\,dt=0.
\end{align}
At each $x\in\pa K$, let $\mathbf n_x$ be the exterior unit normal. Integrate over the inward unit vectors based on $\pa K$ with respect to the Liouville flux density $|\langle w,\mathbf n_x\rangle|\,dS_x(w)\,dA_g(x)$, where $dS_x$ is the round measure on $S_xX$ and $dA_g$ is the hypersurface measure on $\pa K$. Every unit vector based in the interior of $K$ is tangent to exactly one chord. The Santal\'o formula \cite{Santalo}, which expresses the Liouville measure of the unit tangent bundle of $K$ in the coordinates $(w,t)$ given by the chords, therefore gives $\int_K(A-m)\,d\operatorname{vol}_g=0$, since the integrand is independent of direction. Also $\int_K\Delta\phi\,d\operatorname{vol}_g=0$ by the divergence theorem, because $\grad\phi$ vanishes on $\pa K$ by the constancy of $\phi$ on $E$. The definition \eqref{eq:gaugeA} of $A$, with $h=m$, now gives
\begin{align}
\int_K|\grad\phi|^2\,d\operatorname{vol}_g=m\int_K(A-m)\,d\operatorname{vol}_g-\int_K\Delta\phi\,d\operatorname{vol}_g=0.
\end{align}
Consequently $\phi$ is constant on $X$ and $A\equiv m$. By Lemma~\ref{thm:detD}, \eqref{eq:traceD}, and \eqref{eq:exteriordata}, $\det D_v=2^m$ and $\operatorname{tr}D_v=2m$ for every $v\in SX$, so $D_v=2I$ on all of $SX$. Lemma~\ref{lem:scalardirection} gives constant sectional curvature $-1$.
\end{proof}

\section{Infinitesimal homothety}\label{sec:infinitesimal}

On a closed quotient with $F_\omega=c|\cdot|$, Theorem~\ref{thm:B} reduces local symmetry to the inequality $c\le2\htop$. The notation of Section~\ref{sec:compact} is used whenever $M$ is a closed quotient of $X$. In this section, $\mathbb B_x$ denotes the closed unit ball of $T_xX$ (or $T_xM$ on the quotient).

\subsection{Constant-width co-balls}

Whenever $0$ lies in the interior of $\mathcal C_x$, the unit co-ball of $p_x$ is $\mathcal C_x$ under the identification of $T_xX$ with $T_x^*X$ induced by $g$. For a hyperplane $E\subset T_xX$, the Holmes--Thompson hypersurface density relative to Euclidean hypersurface area on $E$ is the $(n-1)$-dimensional volume of the orthogonal projection of $\mathcal C_x$ onto $E$, divided by the volume of the Euclidean unit $(n-1)$-ball \cite{AP,Schneider}. The numerator is called the \emph{brightness} of $\mathcal C_x$ in the directions orthogonal to $E$.

When $\dim X=3$, Lemma~\ref{lem:brightness3} applies to $\mathcal C_x$ at each $x\in X$ for which $\mathcal C_x$ has constant width and $p_x|_{S_xX}$ is of class $C^2$.

\begin{lemma}\label{lem:brightness3}
Let $V$ be a three-dimensional Euclidean vector space with unit sphere $S_V$ and closed unit ball $\mathbb B_V$. Let $C\subset V$ be a compact convex set with support function $p_C(v)=\max_{y\in C}\langle y,v\rangle$. Suppose that $C$ has constant width $2r>0$, that is, $p_C(v)+p_C(-v)=2r$ for every $v\in S_V$, and that the restriction of $p_C$ to $S_V$ is of class $C^2$. Then there is a unique odd function $f\in C^2(S_V)$ such that
\begin{align}\label{eq:support3}
p_C(v)=r+f(v).
\end{align}
Let $\nabla_{S_V}$ and $\grad_{S_V}$ denote the Levi-Civita connection and the gradient for the round metric on $S_V$, respectively. Let $\nabla_{S_V}\grad_{S_V}f$ be the self-adjoint endomorphism $Y\mapsto(\nabla_{S_V})_Y\grad_{S_V}f$ of $T_vS_V=v^\perp$, and set
\begin{align}\label{eq:Bdef}
\mathcal B(v)=\nabla_{S_V}\grad_{S_V}f(v)+f(v)I_{v^\perp}.
\end{align}
The surface-area measure of $C$, that is, the pushforward of area on $\pa C$ by the almost everywhere defined outer unit normal, has density
\begin{align}\label{eq:area-density}
J(v)=\det\bigl(rI_{v^\perp}+\mathcal B(v)\bigr)
\end{align}
with respect to round area on $S_V$. Moreover,
\begin{align}\label{eq:even-area-density}
\frac{J(v)+J(-v)}2=r^2+\det \mathcal B(v),
\end{align}
and $C$ has constant brightness, that is, the area of the orthogonal projection of $C$ onto $v^\perp$ is independent of $v\in S_V$, if and only if $\det \mathcal B$ is constant on $S_V$. Finally,
\begin{align}\label{eq:detB-integral}
\int_{S_V}\det \mathcal B\,dS
=\int_{S_V}\left(f^2-\frac12|\grad_{S_V}f|^2\right)dS\le0,
\end{align}
and consequently
\begin{align}\label{eq:area-bound}
\operatorname{Area}(\pa C)\le4\pi r^2.
\end{align}
Equality in either \eqref{eq:detB-integral} or \eqref{eq:area-bound} holds if and only if $f(v)=\langle z,v\rangle$ for all $v\in S_V$ and some $z\in V$, including $z=0$. Equivalently, equality holds if and only if $C$ is a translate of the ball of radius $r$.
\end{lemma}

\begin{proof}
The constant-width identity $p_C(v)+p_C(-v)=2r$ gives \eqref{eq:support3} with $f$ odd. First suppose the support function is smooth with positive definite spherical curvature matrix $rI+\mathcal B$. The inverse Gauss parametrization of $\pa C$ is
\begin{align}\label{eq:gauss-param}
Q(v)=\bigl(r+f(v)\bigr)v+\grad_{S_V}f(v),
\end{align}
and its differential on $v^\perp$ is $rI+\mathcal B(v)$. This gives \eqref{eq:area-density}. Since $T_vS_V=v^\perp=T_{-v}S_V$, oddness of $f$ gives $\mathcal B(-v)=-\mathcal B(v)$. Since $\mathcal B(v)$ is a two-by-two symmetric operator, \eqref{eq:even-area-density} follows by expanding the two determinants.

By the Cauchy projection formula, the area of the orthogonal projection onto $v^\perp$ is
\begin{align}\label{eq:cauchyprojection}
\operatorname{Area}(\operatorname{proj}_{v^\perp} C)
=\tfrac12\int_{S_V}|\langle v,w\rangle|J(w)\,dS(w).
\end{align}
Only the even part of $J$ contributes. The cosine transform is injective on even finite measures \cite{Schneider} and commutes with rotations. Hence the projection area is constant precisely when the even part of $J$ is constant, or equivalently, by \eqref{eq:even-area-density}, when $\det\mathcal B$ is constant.

For a symmetric two-by-two operator,
\begin{align}\label{eq:det2}
\det \mathcal B=\frac12\left((\operatorname{tr}\mathcal B)^2-|\mathcal B|^2\right).
\end{align}
Since $\operatorname{tr}\mathcal B=\Delta_{S_V} f+2f$, expansion gives
\begin{align}
2\det\mathcal B=(\Delta_{S_V}f)^2-|\nabla_{S_V}\grad_{S_V}f|^2+2f\Delta_{S_V}f+2f^2.
\end{align}
By the integrated Bochner identity on the unit two-sphere the integral of the first two terms over $S_V$ is $\int_{S_V}|\grad_{S_V} f|^2\,dS$. Integrating the third term by parts gives the identity in \eqref{eq:detB-integral}. Since $f$ is odd, the spherical Poincar\'e inequality gives
\begin{align}\label{eq:odd-poincare}
\int_{S_V}|\grad_{S_V}f|^2\,dS\ge2\int_{S_V}f^2\,dS,
\end{align}
with equality precisely in the space of first spherical harmonics (including zero). Integrating \eqref{eq:area-density}, the linear term in $\mathcal B$ integrates to zero, so
\begin{align}\label{eq:area-formula}
\operatorname{Area}(\pa C)=4\pi r^2+\int_{S_V}\det \mathcal B\,dS.
\end{align}
This proves \eqref{eq:area-bound} and its equality statement. If $f(v)=\langle z,v\rangle$, then \eqref{eq:support3} is the support function of $z+r\mathbb B_V$, and the converse is immediate.

For a $C^2$ support function, average over rotations using smooth approximate identities and add the support function of a ball of radius $\epsilon\downarrow0$. The resulting support functions converge in $C^2$, have positive definite curvature matrices, and have constant width $2(r+\epsilon)$. The surface-area measures converge weakly \cite{Schneider} and the determinant densities converge uniformly, proving \eqref{eq:area-density} in the stated regularity. The integrated identity in \eqref{eq:detB-integral} passes to the limit as well. The parity, cosine transform, and equality arguments therefore apply directly to the limiting function.
\end{proof}

In particular, under the hypotheses of Lemma~\ref{lem:brightness3}, constant brightness forces $C$ to be a translated ball. Indeed, the constant $\det\mathcal B$ is nonpositive by \eqref{eq:detB-integral}. If it were negative, the positive eigenspaces would define a continuous tangent line field on $S^2$, impossible as in the proof of Theorem~\ref{thm:E}. Thus equality holds in \eqref{eq:detB-integral}. This proves the Nakajima theorem in this setting. Howard \cite{Howard} proves the result without a regularity hypothesis.

The area statement of Lemma~\ref{lem:brightness3} has a volume counterpart in every dimension. It needs no regularity. Write $\mathbb B$ for the closed Euclidean unit ball in $\mathbb R^n$.

\begin{lemma}\label{lem:volume}
Let $n\ge2$ and let $\kappa_n$ be the volume of the Euclidean unit ball in $\mathbb R^n$. Let $C\subset\mathbb R^n$ be a convex body, that is, a compact convex set with nonempty interior, with support function $p_C$, and suppose that $C$ has constant width $2r>0$, that is, $p_C(v)+p_C(-v)=2r$ for every unit vector $v$. Then
\begin{align}\label{eq:volbound}
\operatorname{vol}(C)\le\kappa_nr^n,
\end{align}
with equality if and only if $C$ is a translate of the ball of radius $r$. For $n=3$, the Blaschke relation
\begin{align}\label{eq:blaschke}
\operatorname{vol}(C)=r\operatorname{Area}(\pa C)-\tfrac{8\pi}{3}r^3
\end{align}
shows that \eqref{eq:volbound} is equivalent to \eqref{eq:area-bound}, with the same equality case.
\end{lemma}

\begin{proof}
Constant width means $C+(-C)=2r\mathbb B$, since the support function of the Minkowski sum $C+(-C)$ is $v\mapsto p_C(v)+p_C(-v)$. The Brunn--Minkowski inequality gives
\begin{align}\label{eq:bm}
\operatorname{vol}(r\mathbb B)^{1/n}=\operatorname{vol}\bigl(\tfrac12C+\tfrac12(-C)\bigr)^{1/n}\ge\tfrac12\operatorname{vol}(C)^{1/n}+\tfrac12\operatorname{vol}(-C)^{1/n}=\operatorname{vol}(C)^{1/n}.
\end{align}
Equality forces $C$ and $-C$ to be homothetic, hence translates since they have the same volume. So $C$ is centrally symmetric about some point $z$. Then $v\mapsto p_C(v)-\langle z,v\rangle$ is even on the unit sphere, and by constant width it equals $r$, so $p_C(v)=r+\langle z,v\rangle$ and $C=z+r\mathbb B$. Relation \eqref{eq:blaschke} is classical \cite{Schneider}. For bodies with $C^2$ support functions it also follows from Lemma~\ref{lem:brightness3}. Write $\mathcal B=\nabla_{S^2}\grad_{S^2}f+fI$. With support function $r+f$, $\operatorname{vol}(C)=\frac13\int_{S^2}(r+f)\det(rI+\mathcal B)\,dS$. The odd terms integrate to zero, and $\int_{S^2}f\operatorname{tr}\mathcal B\,dS=2\int_{S^2}\det \mathcal B\,dS$ by \eqref{eq:detB-integral}. Hence
\begin{align}\label{eq:vol-detB}
\operatorname{vol}(C)=\tfrac{4\pi}{3}r^3+r\int_{S^2}\det \mathcal B\,dS,
\end{align}
and \eqref{eq:area-formula} gives \eqref{eq:blaschke}.
\end{proof}

If $F_\omega=2r|\cdot|$ with $r>0$, $\mathcal C_x$ contains zero in its interior by Lemma~\ref{lem:interior}. The Holmes--Thompson volume density of the possibly nonsmooth asymmetric norm $p_x$, relative to the Riemannian volume density, is $\operatorname{vol}(\mathcal C_x)/\kappa_n$. By Lemma~\ref{lem:volume}, this density is at most $r^n$, with equality at $x$ precisely when $\mathcal C_x$ is a translate of a ball of radius $r$.

The \emph{support-pole condition} is the equality $q_x(\pa X)=\pa\mathcal C_x$ for every $x\in X$.

\begin{lemma}\label{lem:poles}
Let $(X,g)$ be a pinched Hadamard manifold. Suppose that $F_\omega=c\,|\cdot|$ on $TX$ for a constant $c>0$. For every $x\in X$, every point of $\pa\mathcal C_x$ equals $q_x(\xi)$ for some $\xi\in\pa X$. At any $x\in X$ where $q_x\colon\pa X\to T_xX$ is injective, $q_x(\pa X)=\pa\mathcal C_x$, so every $q_x(\xi)$ is a support point.
\end{lemma}

\begin{proof}
A body of constant width is strictly convex, so every boundary point is an extreme point. The extreme points of the convex hull of the compact set $q_x(\pa X)$ lie in that set. If $q_x$ is injective, $q_x(\pa X)$ is a topological $(n-1)$-sphere containing the topological $(n-1)$-sphere $\pa\mathcal C_x$. By invariance of domain, $\pa\mathcal C_x$ is open in $q_x(\pa X)$. It is also closed, and $q_x(\pa X)$ is connected, so the two coincide.
\end{proof}

For translated balls, analyticity in the pole away from a finite set gives another sufficient condition.

\begin{lemma}\label{lem:analyticpoles}
Let $(X,g)$ be a pinched Hadamard manifold of dimension $n\ge2$. Let $\mathbb B_x$ denote the closed unit ball in $T_xX$. Fix $x\in X$ and suppose that $\mathcal C_x=z+r\mathbb B_x$ for some $z\in T_xX$ and $r>0$. Suppose that there are a connected real-analytic manifold $W$ of dimension $n-1$ and a homeomorphism $\psi$ of $W$ onto an open subset of $\pa X$ with finite complement such that $q_x\circ\psi\colon W\to T_xX$ is real analytic. Then $q_x(\pa X)=\pa\mathcal C_x$.
\end{lemma}

\begin{proof}
The real-analytic function $f=r^2-|q_x\circ\psi-z|^2$ on $W$ is nonnegative, and it vanishes at the points that $q_x\circ\psi$ maps to $\pa\mathcal C_x$. Suppose that $f$ is not identically zero. Then its zero set has zero $(n-1)$-dimensional Hausdorff measure, and so does the image of that set under the locally Lipschitz map $q_x\circ\psi$. Every point of the sphere $\pa\mathcal C_x$ is an extreme point of $\mathcal C_x$, hence belongs to $q_x(\pa X)$, because the extreme points of the convex hull of a compact set belong to that set. So $\pa\mathcal C_x$ is contained in the union of the image of the zero set of $f$ and the finite set $q_x(\pa X\setminus\psi(W))$, which is impossible for a sphere of dimension $n-1$. Thus $f$ vanishes identically, so $q_x(\psi(W))\subset\pa\mathcal C_x$, and by continuity of $q_x$ and density of $\psi(W)$ in $\pa X$, $q_x(\pa X)\subset\pa\mathcal C_x$. The reverse inclusion follows because every point of $\pa\mathcal C_x$ is extreme.
\end{proof}

\subsection{Translated-ball rigidity}\label{sec:randers}

A piecewise $C^1$ curve $\gamma$ in $X$ is \emph{calibrated} by $u_\xi=\log P_o(\cdot,\xi)$ if $du_\xi(\dot\gamma)=p(\dot\gamma)$ at every parameter where $\dot\gamma$ exists.

\begin{lemma}\label{lem:calibrated}
Let $(X,g)$ be a pinched Hadamard manifold. Let $d_p$ be the length distance induced by the harmonic Funk function $p$. Fix $o\in X$ and put $u_\xi=\log P_o(\cdot,\xi)$ for $\xi\in\pa X$. Suppose that $p$ is of class $C^3$ on the complement $TX\setminus0_X$ of the zero section, that for every $x\in X$ the Hessian of $p_x^2$ is positive definite at every point of $T_xX\setminus\{0\}$, that there are constants $0<c_1\le c_2$ with $c_1|\cdot|\le p\le c_2|\cdot|$ on $TX$, and that $q_x(\pa X)=\pa\mathcal C_x$ for every $x\in X$.
\begin{enumerate}[label=(\arabic*), ref=(\arabic*)]
\item\label{item:calib-field} For every $\xi\in\pa X$ and $x\in X$ there is exactly one $n_\xi(x)\in S_xX$ with $(du_\xi)_x(n_\xi(x))=p_x(n_\xi(x))$, and $n_\xi$ is a vector field of class $C^2$ on $X$. Every $v\in S_xX$ equals $n_\xi(x)$ for some $\xi\in\pa X$.
\item\label{item:calib-geod} The oriented $p$-geodesics parametrized by Riemannian arclength are the solutions of unit Riemannian speed of an equation
\begin{align}\label{eq:pgeodesic}
\nabla_{\dot\gamma}\dot\gamma=\mathcal Q(\dot\gamma),
\end{align}
where $\mathcal Q$ is a map of class $C^1$ assigning to each $v\in SX$ a vector $\mathcal Q(v)\in v^\perp$. These solutions are exactly the integral curves of the vector fields $n_\xi$. Each maximal integral curve is defined for all time, is calibrated by some $u_\xi$, and has the least $p$-length among the piecewise $C^1$ curves joining any two of its points in the same order. For all distinct $x,y\in X$ there is such a solution from $x$ to $y$.
\item\label{item:calib-funk} The harmonic Funk metric is the length metric of $p$, that is,
\begin{align}\label{eq:calibrateall}
d_p(x,y)=D^+(x,y)\qquad(x,y\in X).
\end{align}
\end{enumerate}
\end{lemma}

\begin{proof}
Let $\xi\in\pa X$. Since $(du_\xi)_x(w)=\langle q_x(\xi),w\rangle$, the inequality $du_\xi\le p$ holds on $TX$, and by the support-pole condition $q_x(\xi)$ is a support point of $\mathcal C_x$, so equality holds at some nonzero vector. In other words the asymmetric norm dual to $p_x$ takes the value $1$ at $(du_\xi)_x$, which is the eikonal equation of $p$. By strong convexity there is exactly one Riemannian unit vector $n_\xi(x)$ with $(du_\xi)_x(n_\xi(x))=p_x(n_\xi(x))$. This vector is the unit vector in the direction of the image of $(du_\xi)_x$ under the inverse of the fiber Legendre map $w\mapsto\tfrac12d(p_x^2)_w$, which is a $C^2$ diffeomorphism of $T_xX\setminus\{0\}$ onto $T^*_xX\setminus\{0\}$ depending in a $C^2$ fashion on $x$. So $n_\xi$ is a unit vector field of class $C^2$ on $X$, and its integral curves are defined for all time because $X$ is complete. Along an integral curve $\gamma$ the function $u_\xi$ increases at the rate $p(\dot\gamma)$, whereas along any curve $\sigma$ the increase of $u_\xi$ is at most $L_p(\sigma)$. Hence $\gamma$ has the least $p$-length among the curves joining any two of its points.

Fix $v\in S_xX$. Since $p_x$ is positively homogeneous of degree one, $d^2(p_x)_v(v,\cdot)=0$. On $\ker d(p_x)_v$ the Hessian of $p_x^2$ equals $2p_x(v)d^2(p_x)_v$, so $d^2(p_x)_v$ is positive definite there. Since $d(p_x)_v(v)=p_x(v)>0$, the restriction of $d^2(p_x)_v$ to any complement of $\mathbb Rv$, in particular $v^\perp$, is positive definite. Use normal coordinates at $x$ and write $d_x$ and $d_v$ for differentiation in the base and fiber coordinates, respectively. The Euler--Lagrange equation for $p$-length at velocity $v$ and covariant acceleration $W$ reads
\begin{align}\label{eq:funkEL}
d^2(p_x)_v(W,Y)=d_xp(x,v)[Y]-d_x(d_vp)(x,v)[v](Y)
\qquad(Y\in T_xX).
\end{align}
The right-hand side vanishes for $Y=v$ by homogeneity. Unit Riemannian speed requires $W\perp v$, so the equation determines $W=\mathcal Q(v)$ uniquely. Since $p$ is $C^3$, $\mathcal Q$ is $C^1$.

The solutions of \eqref{eq:pgeodesic} of unit Riemannian speed are the oriented $p$-geodesics parametrized by Riemannian arclength, and they are determined by their initial velocities. An integral curve of $n_\xi$ is of class $C^3$ and has the least $p$-length between any two of its points, so it is a solution of \eqref{eq:pgeodesic}. Every $v\in S_xX$ equals $n_\xi(x)$ for some $\xi\in\pa X$. Indeed, by the support-pole condition the support point of $\mathcal C_x$ in direction $v$ is $q_x(\xi)$ for some $\xi$, and then $(du_\xi)_x(v)=p_x(v)$. By uniqueness, the solution $\gamma^p_v$ of \eqref{eq:pgeodesic} with initial velocity $v$ is therefore the integral curve of $n_\xi$ through $x$. In particular it is defined for all time, and it has the least $p$-length between any two of its points.

It remains to show that every point of $X$ lies on a solution of \eqref{eq:pgeodesic} issuing from a given point $x$. Define $E_x\colon T_xX\to X$ by $E_x(tv)=\gamma^p_v(t)$ for $v\in S_xX$ and $t\ge0$. It is continuous by continuous dependence of the solutions of \eqref{eq:pgeodesic} on their initial velocities. Since $\gamma^p_v$ has the least $p$-length, $d_p(x,E_x(tv))=L_p(\gamma^p_v|_{[0,t]})\ge c_1t$, while $d_p\le c_2\,d$, so
\begin{align}\label{eq:pexpproper}
d\bigl(x,E_x(w)\bigr)\ge\frac{c_1}{c_2}\,|w|\qquad(w\in T_xX).
\end{align}
In particular $E_x^{-1}(x)=\{0\}$. Since $\mathcal Q$ is bounded on the unit vectors based near $x$, the map $\widetilde E_x=\exp_x^{-1}\circ E_x$ of $T_xX$ to itself satisfies $\widetilde E_x(w)=w+O(|w|^2)$ as $w\to0$. Hence the Brouwer degree of $\widetilde E_x$ at $0$ on a sufficiently small open ball centered at the origin is $1$. Since $0$ is the only preimage of $0$, the same holds on every open ball centered at the origin. Let $y\in X$ and choose $\rho>(c_2/c_1)\,d(x,y)$. By \eqref{eq:pexpproper}, the segment from $0$ to $\exp_x^{-1}(y)$ is disjoint from $\widetilde E_x(\pa(\rho\,\mathbb B_x))$. Thus the degree of $\widetilde E_x$ on the interior of $\rho\,\mathbb B_x$ at $\exp_x^{-1}(y)$ is also $1$. Hence $y=E_x(w)$ for some $w\in T_xX$ with $|w|<\rho$, that is, $y=\gamma^p_v(t)$ for some $v\in S_xX$ and $t\ge0$. This proves the last assertion of~\ref{item:calib-geod}. Since $\gamma^p_v$ is an integral curve of some $n_\xi$ and has the least $p$-length, $d_p(x,y)=u_\xi(y)-u_\xi(x)\le D^+(x,y)$. Together with $D^+\le d_p$, which follows from $du_\xi\le p$, this gives \eqref{eq:calibrateall}.
\end{proof}

\begin{theorem}\label{thm:randers}
Let $(X,g)$ be a pinched Hadamard manifold of dimension $n\ge2$. Fix $o\in X$. Suppose that $F_\omega=2r\,|\cdot|$ on $TX$ for a constant $r>0$. Put $c=2r$. Suppose that for each $x\in X$ there is $z_x\in T_xX$ such that
\begin{align}\label{eq:randershyp}
\mathcal C_x=z_x+r\mathbb B_x\qquad\text{and}\qquad q_x(\pa X)=\pa\mathcal C_x,
\end{align}
where $\mathbb B_x$ is the closed unit ball in $T_xX$. Assume additionally that either $\sup_{x\in X}|z_x|<r$ or a discrete group of isometries acts freely, properly discontinuously, and cocompactly on $X$. Let $z$ be the vector field $x\mapsto z_x$, and put $\theta=z^\flat$ and $n_\xi=(\grad u_\xi-z)/r$, where $u_\xi=\log P_o(\cdot,\xi)$. Then $z$ is smooth, $\sup_{x\in X}|z_x|<r$, and the following hold.
\begin{enumerate}[label=(\arabic*), ref=(\arabic*)]
\item\label{item:randersmag} The harmonic Funk function is the Randers function $p=r|\cdot|+\theta$. Each $n_\xi$ is a smooth unit vector field with $dn_\xi^\flat=-d\theta/r$. Its integral curves are solutions of the magnetic geodesic equation
\begin{align}\label{eq:magnetic}
\nabla_{\dot\gamma}\dot\gamma=\mathcal Y(\dot\gamma),\qquad\langle\mathcal Y(w),w'\rangle=-\tfrac1r\,d\theta(w,w')\quad(w,w'\in T_xX),
\end{align}
of unit Riemannian speed. The endomorphism field $\mathcal Y$ is the \emph{Lorentz force}. The solutions of \eqref{eq:magnetic} of unit Riemannian speed are the oriented geodesics of $p$ parametrized by Riemannian arclength. Each of them is calibrated by some $u_\xi$, and $D^+(x,y)=d_p(x,y)$ for all $x,y\in X$.
\item\label{item:randersend} Every forward integral curve of $n_\xi$ converges to $\xi$.
\item\label{item:randersclosed} The form $\theta$ is closed if and only if $\delta_\omega=2r\,d$ on $X\times X$. In that case $z=\grad\phi$ for a function $\phi\in C^\infty(X)$ and, for all $x\in X$ and $\xi\in\pa X$,
\begin{align}\label{eq:randerskernel}
P_o(x,\xi)=e^{\phi(x)-\phi(o)-r\beta_\xi(x,o)}.
\end{align}
\item\label{item:randerscompact} Suppose that a discrete group $\Gamma$ of isometries acts freely, properly discontinuously, and cocompactly on $X$. Let $M=\Gamma\backslash X$ carry the induced metric and let $\htop$ denote the topological entropy of its unit-speed geodesic flow. Then $\theta$ is closed, $z=0$, $c=2\htop$, and $M$ is locally symmetric.
\end{enumerate}
\end{theorem}

\begin{proof}
First, the center $z$ is smooth. At a fixed base point choose $n+1$ poles $\xi_0,\ldots,\xi_n$ with affinely independent scores. In a neighborhood the scores remain affinely independent, and $z$ is determined by the smooth linear system
\begin{align}\label{eq:center}
&2\langle z,q_x(\xi_i)-q_x(\xi_0)\rangle
=|q_x(\xi_i)|^2-|q_x(\xi_0)|^2
&&(1\le i\le n).
\end{align}
The center is equivariant under isometries by uniqueness. The mean-zero identity gives
\begin{align}\label{eq:centermean}
z_x=-r\int_{\pa X}n_\xi(x)\,d\omega_x(\xi).
\end{align}
Since $0$ is an interior point of $\mathcal C_x=z_x+r\mathbb B_x$ by Lemma~\ref{lem:interior}, $|z_x|<r$. On a closed quotient compactness makes the inequality uniform.

For~\ref{item:randersmag}, the support function of $z_x+r\mathbb B_x$ is $w\mapsto r|w|+\langle z_x,w\rangle$, so $p=r|\cdot|+\theta$. Since $\sup_{x\in X}|z_x|<r$, this function is smooth and strongly convex away from the zero section, and $(r-\sup_{x\in X}|z_x|)\,|\cdot|\le p\le2r\,|\cdot|$. So Lemma~\ref{lem:calibrated} applies. By the support-pole condition $|\grad u_\xi-z|=r$, so $n_\xi=(\grad u_\xi-z)/r$ is a smooth unit vector field, and $du_\xi(n_\xi)=r+\theta(n_\xi)=p(n_\xi)$. Hence it is the vector field $n_\xi$ of Lemma~\ref{lem:calibrated}. Closedness of $du_\xi$ gives $dn_\xi^\flat=-d\theta/r$. For a unit vector field $n$ and any vector $w$, $dn^\flat(n,w)=\langle\nabla_nn,w\rangle-\langle\nabla_wn,n\rangle=\langle\nabla_nn,w\rangle$, so the integral curves of $n_\xi$ satisfy \eqref{eq:magnetic}. Since every unit vector is a value of some $n_\xi$, comparison with \eqref{eq:pgeodesic} shows that $\mathcal Q=\mathcal Y$ on $SX$, so \eqref{eq:magnetic} is the equation \eqref{eq:pgeodesic} of Lemma~\ref{lem:calibrated}. The remaining assertions of~\ref{item:randersmag} are those of that lemma.

For~\ref{item:randersend}, along a unit-speed integral curve $\gamma$, $\frac{d}{dt}u_\xi(\gamma)=r+\langle z,n_\xi\rangle\ge r-\sup_{x\in X}|z_x|>0$. Thus $P_o(\gamma(t),\xi)\to\infty$. The Martin kernel extends continuously by zero to $\pa X\setminus\{\xi\}$ and is bounded on compact subsets of $X$ \cite{Ancona,AS}. The only possible accumulation point in the compactification is $\xi$.

For~\ref{item:randersclosed}, if $\theta$ is closed, it is exact since $X$ is simply connected. Write $\theta=d\phi$. Then $n_\xi$ is the unit gradient of $(u_\xi-\phi)/r$. Its integral curves are Riemannian geodesics and, by \ref{item:randersend}, end at $\xi$. Thus $n_\xi=-\grad B_\xi$, which proves \eqref{eq:randerskernel} by normalization at $o$. For a geodesic with endpoints $\xi_\pm$, the function $u_{\xi_+}-u_{\xi_-}$ then increases at rate $2r$ along it, so $\delta_\omega\ge2r\,d$, and the length bound of Lemma~\ref{lem:width} gives $\delta_\omega=2r\,d$. Conversely, under global homothety, Lemma~\ref{lem:calibration} gives $q_x(\xi_+(v))=z_x+rv$ for every $v\in S_xX$, so $z=\grad(u_\xi+rB_\xi)$ for every pole $\xi$.

For~\ref{item:randerscompact}, let $\varphi^p_t$ be the flow on $SM$ whose orbits are the velocity curves of the solutions of \eqref{eq:magnetic} of unit Riemannian speed. Its generator differs from that of the geodesic flow by the vertical vector field $v\mapsto(0,\mathcal Y(v))$. Since $\mathcal Y$ is skew-adjoint, this vertical field is, on each unit sphere $S_xM$, an infinitesimal rotation, so $\varphi^p_t$ preserves the normalized Liouville measure $m_L$. For $v\in SM$ and $T>0$, let $\gamma\colon[0,T]\to X$ be a lift to $X$ of the base curve of the orbit segment $t\mapsto\varphi^p_tv$, put $x=\gamma(0)$ and $y=\gamma(T)$, and define the reverse length defect
\begin{align}\label{eq:reversedefect}
E_T(v)&=L_p(\bar\gamma)-d_p(y,x) =d_p(x,y)-d_p(y,x)-2\int_0^T\theta(\dot\gamma(s))\,ds.
\end{align}
It does not depend on the lift, and it is a nonnegative continuous function of $v\in SM$. The second equality uses $p(-w)=p(w)-2\theta(w)$ and $L_p(\gamma)=d_p(x,y)$, which holds by calibration. By \eqref{eq:asymmetry}, $D^+=d_p$, invariance of $m_L$, and $\int_{SM}\theta(v)\,dm_L(v)=0$, which holds because $\theta$ is odd on each fiber,
\begin{align}\label{eq:defectbound}
0\le \int_{SM}E_T\,dm_L\le C\qquad(T>0).
\end{align}
The triangle inequality for $d_p$ gives
\begin{align}\label{eq:superadditive}
E_{T+T'}(v)\ge E_T(v)+E_{T'}(\varphi^p_Tv)\qquad (T,T'>0).
\end{align}
For fixed $T$, invariance gives $j\int_{SM}E_T\,dm_L\le\int_{SM}E_{jT}\,dm_L\le C$ for every positive integer $j$. Therefore $\int_{SM}E_T\,dm_L=0$. By full support and continuity, $E_T=0$ everywhere. So the reverse of every solution of \eqref{eq:magnetic} of unit Riemannian speed minimizes $p$-length, and is therefore again such a solution. A curve and its reverse have the same acceleration at each point, while $\mathcal Y(-w)=-\mathcal Y(w)$. Hence $\mathcal Y(w)=0$ for every unit vector $w$, since all initial directions occur, and so $d\theta=0$. Item~\ref{item:randersclosed} and Theorem~\ref{thm:A} now give $c=2\htop$ and local symmetry. The Poisson-gradient body in the locally symmetric case is centered, so $z=0$.
\end{proof}

Corollary~\ref{cor:HTvolume} gives a rigidity criterion in terms of the total Holmes--Thompson volume of $p$ on a closed quotient.

\begin{corollary}\label{cor:HTvolume}
Let $M$ be a closed connected Riemannian manifold of dimension $n\ge2$ with negative sectional curvature, and let $X$ be its universal Riemannian cover. Let $\htop$ denote the topological entropy of the unit-speed geodesic flow on $SM$, and let $\kappa_n$ be the volume of the Euclidean unit ball in $\mathbb R^n$. Suppose that $F_\omega=2r\,|\cdot|$ on $TX$ for a constant $r>0$ and that $q_x\colon\pa X\to T_xX$ is injective for every $x\in X$. If
\begin{align}\label{eq:HTvolume}
\int_M\operatorname{vol}(\mathcal C_x)\,d\operatorname{vol}_g(x)\ \ge\ \kappa_nr^n\Vol(M),
\end{align}
where $\operatorname{vol}(\mathcal C_x)$ is the volume of $\mathcal C_x$ in the Euclidean vector space $T_xM$, then $r=\htop$ and $M$ is locally symmetric.
\end{corollary}

\begin{proof}
By Lemmas~\ref{lem:interior} and~\ref{lem:volume}, $\operatorname{vol}(\mathcal C_x)\le\kappa_nr^n$ for every $x$. The function $x\mapsto\operatorname{vol}(\mathcal C_x)$ is continuous, because the compact sets $q_x(\pa X)$ depend continuously on $x$ by Lemma~\ref{lem:jointcont}. Thus \eqref{eq:HTvolume} forces $\operatorname{vol}(\mathcal C_x)=\nobreak\kappa_nr^n$ for every $x$. By the equality case of Lemma~\ref{lem:volume}, every $\mathcal C_x$ is a translate of a ball of radius $r$, and Lemma~\ref{lem:poles} gives $q_x(\pa X)=\pa\mathcal C_x$. Item~\ref{item:randerscompact} of Theorem~\ref{thm:randers} gives $2r=2\htop$ and local symmetry.
\end{proof}

\begin{lemma}\label{cor:heintzepoles}
Let $(X,g)$ be a homogeneous pinched Hadamard manifold. If every $\mathcal C_x$ is a translate of a ball of positive radius, then $q_x(\pa X)=\pa\mathcal C_x$ for every $x\in X$.
\end{lemma}

\begin{proof}
By the theorem of Heintze \cite{Heintze}, $X$ is isometric to a solvable Lie group $N\rtimes\mathbb R$ with a left-invariant metric, where $N$ is simply connected and nilpotent. Choose a unit generator $T$ orthogonal to the Lie algebra of $N$, with $\operatorname{ad}T$ on that algebra having eigenvalues of positive real part. The curves $t\mapsto \nu\exp(tT)$ for $\nu\in N$ are unit-speed geodesics since $T$ is orthogonal to the commutator algebra. They have a common forward endpoint $\xi_\infty$, since $\exp(-tT)\nu\exp(tT)\to e$ as $t\to\infty$. Every geodesic toward $\xi_\infty$ is one of these up to translation of the parameter, by uniqueness of the ray from each point. Each such geodesic meets $N$ exactly once, since the projection onto the $\mathbb R$ factor increases at unit rate. Uniqueness of the geodesic with two prescribed distinct endpoints therefore shows that the map $\psi$ that sends $\nu\in N$ to the backward endpoint of $t\mapsto\nu\exp(tT)$ is a bijection of $N$ onto $\pa X\setminus\{\xi_\infty\}$. It is continuous and hence a homeomorphism by invariance of domain. Put $\xi_0=\psi(e)$, with $e$ the group identity, so that $\psi(\nu)=\nu\xi_0$. With $L_\nu$ the left translation by $\nu$, equivariance of the scores gives
\begin{align}\label{eq:analyticorbit}
q_e(\nu\xi_0)=(dL_\nu)_{\nu^{-1}}q_{\nu^{-1}}(\xi_0)\qquad(\nu\in N),
\end{align}
that is, a formula for $q_e\circ\psi$. The left-invariant metric and the Lie group operations are real analytic in analytic Lie group coordinates, and analytic elliptic regularity implies that $x\mapsto q_x(\xi_0)$ is real analytic. Thus $q_e\circ\psi$ is real analytic on the connected real-analytic manifold $N$, and the complement of $\psi(N)$ in $\pa X$ is the single point $\xi_\infty$. Lemma~\ref{lem:analyticpoles} gives $q_e(\pa X)=\pa\mathcal C_e$, and equivariance gives the same at every point.
\end{proof}

For the metrics \eqref{eq:heintzemetric} of Corollary~\ref{cor:abelianheintze}, suppose that $F_\omega=2r|\cdot|$ with $r>0$ and each $\mathcal C_x$ is a translate of a ball. Lemma~\ref{cor:heintzepoles} gives the support-pole condition. At the identity the center is fixed by every coordinate reflection $x_i\mapsto-x_i$, so by left invariance $\theta$ is a constant multiple of $dt$. Thus $\theta$ is closed, and $|\theta|$ is constant and less than $r$ by Lemma~\ref{lem:interior}. Item~\ref{item:randersclosed} of Theorem~\ref{thm:randers} gives global homothety, so $D$ is scalar by Corollary~\ref{cor:abelianheintze}. Whether infinitesimal homothety alone forces the co-balls to be translates of balls remains open.

\subsection{The extremal pair map}\label{sec:pairmap}

Suppose that infinitesimal homothety holds with constant $c$ and that $q_x$ is injective for every $x\in X$. Since a body of constant width is strictly convex, $\mathcal C_x$ has a unique support point in each direction $v\in S_xX$, and by Lemma~\ref{lem:poles} this point is $q_x(\xi)$ for a unique $\xi\in\pa X$, denoted by $\sigma_x(v)$. Thus the \emph{extremal pair map}
\begin{align}\label{eq:pairmap}
\Pi\colon SX\to\pa^2X,\qquad \Pi(v)=\bigl(\sigma_x(-v),\sigma_x(v)\bigr),
\end{align}
is well defined, its two components being distinct because the support points of $\mathcal C_x$ in directions $v$ and $-v$ differ by $cv$. Under global homothety, $\Pi(v)=(\xi_-(v),\xi_+(v))$ by Lemma~\ref{lem:calibration}, so $\Pi$ is constant along the orbits of the geodesic flow. Theorem~\ref{thm:pairmap} shows that this property characterizes global homothety, and that an equivalent formulation uses complete curves not assumed in advance to be geodesics.

\begin{theorem}\label{thm:pairmap}
Let $(X,g)$ be a pinched Hadamard manifold. Suppose that $F_\omega=c\,|\cdot|$ on $TX$ for a constant $c>0$. Suppose that $q_x:\pa X\to T_xX$ is injective for every $x\in X$. For $v\in S_xX$ let $\sigma_x(v)$ be the unique pole maximizing $\langle q_x(\cdot),v\rangle$ and put $\Pi(v)=(\sigma_x(-v),\sigma_x(v))$. Let $\mathcal J\subset\mathbb R$ be an interval with nonempty interior and let $\gamma\colon \mathcal J\to X$ be a unit-speed $C^1$ curve such that $\Pi(\dot\gamma(t))=(\xi,\eta)$ is independent of $t$. Then $\gamma$ is a Riemannian geodesic. If $\mathcal J=\mathbb R$, then $\xi=\gamma(-\infty)$ and $\eta=\gamma(+\infty)$. Consequently the following are equivalent.
\begin{enumerate}[label=(\arabic*), ref=(\arabic*)]
\item\label{item:existing-7} $\delta_\omega=c\,d$ on $X\times X$.
\item\label{item:existing-8} The map $\Pi$ is constant along the orbits of the geodesic flow.
\item\label{item:existing-9} For every $v\in SX$ there is a unit-speed $C^1$ curve $\gamma:\mathbb R\to X$ with $\dot\gamma(0)=v$ along which $\Pi(\dot\gamma(t))$ is constant.
\end{enumerate}
\end{theorem}

\begin{proof}
Put $u_{\eta\xi}=u_\eta-u_\xi$ as in \eqref{eq:u}. For $t\in\mathcal J$, the points $q_{\gamma(t)}(\eta)$ and $q_{\gamma(t)}(\xi)$ are the support points of $\mathcal C_{\gamma(t)}$ in directions $\dot\gamma(t)$ and $-\dot\gamma(t)$, so
\begin{align}\label{eq:twocalib}
&du_\eta(\dot\gamma)=p(\dot\gamma),&& -du_\xi(\dot\gamma)=p(-\dot\gamma)=\bar p(\dot\gamma),
\end{align}
where $\bar p(w)=p(-w)$. Everywhere $du_\eta\le p$ and $-du_\xi\le\bar p$. So $u_\eta$ calibrates $\gamma$ for $p$ and $-u_\xi$ calibrates it for $\bar p$. Fix $s<t$ in $\mathcal J$ and put $\alpha=\gamma|_{[s,t]}$. For every piecewise $C^1$ curve $\widetilde\gamma$ from $\gamma(s)$ to $\gamma(t)$, integration gives $L_p(\widetilde\gamma)\ge L_p(\alpha)$ and $L_{\bar p}(\widetilde\gamma)\ge L_{\bar p}(\alpha)$. Since $p+\bar p=c|\cdot|$,
\begin{align}\label{eq:sumcalib}
c\,L_g(\widetilde\gamma)=L_p(\widetilde\gamma)+L_{\bar p}(\widetilde\gamma)\ge L_p(\alpha)+L_{\bar p}(\alpha)=c\,L_g(\alpha),
\end{align}
so $\gamma$ is minimizing, hence a geodesic. If $\mathcal J=\mathbb R$, \eqref{eq:twocalib} gives $u_{\eta\xi}(\gamma(t))=u_{\eta\xi}(\gamma(0))+ct$, and Lemma~\ref{lem:endpoints} gives $\eta=\gamma(+\infty)$ and $\xi=\gamma(-\infty)$.

Lemma~\ref{lem:calibration} gives the implication from \ref{item:existing-7} to \ref{item:existing-8}, and \ref{item:existing-8} implies \ref{item:existing-9} immediately. Assume~\ref{item:existing-9}. Applying the argument based on \eqref{eq:sumcalib} and Lemma~\ref{lem:endpoints} to each such curve gives $\Pi(v)=(\xi_-(v),\xi_+(v))$ for every $v\in SX$. So the support points of $\mathcal C_x$ in directions $\pm v$ are $q_x(\xi_\pm(v))$, and their difference is $cv$, because the Minkowski sum $\mathcal C_x+(-\mathcal C_x)$ is $c\,\mathbb B_x$. Thus \eqref{eq:calib} holds. Integrating \eqref{eq:calib} on each geodesic with its two fixed endpoints gives $\delta_\omega\ge c\,d$, and the length bound gives the reverse inequality. Thus global homothety holds.
\end{proof}

\subsection{The asymptotic reverse defect}

Let $(X,g)$ be a pinched Hadamard manifold with closed Riemannian quotient $M=\Gamma\backslash X$ as in Section~\ref{sec:compact}. Suppose that the harmonic Funk function $p$ is $C^3$ off the zero section and that $d^2(p_x^2)_v$ is positive definite for every $x\in X$ and every nonzero $v\in T_xX$. Then $p$ descends to a Finsler metric on $M$. Fiber volumes and areas are taken with respect to $g_x$.

Let $\varphi^p_t$ be the flow on $SM$ whose orbits are the velocity curves of the oriented $p$-geodesics of $M$ parametrized by Riemannian arclength. The flow is complete by compactness of $SM$. For $v\in SM$ and $T>0$, let $\gamma\colon[0,T]\to X$ be a lift of the base curve of the orbit segment $t\mapsto\varphi^p_tv$, $0\le t\le T$, and let $\bar\gamma$ be its reverse. As in \eqref{eq:reversedefect}, define the \emph{reverse length defect} by
\begin{align}\label{eq:reversedef}
E_T(v)=L_p(\bar\gamma)-d_p\bigl(\gamma(T),\gamma(0)\bigr).
\end{align}
It is nonnegative and independent of the lift. The \emph{Hilbert forms} of $p$ and of the Riemannian norm are the one-forms $\alpha_p$ and $\alpha_g$ on $SM$ given, for $v\in S_xM$, by
\begin{align}\label{eq:hilbertforms}
(\alpha_p)_v(Y,Z)=d(p_x)_v(Y),\qquad(\alpha_g)_v(Y,Z)=\langle v,Y\rangle,
\end{align}
where $d(p_x)_v$ is the derivative at $v$ of the function $p_x$ on the vector space $T_xM$. The second is the contact form of Section~\ref{sec:prelim}. Let $\mu_p$ be the measure on $SM$ defined by the absolute value of the form
\begin{align}\label{eq:pmeasure}
\Omega_p=\frac{1}{(n-1)!}\,\alpha_g\wedge(d\alpha_p)^{n-1}.
\end{align}

\begin{theorem}\label{thm:reverse}
Let $(X,g)$ be a pinched Hadamard manifold of dimension $n\ge2$. Let $\Gamma$ be a discrete group of isometries of $(X,g)$ acting freely, properly discontinuously, and cocompactly, and equip $M=\Gamma\backslash X$ with the induced metric. Suppose that $F_\omega=2r\,|\cdot|$ on $TX$ for a constant $r>0$. Suppose that the harmonic Funk function $p$ is of class $C^3$ on the complement $TX\setminus0_X$ of the zero section, that for every $x\in X$ the Hessian of $p_x^2$ is positive definite at every point of $T_xX\setminus\{0\}$, and that $q_x(\pa X)=\pa\mathcal C_x$ for every $x\in X$. Let $\varphi^p_t$ be the flow on $SM$ of oriented $p$-geodesics parametrized by Riemannian arclength, and let $E_T$ and $\mu_p$ be the reverse length defect and the measure on $SM$ defined by \eqref{eq:reversedef} and \eqref{eq:pmeasure}, respectively. Put $f=p-r|\cdot|$, so that each $f_x$ is odd and positively homogeneous of degree one. Then $\mu_p$ is invariant under $\varphi^p_t$, has full support, and satisfies
\begin{align}\label{eq:reverselimit}
\lim_{T\to\infty}\frac1T\int_{SM}E_T\,d\mu_p
=2\int_M\bigl(r\operatorname{Area}(\pa\mathcal C_x)-n\operatorname{vol}(\mathcal C_x)\bigr)\,d\operatorname{vol}_g.
\end{align}
The limit is nonnegative and vanishes if and only if $M$ is locally symmetric. In dimension three, writing $\grad_{S_xM} f_x$ for the gradient of $f_x|_{S_xM}$ with respect to the induced round metric, the limit equals
\begin{align}\label{eq:reversethree}
2r\int_M\int_{S_xM}\left(|\grad_{S_xM} f_x|^2-2f_x^2\right)\,dS_x\,d\operatorname{vol}_g.
\end{align}
\end{theorem}

\begin{proof}
By Lemma~\ref{lem:interior}, the origin is in the interior of each $\mathcal C_x$. By compactness of $M$ there are constants $0<c_1\le c_2$ with $c_1|\cdot|\le p\le c_2|\cdot|$ on $TX$. Thus Lemma~\ref{lem:calibrated} applies. In particular \eqref{eq:calibrateall} holds, and $\varphi^p_t$ is the flow on $SM$ of the equation \eqref{eq:pgeodesic}.

Let $Z_p$ be the generator of $\varphi^p_t$. At $v\in S_xM$, $Z_p(v)=(v,\mathcal Q(v))$, so $\alpha_g(Z_p)=1$. In normal coordinates at $x$, differentiating \eqref{eq:hilbertforms} gives
\begin{align}
(d\alpha_p)_v(Z_p,(Y,Z))
=d_x(d_vp)(x,v)[v](Y)+d^2(p_x)_v(\mathcal Q(v),Y)-d_xp(x,v)[Y].
\end{align}
Here homogeneity gives $d^2(p_x)_v(Z,v)=0$ and $d_x(d_vp)(x,v)[Y](v)=d_xp(x,v)[Y]$. Thus $d\alpha_p(Z_p,\cdot)=0$ by \eqref{eq:funkEL}. Contracting \eqref{eq:pmeasure} with $Z_p$ therefore gives
\begin{align}\label{eq:pmeasure-contraction}
\Omega_p(Z_p,\cdot,\ldots,\cdot\,)=\frac{1}{(n-1)!}(d\alpha_p)^{n-1}.
\end{align}
The right-hand side is closed and $\Omega_p$ has top degree, so the Cartan formula shows that the Lie derivative of $\Omega_p$ along $Z_p$ vanishes. Hence $\mu_p$ is invariant. For $v\in S_xM$ and $Y,Z\in v^\perp$, differentiating $(\alpha_p)_v(Y,0)=d(p_x)_v(Y)$ in the vertical direction $(0,Z)$ gives $(d\alpha_p)_v((0,Z),(Y,0))=d^2(p_x)_v(Z,Y)$, where $d^2$ denotes the Hessian on the vector space $T_xM$. Only terms involving all $n-1$ vertical directions contribute to $\Omega_p$, so the density of $\mu_p$ relative to $d\operatorname{vol}_g(x)dS_x(v)$ is
\begin{align}\label{eq:pmeasurejac}
J_x(v)=\det\bigl((r+f_x(v))I_{v^\perp}+(\nabla_{S_xM}\grad_{S_xM}f_x)_v\bigr)>0.
\end{align}
The horizontal vector $(v,0)$ contributes through $\alpha_g$. The endomorphism in \eqref{eq:pmeasurejac} represents the restriction of $d^2(p_x)_v$ to $v^\perp$. Strong convexity makes this restriction positive definite, so $J_x(v)>0$ and $\mu_p$ has full support.

For a lifted orbit from $x$ to $y$ in time $T$, forward calibration and $p(-v)-p(v)=-2f(v)$ yield
\begin{align}\label{eq:genreverse}
E_T(v)=D^+(x,y)-D^+(y,x)-2\int_0^T f(\varphi^p_t v)\,dt.
\end{align}
The first difference is uniformly bounded by \eqref{eq:asymmetry}. Integrate against $\mu_p$, use invariance, and divide by $T$. The limit is $-2\int_{SM} f\,d\mu_p$. By the support parametrization of the dual unit ball,
\begin{align}\label{eq:minkowskivol}
&\int_{S_xM}J_x\,dS_x=\operatorname{Area}(\pa\mathcal C_x),&&
\int_{S_xM}p_x J_x\,dS_x=n\operatorname{vol}(\mathcal C_x).
\end{align}
The second formula is the divergence theorem applied to the radial vector field of the Euclidean vector space $T_xM$. Since $-f_x=r-p_x$ on $S_xM$, subtracting the second integral from $r$ times the first gives \eqref{eq:reverselimit}. For $n=3$, expansion of \eqref{eq:pmeasurejac}, oddness of $f_x$, and integration by parts on $S_xM$ give
\begin{align}\label{eq:oddarea}
\int_{S_xM}f_xJ_x\,dS_x=r\int_{S_xM}(2f_x^2-|\grad_{S_xM}f_x|^2)\,dS_x,
\end{align}
which gives \eqref{eq:reversethree}.

Set $V_x=\operatorname{vol}(\mathcal C_x)$. Lemma~\ref{lem:volume} and the isoperimetric inequality give
\begin{align}\label{eq:defectpositive}
r\operatorname{Area}(\pa\mathcal C_x)\ge nr\kappa_n^{1/n}V_x^{(n-1)/n}\ge nV_x.
\end{align}
Equality holds exactly for a translate of a ball of radius $r$. Therefore the right-hand side of \eqref{eq:reverselimit} is nonnegative, and it is zero if and only if every $\mathcal C_x$ is such a ball, by continuity. In that case item~\ref{item:randerscompact} of Theorem~\ref{thm:randers} gives local symmetry. Conversely, local symmetry gives $p=r|\cdot|$ by Lemma~\ref{lem:width}, so the limit vanishes.
\end{proof}

\begin{remark}\label{rem:flip}
Under the hypotheses of Theorem~\ref{thm:reverse}, flip invariance of $\mu_p$ is equivalent to local symmetry. Indeed, flip invariance gives $\int_{SM}f\,d\mu_p=0$ by oddness, so the limit in \eqref{eq:reverselimit} vanishes. Conversely, local symmetry gives $p=r|\cdot|$ and hence $J_x(v)=r^{n-1}$ in \eqref{eq:pmeasurejac}.

With the other hypotheses of Theorem~\ref{thm:reverse} fixed, the support-pole condition is equivalent to injectivity of every $q_x$. One implication is Lemma~\ref{lem:poles}. Conversely, assume the support-pole condition. If $q_x(\xi)=q_x(\eta)$, the common support point has a unique outward normal, because $p_x$ is strongly convex. The two calibrated curves with that initial direction coincide by uniqueness of the geodesic equation. Along this common forward curve both logarithmic kernels increase at a rate bounded below by a positive constant, by uniform comparison of $p$ with the Riemannian norm. Every accumulation point in $\overline X$ must therefore equal both $\xi$ and $\eta$, proving injectivity.
\end{remark}

\section{Concluding remarks}\label{sec:questions}
In dimensions $n\ge4$, beyond the cases treated in Section~\ref{sec:consequences}, I do not know whether global homothety implies \eqref{eq:question-gauge}. By Lemma~\ref{cor:balance}, under global homothety this is equivalent to asking whether harmonic measure is visually balanced, whether the Fisher trace is constant on $X$, or whether $\det(U_v-S_v)$ is constant on $SX$.

In dimension two, $F_\omega=2|\cdot|_{g_{\rm hyp}}$ by Theorem~\ref{thm:surfaces}. Thus infinitesimal homothety alone forces $g$ to be a constant multiple of $g_{\rm hyp}$. In dimensions at least three, I do not know whether infinitesimal homothety alone characterizes local symmetry of a closed negatively curved manifold. By Theorem~\ref{thm:B} it would suffice that every closed negatively curved manifold $M$ satisfy
\begin{align}\label{eq:harmkatok}
\min_{v\in SM}F_\omega(v)\le2\htop.
\end{align}
For surfaces, \eqref{eq:harmkatok} follows from the Katok inequality \cite{Katok}. The uniqueness of the complete hyperbolic metric conformal to the lifted metric implies that it descends to $M$. Write $g_{\rm hyp}=e^{2\psi}g$ on $M$, so that $F_\omega=2e^\psi|\cdot|_g$ by Theorem~\ref{thm:surfaces}. Passing to the orientation double cover if necessary preserves entropy and scales area and Euler characteristic equally. By Gauss--Bonnet, $\int_M e^{2\psi}\,dA_g=2\pi|\chi(M)|$. The Katok inequality gives $\htop^2\operatorname{Area}(M)\ge2\pi|\chi(M)|$. Hence $\min_{x\in M}e^{2\psi(x)}\le\htop^2$.

Suppose that $M$ is closed and negatively curved, $F_\omega=2r|\cdot|$ for some $r>0$, and $q_x(\pa X)=\pa\mathcal C_x$ at every point of the universal cover. If $p$ is $C^3$ off the zero section and the fiber Hessian of $p^2$ is positive definite there, is $\int_{SM}E_T\,d\mu_p=o(T)$ as $T\to\infty$? By Theorem~\ref{thm:reverse} and Remark~\ref{rem:flip}, an affirmative answer is equivalent both to local symmetry of $M$ and to flip invariance of $\mu_p$.

For a general pinched Hadamard manifold of dimension $n\ge3$, I do not know whether $\delta_\omega$ separates points or whether $F_\omega$ is nondegenerate everywhere. These questions concern injectivity of $x\mapsto\omega_x$ and of its differential, respectively, and neither is a formal consequence of the other. Both would follow, by Lemma~\ref{lem:width}, if the additive constant in the lower bound of Theorem~\ref{thm:qi} could be omitted.

The width seminorm is nondegenerate at $x$ if and only if the Fisher form is positive definite at $x$. More precisely, $\ker \mathcal I_x=\ker F_\omega(x,\cdot)$. A zero width makes the directional score constant and hence zero by its mean. Conversely, zero Fisher norm makes the directional score vanish everywhere by continuity and full support. This is precisely vanishing of the derivative of harmonic measure in that direction.

\medskip
\noindent\textbf{AI tool use.}
I used the AI systems ChatGPT (OpenAI; GPT-6.2 Astra and GPT-6.3 Astra) and Claude (Anthropic; Opus 5.5 and Fable 5.2) for searching the literature, exploring possible arguments, checking proofs, structuring the text, and revising the exposition. The proof of Theorem~\ref{thm:compactperturb}, some of the results of Section~\ref{sec:scalar}, and several arguments elsewhere were first produced using these tools.

\medskip
\noindent\textbf{Funding.}
This work was supported in part by Project PID2024-156578NB-I00 funded by\hfill\break MICIU/AEI/10.13039/501100011033/FEDER, EU.

\end{document}